\documentclass[11pt,reqno]{amsart}

\usepackage[utf8]{inputenc}
\usepackage{amsmath,amssymb,amsthm,mathtools}
\usepackage{mathrsfs}
\usepackage[a4paper,margin=0.6in]{geometry}
\usepackage[colorlinks=true,linkcolor=blue,citecolor=blue,urlcolor=blue]{hyperref}

\numberwithin{equation}{section}

\newtheorem{theorem}{Theorem}[section]
\newtheorem{lemma}[theorem]{Lemma}
\newtheorem{proposition}[theorem]{Proposition}
\newtheorem{corollary}[theorem]{Corollary}
\theoremstyle{definition}
\newtheorem{definition}[theorem]{Definition}
\newtheorem{remark}[theorem]{Remark}

\newcounter{assump}
\newenvironment{assumption}[1][]{%
  \refstepcounter{assump}\medskip\noindent
  \textbf{[A\theassump]} (\textit{#1})\textbf{.}\itshape\ }{\normalfont\medskip}
\renewcommand{\theassump}{\arabic{assump}}

\begin{document}

\title[Vanishing viscosity rates via the nonlinear adjoint method]{Vanishing viscosity rates via the nonlinear adjoint method}

\author[O. Filho]{Ortenilton Filho}
\author[E. A. Pimentel]{Edgard A. Pimentel}
\author[E. Sousa]{Erc\'ilia Sousa}

\address{CMUC, Department of Mathematics, University of Coimbra, 3000-143 Coimbra, Portugal}
\email{ortenilton@mat.uc.pt}
\email{epimentel@uc.pt}
\email{ecs@mat.uc.pt}

\date{\today}


\begin{abstract}
We study a nonlocal vanishing viscosity method for Hamilton--Jacobi equations driven by a nonsymmetric stable operator of order $2s\in(1,2)$. We extend the nonlinear adjoint method to this setting by establishing a nonlocal Bochner identity, pointwise interpolation inequalities, and a weighted estimate, none of which requires the kernel to be symmetric. As a first consequence, we recover the uniform convergence rate, with explicit dependence on time. Our main result concerns convergence in Lebesgue spaces. The key ingredient is a weak-type estimate at the critical integrability threshold, which we transfer to the vanishing viscosity error through a duality argument. Explicit examples establish the optimality of these rates, including the logarithmic correction, in the class of convex Hamiltonians depending only on the gradient and Lipschitz-continuous, semiconcave initial data. The exponents are consistent with their local counterparts, and do not depend on the anisotropy of the kernel.
\end{abstract}

\maketitle

\section{Introduction}\label{sec_intro}

We consider the nonlocal Hamilton--Jacobi (HJ) equation
\begin{equation}\label{eq_main}
	\partial_t u^\varepsilon + H(Du^\varepsilon,x) = \varepsilon\, \mathcal{L} u^\varepsilon \hspace{.3in}\mbox{in}\hspace{.1in}\mathbb{T}^d\times(0,T),
\end{equation}
equipped with the initial condition $u^\varepsilon(x,0)=u_0(x)$, for $x\in\mathbb{T}^d$. Here, $H:\mathbb{R}^d\times\mathbb{T}^d\to\mathbb{R}$ is the Hamiltonian, $\mathcal{L}$ is a nonsymmetric stable operator of order $2s\in(1,2)$, and $\varepsilon\in(0,1)$ is fixed, though arbitrary. As $\varepsilon\to 0$, the nonlocal term in \eqref{eq_main} vanishes, and one formally recovers the first-order problem
\begin{equation}\label{eq_limit}
	\partial_t u^0 + H(Du^0,x) = 0 \hspace{.3in}\mbox{in}\hspace{.1in}\mathbb{T}^d\times(0,T),
\end{equation}
with $u^0(x,0)=u_0(x)$. We examine the rate at which $u^\varepsilon$ converges to the viscosity solution $u^0$ of \eqref{eq_limit} in $L^p$-spaces, for $p\in[1,\infty]$. Our analysis builds upon an extension of the nonlinear adjoint method to the nonlocal, nonsymmetric setting.

The operator $\mathcal{L}$ is given by
\[
	\mathcal{L}\varphi(x)\coloneqq \int_{\mathbb{R}^d}\Big(\varphi(x+z)-\varphi(x)-z\cdot D\varphi(x)\mathbf{1}_{\{|z|\leq 1\}}\Big)\frac{1+\sigma\cdot\theta_z}{|z|^{d+2s}}\,\mathrm{d} z,
\]
where $\theta_z\coloneqq z/|z|$ and $\sigma\in\mathbb{R}^d$, with $|\sigma|\leq 1$, is a fixed vector encoding the anisotropy of the model. If $\sigma=0$, the operator $\mathcal{L}$ is a negative multiple of the fractional Laplacian $(-\Delta)^s$. If $\sigma\neq 0$, however, $\mathcal{L}$ is no longer self-adjoint, and its odd part behaves as a drift of fractional order. For the regularity theory and the integration by parts formulas associated with nonsymmetric stable operators, we refer the reader to \cite{DRSV}.

The vanishing viscosity method is at the core of the theory of viscosity solutions \cite{CL83}. In the local case, when $\varepsilon\mathcal{L}$ is replaced with $\varepsilon\Delta$, it is well known that $u^\varepsilon\to u^0$ locally uniformly, with a rate of order $\varepsilon^{1/2}$ for Lipschitz-continuous initial data; see \cite{CL84,Sou}. For strictly convex Hamiltonians and semiconcave initial data, the rate improves to order $\varepsilon$ in $L^1$; see \cite[Theorem 2.2]{LT}, and \cite{Kruzhkov} for uniformly convex Hamiltonians. The analysis in \cite{LT} is a multidimensional counterpart of the theory for scalar conservation laws put forward in \cite{Tadmor}.

In \cite{Evans}, L. C. Evans introduces the nonlinear adjoint method. The cornerstone of this approach is the analysis of the adjoint of the linearised viscous equation. Among its consequences is a new proof of the $\varepsilon^{1/2}$-rate, which does not require the Hamiltonian to be convex. This proof relies on three ingredients. The first one is the Bochner identity
\[
	Du\cdot D(\Delta u)=\Delta\left(\frac12|Du|^2\right)-\left|D^2u\right|^2.
\]
The second one is the elementary inequality $|\Delta u|\leq\sqrt{d}\,\left|D^2u\right|$; see, for instance, \cite[Eq. (1)]{Goffi}. We notice that no pointwise inequality of this form is available in our setting; see \cite{SWZ} and the discussion in Section \ref{subsec_interp}. The third ingredient is an estimate for the Hessian of the solutions, weighted by the solution to the adjoint equation. For related developments, we refer the reader to \cite{Tran11,CGT}.

More recently, the authors in \cite{CGM} combine the adjoint method with duality arguments to derive quantitative and qualitative properties of the solutions. Concerning the vanishing viscosity method, their findings include a one-sided rate of order $\varepsilon$ in the sup-norm \cite[Theorem 4.6]{CGM}, and a rate of order $\varepsilon$ in $L^1$ for semiconcave solutions \cite[Theorem 4.14]{CGM}. An interpolation argument then yields a rate of order $\varepsilon^{\frac12+\frac1{2p}}$ in $L^p$; see \cite[Corollary 4.17]{CGM}.

Nonlocal regularisations of first-order HJ equations have also been studied in the literature. In \cite{Imbert}, the author examines \eqref{eq_main} in the whole space, for $\sigma=0$, with bounded and Lipschitz-continuous initial data. The author proves that the problem has a unique solution, which is twice differentiable in space and once in time, and establishes the error estimate
\[
	\left\|u^\varepsilon(\cdot,t)-u^0(\cdot,t)\right\|_{L^\infty(\mathbb{R}^d)}\leq C\varepsilon^{\frac{1}{2s}}\sqrt t.
\]
The exponent of $\varepsilon$ in this estimate is optimal; see \cite[Theorem 6 and Remarks 7]{Imbert}. The regularity result relies on Duhamel's formula and on the properties of the kernel associated with the fractional Laplacian. The error estimate follows from a doubling of variables argument. In \cite{DI}, the authors extend these findings to operators of any order in $(0,2)$. In particular, they prove error estimates comparable to $\varepsilon$ if the order of the operator is smaller than one, and of order $\varepsilon|\ln\varepsilon|$ in the critical case; see \cite[Theorem 6]{DI}.

Our contribution is two-fold. First, we extend the nonlinear adjoint method to the nonlocal problem \eqref{eq_main}. Then we combine the method with duality arguments, in the spirit of \cite{CGM}, and produce convergence rates in Lebesgue spaces. Our arguments do not rely on the symmetry of the kernel defining $\mathcal{L}$.

To extend the adjoint method, we establish nonlocal counterparts of its three building blocks. We start with a Bochner-type identity for $\mathcal{L}$, written in terms of the carr\'e du champ operator; see \cite{Garofalo}. Namely,
\[
	Du\cdot\mathcal{L}(Du)=\mathcal{L}\left(\frac12|Du|^2\right)-\mathscr{D}[u],\hspace{.3in}\mathscr{D}[u](x)\coloneqq \frac12\int_{\mathbb{R}^d}|Du(x+z)-Du(x)|^2K(z)\,\mathrm{d} z,
\]
where $K$ is the kernel of $\mathcal{L}$. Here, the quantity $\mathscr{D}[u]$ plays the role of $\left|D^2u\right|^2$. Then we prove pointwise interpolation inequalities, controlling $|\mathcal{L} u|$ in terms of $\mathscr{D}[u]$ and lower-order quantities. Unlike their local counterparts, these inequalities involve either the sup-norm or the Lipschitz constant of $u$. These lower-order terms reflect the nonlocal character of the operator, since $\mathcal{L} u(x)$ depends on the values of $u$ far from $x$. The third ingredient is a weighted estimate of the form
\[
	\varepsilon\int_0^{T}\int_{\mathbb{T}^d}\mathscr{D}[u^\varepsilon]\rho^\varepsilon\,\mathrm{d} x\,\mathrm{d} t\leq C,
\]
where $\rho^\varepsilon$ solves the adjoint equation. Our first main result reads as follows.

\begin{theorem}[Convergence rate in $L^\infty$]\label{thm_main1}
Let $u^\varepsilon$ and $u^\eta$ be the solutions to \eqref{eq_main} associated with the parameters $\varepsilon$ and $\eta$, with the same initial datum $u_0$. Suppose Assumptions [A\ref{A_sub}] and [A\ref{A_H}], stated in Section \ref{subsec_assump}, are in force. There exist constants $\varepsilon^*\in(0,1]$ and $C>0$ such that
\begin{equation}\label{eq_main1a}
	\left\|u^\varepsilon(\cdot,t)-u^\eta(\cdot,t)\right\|_{L^\infty(\mathbb{T}^d)}\leq C\left(2s\,t^{\frac{1}{2s}}\left(\varepsilon^{\frac{1}{2s}}-\eta^{\frac{1}{2s}}\right)+t(\varepsilon-\eta)\right),
\end{equation}
for every $t\in[0,T]$ and $0<\eta\leq\varepsilon\leq\varepsilon^*$. Consequently,
\begin{equation}\label{eq_main1b}
	\left\|u^\varepsilon(\cdot,t)-u^0(\cdot,t)\right\|_{L^\infty(\mathbb{T}^d)}\leq 2sC\left((\varepsilon t)^{\frac{1}{2s}}+\varepsilon t\right),
\end{equation}
for every $t\in[0,T]$ and $\varepsilon\in(0,\varepsilon^*]$. The constant $\varepsilon^*$ depends only on $d$ and $s$, whereas $C$ depends only on $d$, $s$, $|\sigma|$, $T$, $H$, and $u_0$.
\end{theorem}

The inequality in \eqref{eq_main1a} is the integrated form of a bound for the derivative, with respect to the viscosity parameter, of the pairing of $u^\varepsilon(\cdot,t)$ with an arbitrary smooth probability density $\alpha$. Namely,
\[
	\left|\frac{\,\mathrm{d}}{\,\mathrm{d}\varepsilon}\int_{\mathbb{T}^d}u^\varepsilon(x,t)\alpha(x)\,\mathrm{d} x\right|\leq C\left(t^{\frac{1}{2s}}\varepsilon^{-\frac{2s-1}{2s}}+t\right),
\]
which is the natural outcome of the adjoint method; see \eqref{eq_proof1c}.

For $\sigma=0$, the exponent $1/(2s)$ in \eqref{eq_main1b} is the one in \cite[Theorem 6]{Imbert} and \cite[Theorem 6]{DI}. This exponent is optimal in the class of Lipschitz-continuous initial data, to which Theorem \ref{thm_main1} extends if the Hamiltonian does not depend on the space variable; see \cite[Remarks 7]{Imbert}, Remark \ref{rem_Hp} and Proposition \ref{prop_optimal}. Hence, the nonlinear adjoint method captures the optimal exponent in the nonlocal setting. We emphasise that the interest of Theorem \ref{thm_main1} is in the method. Our argument is of a different nature when compared with the doubling of variables in \cite{Imbert,DI}. It accommodates nonsymmetric operators and produces explicit constants. In addition, it yields the dependence of the estimate on time. Notice that, for small times, the power $t^{1/(2s)}$ in \eqref{eq_main1b} improves upon the factor $\sqrt t$ in \cite[Theorem 6]{Imbert}; see Remark \ref{rem_sharp}.

As $s\to1$, the exponent in \eqref{eq_main1b} converges to $1/2$, which is the exponent in \cite[Theorem 2.2]{Evans}. Moreover, once written in terms of the normalised operator $c_{d,s}\mathcal{L}$, our interpolation inequalities recover $|\Delta u|\leq\sqrt d\,\left|D^2u\right|$ in that limit, including the constant; see Remark \ref{rem_limit}. These are consistency properties of the exponents and of the inequalities. We do not examine the limit $s\to1$ at the level of the solutions, and the constants in our estimates are not uniform with respect to $s$.

Our second main result concerns the rate of convergence in Lebesgue spaces. It requires the Hamiltonian to be convex; neither strict nor uniform convexity is needed. Set
\[
	p_s\coloneqq \frac{1}{2s-1}\in(1,\infty).
\]

\begin{theorem}[Convergence rates in $L^p$]\label{thm_main2}
Let $u^\varepsilon$ and $u^\eta$ be the solutions to \eqref{eq_main} associated with the parameters $\varepsilon$ and $\eta$, with the same initial datum $u_0$. Suppose Assumptions [A\ref{A_sub}]-[A\ref{A_conv}], stated in Section \ref{subsec_assump}, are in force. Let $\varepsilon^*$ be the constant in Theorem \ref{thm_main1}.
\begin{enumerate}
	\item[(i)] For every $p\in[1,p_s)$, there exists $C_p>0$ such that
	\begin{equation}\label{eq_main2a}
		\left\|u^\varepsilon-u^\eta\right\|_{L^\infty(0,T;L^p(\mathbb{T}^d))}\leq C_p(\varepsilon-\eta),
	\end{equation}
	for every $0\leq\eta\leq\varepsilon\leq\varepsilon^*$.
	\item[(ii)] There exists $C>0$ such that
	\begin{equation}\label{eq_main2w}
		\left|\left\{x\in\mathbb{T}^d\;:\;|u^\varepsilon(x,t)-u^\eta(x,t)|>\lambda\right\}\right|\leq\left(\frac{C(\varepsilon-\eta)}{\lambda}\right)^{p_s},
	\end{equation}
	for every $\lambda>0$, $t\in[0,T]$ and $0\leq\eta\leq\varepsilon\leq\varepsilon^*$.
	\item[(iii)] For every $p\in[p_s,\infty)$, there exists $C_p>0$ such that
	\begin{equation}\label{eq_main2b}
		\left\|u^\varepsilon-u^\eta\right\|_{L^\infty(0,T;L^p(\mathbb{T}^d))}\leq
		\begin{cases}
			C_p\,(\varepsilon-\eta)^{\frac{p+1}{2sp}}&\hspace{.2in}\mbox{if}\hspace{.1in}p>p_s\\
			C_p\,(\varepsilon-\eta)\left(1+\left|\ln(\varepsilon-\eta)\right|\right)^{\frac{1}{p_s}}&\hspace{.2in}\mbox{if}\hspace{.1in}p=p_s,
		\end{cases}
	\end{equation}
	for every $0\leq\eta<\varepsilon\leq\varepsilon^*$.
\end{enumerate}
The constants $C$ and $C_p$ depend only on $p$, $d$, $s$, $|\sigma|$, $T$, $H$ and $u_0$.
\end{theorem}

In brief, the error in $L^p$ is bounded by a multiple of $\varepsilon$ raised to the power
\[
	\min\left\{1,\frac{p+1}{2sp}\right\},
\]
with a logarithmic correction at $p=p_s$; these exponents are sharp, in the sense described below. The three estimates concern the difference of two solutions, and the case $\eta=0$ bounds the vanishing viscosity error. For $0\leq\eta<\varepsilon\leq\varepsilon^*$, the inequality in \eqref{eq_main2w} states that the normalised error $(u^\varepsilon-u^\eta)/(\varepsilon-\eta)$ is bounded in the weak $L^{p_s}$-space, uniformly in the parameters; the estimates in $L^p$, for $p\geq p_s$, follow by combining this fact with Theorem \ref{thm_main1}. In the local setting, the rate of order $\varepsilon$ is available in $L^1$; see \cite{LT}. Theorem \ref{thm_main2} shows that, in the nonlocal case, it holds in the whole range $1\leq p<p_s$. As $s\to1$, we have $p_s\to1$ and the exponent in \eqref{eq_main2b} becomes $\frac12+\frac1{2p}$, which is the exponent obtained in the local setting; see \cite[Corollary 4.17]{CGM}. The constants that our proof produces in Theorem \ref{thm_main2}-(ii) and (iii) are not uniform as $s\to1$, since the threshold $p_s$ approaches the endpoint $p=1$, where weak-type estimates do not yield integrability. Combined with Theorem \ref{thm_main2}-(i), however, our estimates recover the local ones, including the rate of order $\varepsilon$ in $L^1$, with constants which remain bounded as $s\to1$. We prove this fact for the normalised operator, and Hamiltonians which do not depend on the space variable; see Remark \ref{rem_limitLp}. We also notice that an interpolation between the endpoints $p=1$ and $p=\infty$ would produce the exponent $\frac{2s+p-1}{2sp}$, which is strictly smaller than the one in Theorem \ref{thm_main2}, for $1<p<\infty$.

The proof of Theorem \ref{thm_main2} is based on a duality argument. The difference $u^\varepsilon-u^\eta$ solves a linear equation, with a source term proportional to $(\varepsilon-\eta)\mathcal{L} u^\varepsilon$. We test this equation against the solution $\rho$ to the corresponding adjoint problem, with terminal data in $L^{p'}$. This reduces the problem to the control of $\rho$ in $L^{p'}$ and of $\mathcal{L} u^\varepsilon$ in $L^p$. The former stems from a one-sided bound on the divergence of the drift in the adjoint equation; it is at this point that convexity and semiconcavity play a critical role. Concerning the latter, semiconcavity ensures that the gradient of $u^\varepsilon$ is a bounded function of bounded variation, uniformly in $\varepsilon$. Hence, it has fractional differentiability of order $1/p$ in $L^p$, in the sense of Nikol'skii. Because $\mathcal{L}$ acts on $Du^\varepsilon$ as an operator of order $2s-1$, the quantity $\mathcal{L} u^\varepsilon$ is bounded in $L^p$, uniformly in $\varepsilon$, if $2s-1<1/p$. This is the origin of the threshold $p_s$. At the threshold, $\mathcal{L} u^\varepsilon$ is bounded in the weak $L^{p_s}$-space; see Lemma \ref{lem_weak}. We transfer this information to the error by testing the equation against adjoint variables whose terminal data are normalised indicator functions of the level sets of the error. This yields \eqref{eq_main2w}, which we combine with Theorem \ref{thm_main1}.

The exponents in Theorems \ref{thm_main1} and \ref{thm_main2} are optimal, in the following sense. If the Hamiltonian does not depend on the space variable, both theorems extend to Lipschitz-continuous and semiconcave initial data; see Remarks \ref{rem_Hp} and \ref{rem_Hp2}. In this class, we examine the transport of a profile with a corner. We prove that the error is bounded from below by $c\,\varepsilon^{\frac{1}{2s}}$ in the sup-norm, and by $c\,\varepsilon^{\frac{p+1}{2sp}}$ in $L^p$, if $p>p_s$; if $p=p_s$, the lower bound in $L^p$ is $c\,\varepsilon|\ln\varepsilon|^{\frac1{p_s}}$. For $p<p_s$, a lower bound of order $\varepsilon$ holds for smooth initial data. These facts are the subject of Proposition \ref{prop_optimal}. Hence, for convex Hamiltonians not depending on the space variable, and semiconcave Lipschitz-continuous initial data, Theorem \ref{thm_main2} is sharp for every $p\in[1,\infty)$. It includes the power of the logarithm at $p=p_s$. The Hamiltonians in our examples can be chosen convex and coercive, in which case they satisfy the conditions on the Hamiltonian in Assumptions [A\ref{A_H}] and [A\ref{A_conv}]. Concerning the initial data in Assumption [A\ref{A_H}], the sharpness holds in a uniform sense. That is, no estimate with better exponents, and constants depending on the initial data only through their Lipschitz and semiconcavity constants, is available. We do not address the optimality of the exponents for a fixed smooth initial datum, with constants depending on higher-order norms; see Remark \ref{rem_optimal}.

For uniformly convex Hamiltonians which do not depend on the space variable, we prove that the rate of order $\varepsilon$ in $L^p$ remains available for merely Lipschitz-continuous initial data, in a range of parameters; see Proposition \ref{prop_lipdata}. Moreover, in the one-dimensional setting, the gradients of the solutions converge in $L^1$ with the optimal rate $\varepsilon^{1/(2s)}$; see Proposition \ref{prop_grad1d}.

The lower bounds rely on the linear problem obtained from \eqref{eq_main} with $H(p)=e\cdot p$, for a unit vector $e$, and initial data depending on a single coordinate direction $\nu$. A modification of this Hamiltonian outside the range of the gradients of the solutions makes it convex and coercive, without affecting the solutions. In this setting, the semigroup generated by $\mathcal{L}$ reduces to a one-dimensional stable law, and the anisotropy enters only through the scalar quantity $\mu\coloneqq \sigma\cdot\nu$. The reduction is established in the whole space, for an arbitrary direction; the choice of a coordinate direction ensures the periodicity of the profiles. Within the family of kernels under consideration, the exponents are determined by the order of the operator and the regularity of the data. They do not depend on the anisotropy, which affects only the constants.

The remainder of the paper is organised as follows. Section \ref{sec_prelim} details our main assumptions and gathers preliminary material. Section \ref{sec_adjoint} puts forward the nonlocal ingredients of the adjoint method. The proof of Theorem \ref{thm_main1} is the subject of Section \ref{sec_proof1}. In Section \ref{sec_Lp} we detail the proof of Theorem \ref{thm_main2} and discuss some of its consequences. Section \ref{sec_semigroup} examines the semigroup generated by $\mathcal{L}$. In Section \ref{sec_optimal} we address the optimality of the exponents. Finally, in Appendix \ref{sec_appendix} we establish the well-posedness and the regularity of the solutions to \eqref{eq_main}, as well as the properties of the adjoint problem used in the paper.

\section{Preliminaries}\label{sec_prelim}

In this section we detail the main assumptions used in the paper and collect a few preliminaries. We identify functions defined on the torus $\mathbb{T}^d$ with $\mathbb{Z}^d$-periodic functions defined on $\mathbb{R}^d$. We denote by $\omega_{d-1}$ the $(d-1)$-dimensional Hausdorff measure of the unit sphere $\mathbb{S}^{d-1}$.

\subsection{Main assumptions}\label{subsec_assump}

We start with a restriction on the order of the operator $\mathcal{L}$.

\begin{assumption}[Subcritical regime]\label{A_sub}
We suppose $s\in\left(1/2,1\right)$.
\end{assumption}

Under Assumption [A\ref{A_sub}], the diffusion dominates the first-order term $H(Du,x)$ in the semigroup estimates leading to the local solvability of \eqref{eq_main} in the classical sense; see Proposition \ref{prop_wp}. Global existence requires, in addition, the a priori bounds for the gradient detailed below; see Corollary \ref{cor_global}. We continue with the conditions on the Hamiltonian and the initial datum.

\begin{assumption}[Hamiltonian and initial datum]\label{A_H}
We suppose $H\in C^2(\mathbb{R}^d\times\mathbb{T}^d)$ satisfies
\[
	\lim_{|p|\to\infty}\,\inf_{x\in\mathbb{T}^d}\left(\frac12H(p,x)^2+D_xH(p,x)\cdot p\right)=+\infty.
\]
In addition, we suppose $u_0\in C^2(\mathbb{T}^d)$.
\end{assumption}

A typical example of a Hamiltonian satisfying [A\ref{A_H}] is
\[
	H(p,x)\coloneqq a(x)\left(1+|p|^2\right)^{\frac m2}+V(x),
\]
for $m>1$, and $a,V\in C^2(\mathbb{T}^d)$, with $a$ bounded from below by a positive constant. The condition in [A\ref{A_H}] is the one used in the classical Bernstein method; see \cite[Section 1.7]{Tran}. The regularity of the initial datum in [A\ref{A_H}] is used to establish classical solvability and uniform bounds for $\partial_tu^\varepsilon$ and $Du^\varepsilon$. If the Hamiltonian does not depend on the space variable, it can be relaxed to Lipschitz continuity; see Remark \ref{rem_Hp}.

Our last assumption is required only in the analysis of the rates in Lebesgue spaces.

\begin{assumption}[Convexity]\label{A_conv}
We suppose $p\mapsto H(p,x)$ is convex, for every $x\in\mathbb{T}^d$.
\end{assumption}

The role of Assumption [A\ref{A_conv}] is to ensure that the semiconcavity of the initial datum propagates to the solutions to \eqref{eq_main}, uniformly with respect to $\varepsilon$; see Proposition \ref{prop_semiconc} and \eqref{eq_unifsemic}. In general, the semiconcavity constant we obtain for the solutions grows exponentially with respect to the time horizon, at a rate determined by the mixed derivatives $D^2_{xp}H$. It grows at most linearly in two cases. The first one is that of separable Hamiltonians $H(p,x)=H_1(p)+V(x)$. The second one is that of Hamiltonians which are locally uniformly convex with respect to $p$.

\subsection{Nonsymmetric stable operators}\label{subsec_operators}

We proceed with the definition of the operator $\mathcal{L}$.

\begin{definition}[Nonsymmetric stable operator]\label{def_L}
Let $s\in(1/2,1)$ and fix $\sigma\in\mathbb{R}^d$, with $|\sigma|\leq1$. For $\varphi\in C^2_b(\mathbb{R}^d)$, we define
\begin{equation}\label{eq_L}
	\mathcal{L}\varphi(x)\coloneqq \int_{\mathbb{R}^d}\Big(\varphi(x+z)-\varphi(x)-z\cdot D\varphi(x)\mathbf{1}_{\{|z|\leq1\}}\Big)K(z)\,\mathrm{d} z,
\end{equation}
where
\[
	K(z)\coloneqq \frac{a(\theta_z)}{|z|^{d+2s}},\hspace{.3in}a(\theta)\coloneqq 1+\sigma\cdot\theta,\hspace{.3in}\theta_z\coloneqq \frac{z}{|z|}\in\mathbb{S}^{d-1}.
\]
\end{definition}

Because $|\sigma|\leq1$, we have $0\leq K(z)\leq2|z|^{-d-2s}$, and the integral in \eqref{eq_L} converges absolutely. The operator $\mathcal{L}$ annihilates constants and commutes with translations; in particular, it preserves preiodicity. We write $K=K_e+K_o$, where
\[
	K_e(z)\coloneqq |z|^{-d-2s}\hspace{.3in}\mbox{and}\hspace{.3in}K_o(z)\coloneqq (\sigma\cdot z)|z|^{-d-2s-1}
\]
are the even and odd parts of the kernel, respectively, and denote by $\mathcal{L}_e$ and $\mathcal{L}_o$ the corresponding operators. Since the compensator does not contribute to the principal value defining the fractional Laplacian, we have
\begin{equation}\label{eq_fraclap}
	\mathcal{L}_e\varphi=-\frac{1}{c_{d,s}}(-\Delta)^s\varphi.
\end{equation}
Here, $c_{d,s}>0$ is the normalising constant for which the symbol of $(-\Delta)^s$ is $|\xi|^{2s}$; see \cite{DNPV}. In particular, $\mathcal{L}$ is a negative multiple of the fractional Laplacian if $\sigma=0$. The symbol of $\mathcal{L}$ is computed in Lemma \ref{lem_symbol}. Its even part is a negative multiple of $|\xi|^{2s}$, whereas its odd part comprises a drift of fractional order $2s$ and a local drift, in the direction of $\sigma$. The local drift stems from the truncation of the compensator in \eqref{eq_L}. Indeed, because $2s>1$, we have
\[
	\mathcal{L}\varphi(x)=\int_{\mathbb{R}^d}\Big(\varphi(x+z)-\varphi(x)-z\cdot D\varphi(x)\Big)K(z)\,\mathrm{d} z+\frac{\omega_{d-1}}{d(2s-1)}\,\sigma\cdot D\varphi(x).
\]
The first term on the right-hand side of the preceding identity is the generator of a strictly stable process of order $2s$, whereas the second one is a constant drift. Hence, strictly speaking, $\mathcal{L}$ is a stable operator up to a first-order term; we refer to it as a nonsymmetric stable operator nonetheless.

Following \cite{DRSV}, we define the adjoint $\mathcal{L}^*$ as in \eqref{eq_L}, with $K(z)$ replaced with $K(-z)$. Hence, $\mathcal{L}^*=\mathcal{L}_e-\mathcal{L}_o$, and $\mathcal{L}^*=\mathcal{L}$ if $\sigma=0$. A change of variables in \eqref{eq_L} and Fubini's Theorem ensure that
\begin{equation}\label{eq_duality}
	\int_{\mathbb{T}^d}\mathcal{L}\varphi(x)\psi(x)\,\mathrm{d} x=\int_{\mathbb{T}^d}\varphi(x)\mathcal{L}^*\psi(x)\,\mathrm{d} x,
\end{equation}
for every $\varphi,\psi\in C^2(\mathbb{T}^d)$. By taking $\psi\equiv1$ in \eqref{eq_duality}, and arguing similarly for $\mathcal{L}^*$, we conclude that
\begin{equation}\label{eq_zeroav}
	\int_{\mathbb{T}^d}\mathcal{L}\varphi(x)\,\mathrm{d} x=\int_{\mathbb{T}^d}\mathcal{L}^*\varphi(x)\,\mathrm{d} x=0,
\end{equation}
for every $\varphi\in C^2(\mathbb{T}^d)$. Finally, if $\varphi\in C^2_b(\mathbb{R}^d)$ attains its maximum at $x^*$, the integrands defining $\mathcal{L}\varphi(x^*)$ and $\mathcal{L}^*\varphi(x^*)$ are nonpositive; hence,
\begin{equation}\label{eq_maxprinciple}
	\mathcal{L}\varphi(x^*)\leq0\hspace{.3in}\mbox{and}\hspace{.3in}\mathcal{L}^*\varphi(x^*)\leq0.
\end{equation}
The reverse inequalities hold at points of minimum.

\subsection{Solutions, semiconcavity and the adjoint equation}\label{subsec_solutions}

Under Assumptions [A\ref{A_sub}] and [A\ref{A_H}], for every $\varepsilon\in(0,\varepsilon^*]$, where $\varepsilon^*$ is the constant in Theorem \ref{thm_main1}, there exists a unique classical solution $u^\varepsilon$ to \eqref{eq_main} with $u^\varepsilon (x,0)=u_0(x)$. Moreover, $u^\varepsilon\in C([0,T];C^2(\mathbb{T}^d))\cap C((0,T];C^3(\mathbb{T}^d))$, and a comparison principle for classical sub- and supersolutions is available. These facts are the subject of Proposition \ref{prop_wp} and Corollary \ref{cor_global}. In the case $\sigma=0$, and for the problem in the whole space, we refer the reader to \cite[Theorems 3 and 4]{Imbert}; see also \cite[Theorem 3]{DI}. Viscosity solutions to \eqref{eq_limit} are understood in the usual sense \cite{CL83}. For viscosity solutions to nonlocal equations, we refer the reader to \cite{BI}.

The central object in our analysis is the solution to the adjoint of the linearisation of \eqref{eq_main}. Fix $t_1\in(0,T]$ and let $\alpha\in C^\infty(\mathbb{T}^d)$ be a probability density. Given a vector field $b:\mathbb{T}^d\times[0,t_1]\to\mathbb{R}^d$, we consider the backward problem
\begin{equation}\label{eq_adjoint}
	\begin{cases}
		-\partial_t\rho-\operatorname{div}(b\,\rho)=\varepsilon\mathcal{L}^*\rho&\hspace{.2in}\mbox{in}\hspace{.1in}\mathbb{T}^d\times(0,t_1)\\
		\rho(\cdot,t_1)=\alpha&\hspace{.2in}\mbox{in}\hspace{.1in}\mathbb{T}^d.
	\end{cases}
\end{equation}
Solutions to \eqref{eq_adjoint} are understood in the mild sense detailed in Section \ref{subsec_appadj}, which requires only the continuity of the vector field. In the proof of Theorem \ref{thm_main1} we take $b\coloneqq D_pH(Du^\varepsilon,x)$, and denote by $\rho^\varepsilon$ the corresponding solution. The properties of the solutions to \eqref{eq_adjoint} used in that proof are gathered in the next lemma, which is part of Proposition \ref{prop_adjoint}.

\begin{lemma}[Properties of the adjoint problem]\label{lem_rho}
Let $b\in C(\mathbb{T}^d\times[0,t_1];\mathbb{R}^d)$ be continuously differentiable with respect to $x$, with $D_xb\in C(\mathbb{T}^d\times[0,t_1])$. Then there exists a unique solution $\rho$ to \eqref{eq_adjoint}. Moreover,
\[
	\rho\geq0\hspace{.3in}\mbox{and}\hspace{.3in}\int_{\mathbb{T}^d}\rho(x,t)\,\mathrm{d} x=1,
\]
for every $t\in[0,t_1]$. Finally, let $w\in C(\mathbb{T}^d\times[0,t_1])$ be such that $\partial_tw$, $Dw$ and $D^2w$ are continuous in $\mathbb{T}^d\times(0,t_1]$. Suppose that $Dw$ and $\partial_tw+b\cdot Dw-\varepsilon\mathcal{L} w$ are bounded in $\mathbb{T}^d\times(0,t_1]$. Then
\begin{equation}\label{eq_dualityformula}
	\int_{\mathbb{T}^d}w(x,t_1)\alpha(x)\,\mathrm{d} x=\int_{\mathbb{T}^d}w(x,0)\rho(x,0)\,\mathrm{d} x+\int_0^{t_1}\int_{\mathbb{T}^d}\big(\partial_tw+b\cdot Dw-\varepsilon\mathcal{L} w\big)\rho\,\mathrm{d} x\,\mathrm{d} t.
\end{equation}
\end{lemma}

\section{Nonlocal ingredients of the adjoint method}\label{sec_adjoint}

We start with the Bochner identity, and proceed with two pointwise interpolation inequalities for the operator $\mathcal{L}$. Then we produce uniform bounds for the solutions to \eqref{eq_main} and establish a weighted estimate involving the solutions to the adjoint equation.

\subsection{The nonlocal Bochner identity}\label{subsec_bochner}

Following \cite{Garofalo}, we consider the carr\'e du champ operator associated with $\mathcal{L}$.

\begin{definition}[Carr\'e du champ]\label{def_gamma}
For $u,v\in C^2_b(\mathbb{R}^d)$, we define
\[
	\Gamma(u,v)(x)\coloneqq \frac12\left[\mathcal{L}(uv)(x)-v(x)\mathcal{L} u(x)-u(x)\mathcal{L} v(x)\right].
\]
If $u=v$, we write $\Gamma(u)(x)\coloneqq \Gamma(u,u)(x)$.
\end{definition}

For $u\in C^1(\mathbb{R}^d)$, we also set
\[
	\mathscr{D}[u](x)\coloneqq \frac12\int_{\mathbb{R}^d}|Du(x+z)-Du(x)|^2K(z)\,\mathrm{d} z\in[0,\infty].
\]
The next lemma is the nonlocal, nonsymmetric variant of the Bochner identity. In our setting, the quantity $\mathscr{D}[u]$ plays the role of the square of the norm of the Hessian.

\begin{lemma}[Nonlocal Bochner identity]\label{lem_bochner}
Let $v\in C^2_b(\mathbb{R}^d)$. Then
\begin{equation}\label{eq_bochner1}
	\mathcal{L}\left(\frac12v^2\right)(x)=v(x)\mathcal{L} v(x)+\Gamma(v)(x),
\end{equation}
with
\[
	\Gamma(v)(x)=\frac12\int_{\mathbb{R}^d}|v(x+z)-v(x)|^2K(z)\,\mathrm{d} z\geq0.
\]
In addition, if $u\in C^3_b(\mathbb{R}^d)$, we have
\begin{equation}\label{eq_bochner2}
	Du\cdot\mathcal{L}(Du)=\mathcal{L}\left(\frac12|Du|^2\right)-\mathscr{D}[u].
\end{equation}
\end{lemma}

\begin{proof}
The integrals defining $\mathcal{L}(uv)(x)$, $\mathcal{L} u(x)$ and $\mathcal{L} v(x)$ converge absolutely; hence, we can combine them under a single integral sign. Since  the terms involving the compensator cancel out,  Definition \ref{def_gamma} yields
\[
	\begin{split}
		\Gamma(u,v)(x)&=\frac12\int_{\mathbb{R}^d}\Big(u(x+z)v(x+z)-v(x)u(x+z)-u(x)v(x+z)+u(x)v(x)\Big)K(z)\,\mathrm{d} z\\
			&=\frac12\int_{\mathbb{R}^d}\big(u(x+z)-u(x)\big)\big(v(x+z)-v(x)\big)K(z)\,\mathrm{d} z.
	\end{split}
\]
By taking $u=v$ in the preceding identity, we obtain \eqref{eq_bochner1}. To verify \eqref{eq_bochner2}, we apply \eqref{eq_bochner1} to $v\coloneqq u_{x_k}$, for $k=1,\ldots,d$, and add the resulting identities. The linearity of $\mathcal{L}$ gives
\[
	\mathcal{L}\left(\frac12|Du|^2\right)=\sum_{k=1}^du_{x_k}\mathcal{L}(u_{x_k})+\sum_{k=1}^d\Gamma(u_{x_k})=Du\cdot\mathcal{L}(Du)+\mathscr{D}[u],
\]
and the proof is complete.
\end{proof}

The symmetry of the kernel plays no role in the proof of Lemma \ref{lem_bochner}; it suffices to have $K\geq0$.

\subsection{Interpolation inequalities}\label{subsec_interp}

In what follows we establish the nonlocal analogue of the inequality $|\Delta u|\leq\sqrt d\,\left|D^2u\right|$. We set
\begin{equation}\label{eq_constants}
	C_1\coloneqq \frac{1}{1+s}\left(\frac{\omega_{d-1}}{1-s}\right)^{\frac12},\hspace{.25in}C_2\coloneqq \frac{\omega_{d-1}}{d(2s-1)},\hspace{.25in}C_3\coloneqq \frac{\omega_{d-1}}{s},
\end{equation}
and
\[
	\begin{split}
		A_1\coloneqq \left[\left(\frac{2s}{1-s}\right)^{\frac{1-s}{1+s}}+\left(\frac{1-s}{2s}\right)^{\frac{2s}{1+s}}\right]C_1^{\frac{2s}{1+s}}C_3^{\frac{1-s}{1+s}},\quad
		A_2\coloneqq \left[\left(\frac{2s-1}{1-s}\right)^{\frac{1-s}{s}}+\left(\frac{1-s}{2s-1}\right)^{\frac{2s-1}{s}}\right]C_1^{\frac{2s-1}{s}}C_2^{\frac{1-s}{s}}.
	\end{split}
\]

\begin{proposition}[Pointwise interpolation inequality]\label{prop_interp}
Let $u\in C^1(\mathbb{R}^d)\cap L^\infty(\mathbb{R}^d)$ and $M\coloneqq \|u\|_{L^\infty(\mathbb{R}^d)}$. Let $x\in\mathbb{R}^d$ be such that $\mathscr{D}[u](x)<\infty$ and denote $P\coloneqq |Du(x)|$. Then the integral defining $\mathcal{L} u(x)$ in \eqref{eq_L} converges absolutely and
\begin{equation}\label{eq_interp}
	|\mathcal{L} u(x)|\leq A_1M^{\frac{1-s}{1+s}}\,\mathscr{D}[u](x)^{\frac{s}{1+s}}+A_2\left(|\sigma|P\right)^{\frac{1-s}{s}}\mathscr{D}[u](x)^{\frac{2s-1}{2s}}+C_2|\sigma|P.
\end{equation}
In addition,
\begin{equation}\label{eq_interp_rough}
	|\mathcal{L} u(x)|\leq C_3M+C_1\,\mathscr{D}[u](x)^{\frac12}.
\end{equation}
In particular, if $\sigma=0$, we have
\begin{equation}\label{eq_interp_sym}
	\left|(-\Delta)^su(x)\right|\leq c_{d,s}A_1M^{\frac{1-s}{1+s}}\,\mathscr{D}[u](x)^{\frac{s}{1+s}}.
\end{equation}
\end{proposition}
\begin{proof}
Set $\mathfrak{d}\coloneqq \mathscr{D}[u](x)^{1/2}\in[0,\infty)$. We split the proof into five steps.

\medskip

\noindent{\bf Step 1 - }Fix $\delta>0$. We change the radius of the compensator in \eqref{eq_L} from $1$ to $\delta$, and write
\[
	\mathcal{L} u(x)=I_{\rm in}(\delta)+I_{\rm out}(\delta)-Du(x)\cdot b_\delta,
\]
where
\[
	\begin{split}
		I_{\rm in}(\delta)&\coloneqq \int_{\{|z|\leq\delta\}}\big(u(x+z)-u(x)-z\cdot Du(x)\big)K(z)\,\mathrm{d} z,\\
		I_{\rm out}(\delta)&\coloneqq \int_{\{|z|>\delta\}}\big(u(x+z)-u(x)\big)K(z)\,\mathrm{d} z,
	\end{split}
\]
and
\[
	b_\delta\coloneqq \int_{\mathbb{R}^d}z\left(\mathbf{1}_{\{|z|\leq1\}}-\mathbf{1}_{\{|z|\leq\delta\}}\right)K(z)\,\mathrm{d} z=\frac{\omega_{d-1}}{d}\cdot\frac{\delta^{1-2s}-1}{2s-1}\,\sigma.
\]
We notice that $b_\delta=0$ if $\sigma=0$ or $\delta=1$. We also stress that $\delta$ is not restricted to the interval $(0,1]$. If $\delta>1$, the difference of the indicator functions in the definition of $b_\delta$ equals $-\mathbf{1}_{\{1<|z|\leq\delta\}}$, and the formula for $b_\delta$ remains unchanged.

\medskip

\noindent{\bf Step 2 - }Now we estimate $I_{\rm in}(\delta)$ and the drift term. Because $u\in C^1(\mathbb{R}^d)$, we have
\[
	u(x+z)-u(x)-z\cdot Du(x)=\int_0^1z\cdot\big(Du(x+\tau z)-Du(x)\big)\,\mathrm{d}\tau.
\]
Since $K\geq0$, Tonelli's Theorem and the Cauchy--Schwarz inequality yield
\[
	\int_{\{|z|\leq\delta\}}\big|u(x+z)-u(x)-z\cdot Du(x)\big|K(z)\,\mathrm{d} z\leq\left(\int_{\{|z|\leq\delta\}}|z|^2K(z)\,\mathrm{d} z\right)^{\frac12}\int_0^1E(\tau)^{\frac12}\,\mathrm{d}\tau,
\]
where
\[
	E(\tau)\coloneqq \int_{\{|z|\leq\delta\}}|Du(x+\tau z)-Du(x)|^2K(z)\,\mathrm{d} z.
\]
Concerning the first factor, the contribution of the odd part of the kernel vanishes by symmetry. Then
\[
	\int_{\{|z|\leq\delta\}}|z|^2K(z)\,\mathrm{d} z=\omega_{d-1}\int_0^\delta r^{1-2s}\,\mathrm{d} r=\frac{\omega_{d-1}}{2-2s}\,\delta^{2-2s}.
\]
To estimate $E(\tau)$, we perform the change of variables $w\coloneqq \tau z$ and use the homogeneity of the kernel, $K(w/\tau)=\tau^{d+2s}K(w)$, to obtain
\[
	E(\tau)=\tau^{2s}\int_{\{|w|\leq\tau\delta\}}|Du(x+w)-Du(x)|^2K(w)\,\mathrm{d} w\leq2\tau^{2s}\mathfrak{d}^2.
\]
By combining the preceding inequalities and recalling \eqref{eq_constants}, we conclude that
\[
	\begin{split}
		|I_{\rm in}(\delta)|&\leq\int_{\{|z|\leq\delta\}}\big|u(x+z)-u(x)-z\cdot Du(x)\big|K(z)\,\mathrm{d} z
			\leq\left(\frac{\omega_{d-1}}{1-s}\right)^{\frac12}\delta^{1-s}\,\mathfrak{d}\int_0^1\tau^s\,\mathrm{d}\tau=C_1\,\mathfrak{d}\,\delta^{1-s}.
	\end{split}
\]
Finally, we examine the drift term. In view of the definition of $C_2$ in \eqref{eq_constants}, the formula for $b_\delta$ in Step 1 reads $b_\delta=C_2\left(\delta^{1-2s}-1\right)\sigma$. Because $|Du(x)\cdot\sigma|\leq|\sigma|P$ and $|\delta^{1-2s}-1|\leq\delta^{1-2s}+1$, we get
\[
	|Du(x)\cdot b_\delta|=C_2\left|\delta^{1-2s}-1\right||Du(x)\cdot\sigma|\leq C_2|\sigma|P\,\delta^{1-2s}+C_2|\sigma|P.
\]

\medskip

\noindent{\bf Step 3 - }Next, we examine $I_{\rm out}(\delta)$; we get
\[
	|I_{\rm out}(\delta)|\leq\int_{\{|z|>\delta\}}\big|u(x+z)-u(x)\big|K(z)\,\mathrm{d} z\leq2M\omega_{d-1}\int_\delta^\infty r^{-1-2s}\,\mathrm{d} r=C_3M\delta^{-2s}.
\]
The estimates in Steps 2 and 3, with $\delta=1$, ensure that the integral defining $\mathcal{L} u(x)$ converges absolutely. In addition, by taking $\delta=1$ in Steps 1--3, and recalling that $b_1=0$, we obtain \eqref{eq_interp_rough}.

\medskip

\noindent{\bf Step 4 - }We consider the case $\mathfrak{d}=0$. It follows from Steps 1-3 that
\[
	|\mathcal{L} u(x)|\leq C_2|\sigma|P\,\delta^{1-2s}+C_2|\sigma|P+C_3M\delta^{-2s},
\]
for every $\delta>0$. Because $2s>1$, by letting $\delta\to\infty$ we get $|\mathcal{L} u(x)|\leq C_2|\sigma|P$, which is \eqref{eq_interp} in this case. In the sequel, we suppose $0<\mathfrak{d}<\infty$.

\medskip

\noindent{\bf Step 5 - }We optimise with respect to $\delta$. The decomposition in Step 1 and the triangle inequality give
\[
	|\mathcal{L} u(x)|\leq|I_{\rm in}(\delta)|+|Du(x)\cdot b_\delta|+|I_{\rm out}(\delta)|.
\]
Hence, the estimates in Steps 2 and 3 yield
\[
	|\mathcal{L} u(x)|\leq C_1\,\mathfrak{d}\,\delta^{1-s}+C_2|\sigma|P\,\delta^{1-2s}+C_3M\delta^{-2s}+C_2|\sigma|P,
\]
for every $\delta>0$. The second and the fourth terms on the right-hand side of the preceding inequality stem from the bound for the drift term in Step 2; the former depends on $\delta$, whereas the latter does not. We denote by $f_1$, $f_2$ and $f_3$ the terms depending on $\delta$; that is,
\[
	f_1(\delta)\coloneqq C_1\,\mathfrak{d}\,\delta^{1-s},\hspace{.3in}f_2(\delta)\coloneqq C_2|\sigma|P\delta^{1-2s},\hspace{.3in}f_3(\delta)\coloneqq C_3M\delta^{-2s}.
\]
In this notation, we have
\[
	|\mathcal{L} u(x)|\leq f_1(\delta)+f_2(\delta)+f_3(\delta)+C_2|\sigma|P,
\]
for every $\delta>0$. Because $s\in(1/2,1)$, the function $f_1$ is increasing, whereas $f_2$ and $f_3$ are nonincreasing. We also notice that $M>0$; otherwise, $u\equiv0$ and $\mathfrak{d}=0$. We minimise $f_1+f_3$ and $f_1+f_2$ separately.

We start with $f_1+f_3$. For $\delta>0$, we have
\[
	(f_1+f_3)'(\delta)=(1-s)C_1\mathfrak{d}\,\delta^{-s}-2sC_3M\delta^{-1-2s}=\delta^{-1-2s}\Big((1-s)C_1\mathfrak{d}\,\delta^{1+s}-2sC_3M\Big).
\]
The term in parentheses is increasing with respect to $\delta$, and vanishes at
\[
	\delta_1\coloneqq \left(\frac{2s}{1-s}\cdot\frac{C_3M}{C_1\mathfrak{d}}\right)^{\frac{1}{1+s}}.
\]
Hence, $(f_1+f_3)'$ is negative in $(0,\delta_1)$ and positive in $(\delta_1,\infty)$; that is, $f_1+f_3$ attains its minimum at $\delta_1$. Since $1-\frac{1-s}{1+s}=\frac{2s}{1+s}$ and $1-\frac{2s}{1+s}=\frac{1-s}{1+s}$, we have
\[
	\begin{split}
		f_1(\delta_1)&=C_1\mathfrak{d}\left(\frac{2s}{1-s}\cdot\frac{C_3M}{C_1\mathfrak{d}}\right)^{\frac{1-s}{1+s}}=\left(\frac{2s}{1-s}\right)^{\frac{1-s}{1+s}}\left(C_1\mathfrak{d}\right)^{\frac{2s}{1+s}}\left(C_3M\right)^{\frac{1-s}{1+s}},\\
		f_3(\delta_1)&=C_3M\left(\frac{2s}{1-s}\cdot\frac{C_3M}{C_1\mathfrak{d}}\right)^{-\frac{2s}{1+s}}=\left(\frac{1-s}{2s}\right)^{\frac{2s}{1+s}}\left(C_1\mathfrak{d}\right)^{\frac{2s}{1+s}}\left(C_3M\right)^{\frac{1-s}{1+s}}.
	\end{split}
\]
By adding these identities, and recalling the definition of $A_1$, we obtain
\[
	f_1(\delta_1)+f_3(\delta_1)=A_1M^{\frac{1-s}{1+s}}\mathfrak{d}^{\frac{2s}{1+s}}=:B_1.
\]

Next, we consider $f_1+f_2$ in the case $|\sigma|P>0$. For $\delta>0$, we have
\[
	\begin{split}
		(f_1+f_2)'(\delta)&=(1-s)C_1\mathfrak{d}\,\delta^{-s}-(2s-1)C_2|\sigma|P\delta^{-2s}=\delta^{-2s}\Big((1-s)C_1\mathfrak{d}\,\delta^{s}-(2s-1)C_2|\sigma|P\Big).
	\end{split}
\]
As before, the term in parentheses is increasing with respect to $\delta$, and vanishes at
\[
	\delta_2\coloneqq \left(\frac{2s-1}{1-s}\cdot\frac{C_2|\sigma|P}{C_1\mathfrak{d}}\right)^{\frac{1}{s}};
\]
hence, $f_1+f_2$ attains its minimum at $\delta_2$. Since $1-\frac{1-s}{s}=\frac{2s-1}{s}$ and $1-\frac{2s-1}{s}=\frac{1-s}{s}$, we have
\[
	\begin{split}
		f_1(\delta_2)&=C_1\mathfrak{d}\left(\frac{2s-1}{1-s}\cdot\frac{C_2|\sigma|P}{C_1\mathfrak{d}}\right)^{\frac{1-s}{s}}=\left(\frac{2s-1}{1-s}\right)^{\frac{1-s}{s}}\left(C_1\mathfrak{d}\right)^{\frac{2s-1}{s}}\left(C_2|\sigma|P\right)^{\frac{1-s}{s}},\\
		f_2(\delta_2)&=C_2|\sigma|P\left(\frac{2s-1}{1-s}\cdot\frac{C_2|\sigma|P}{C_1\mathfrak{d}}\right)^{-\frac{2s-1}{s}}=\left(\frac{1-s}{2s-1}\right)^{\frac{2s-1}{s}}\left(C_1\mathfrak{d}\right)^{\frac{2s-1}{s}}\left(C_2|\sigma|P\right)^{\frac{1-s}{s}}.
	\end{split}
\]
Therefore, the definition of $A_2$ gives
\[
	f_1(\delta_2)+f_2(\delta_2)=A_2\left(|\sigma|P\right)^{\frac{1-s}{s}}\mathfrak{d}^{\frac{2s-1}{s}}=:B_2.
\]

We are now in a position to choose $\delta$. Suppose first $|\sigma|P>0$, and set $\delta_*\coloneqq \max\{\delta_1,\delta_2\}$. Because $f_1$ is increasing, whereas $f_2$ and $f_3$ are nonincreasing, we have
\[
	f_3(\delta_*)\leq f_3(\delta_1),\hspace{.3in}f_2(\delta_*)\leq f_2(\delta_2),\hspace{.3in}f_1(\delta_*)=\max\{f_1(\delta_1),f_1(\delta_2)\}\leq f_1(\delta_1)+f_1(\delta_2).
\]
By taking $\delta\coloneqq \delta_*$, we conclude that
\[
	\begin{split}
		|\mathcal{L} u(x)|&\leq f_1(\delta_*)+f_2(\delta_*)+f_3(\delta_*)+C_2|\sigma|P\\
			&\leq\big(f_1(\delta_1)+f_3(\delta_1)\big)+\big(f_1(\delta_2)+f_2(\delta_2)\big)+C_2|\sigma|P\\
			&=B_1+B_2+C_2|\sigma|P.
	\end{split}
\]
If $|\sigma|P=0$, we have $f_2\equiv0$; then we take $\delta\coloneqq \delta_1$ and obtain $|\mathcal{L} u(x)|\leq B_1$. Since $\mathfrak{d}^{\frac{2s}{1+s}}=\mathscr{D}[u](x)^{\frac{s}{1+s}}$ and $\mathfrak{d}^{\frac{2s-1}{s}}=\mathscr{D}[u](x)^{\frac{2s-1}{2s}}$, the preceding inequalities amount to \eqref{eq_interp}. For $\sigma=0$, the inequality in \eqref{eq_interp_sym} follows from \eqref{eq_interp} and \eqref{eq_fraclap}.
\end{proof}

\begin{remark}[The limit $s\to1$]\label{rem_limit}
The inequality in \eqref{eq_interp_sym} is consistent with the local theory, including the constant. Indeed, set $\mathscr{D}_s[u]\coloneqq c_{d,s}\mathscr{D}[u]$ and $C_{d,s}\coloneqq c_{d,s}^{\frac{1}{1+s}}A_1$; then \eqref{eq_interp_sym} becomes
\[
	\left|(-\Delta)^su(x)\right|\leq C_{d,s}M^{\frac{1-s}{1+s}}\,\mathscr{D}_s[u](x)^{\frac{s}{1+s}}.
\]
Let $u$ be a function in the Schwartz class. Then $(-\Delta)^su\to-\Delta u$, as $s\to1$; see \cite[Corollary 1.15]{PST}, and also \cite[Proposition 4.4]{DNPV}. Hence, Lemma \ref{lem_bochner}, \eqref{eq_fraclap} and the local Bochner identity ensure that
\[
	\mathscr{D}_s[u]=Du\cdot(-\Delta)^s(Du)-(-\Delta)^s\left(\frac12|Du|^2\right)\longrightarrow\left|D^2u\right|^2,
\]
as $s\to1$. In addition, $\frac{s}{1+s}\to\frac12$ and $\frac{1-s}{1+s}\to0$. As for the constant, we have $C_1^2=\omega_{d-1}(1+s)^{-2}(1-s)^{-1}$ and $C_3=\omega_{d-1} s^{-1}$. Thus,
\[
	\begin{split}
		C_{d,s}=&\left(\frac{c_{d,s}}{s(1-s)}\right)^{\frac{1}{1+s}}\left(\frac{\omega_{d-1}}{(1+s)^2}\right)^{\frac{s}{1+s}}s^{\frac{1}{1+s}}(1-s)^{\frac{1-s}{1+s}}\left(\frac{\omega_{d-1}}{s}\right)^{\frac{1-s}{1+s}}\left[\left(\frac{2s}{1-s}\right)^{\frac{1-s}{1+s}}+\left(\frac{1-s}{2s}\right)^{\frac{2s}{1+s}}\right].
	\end{split}
\]
Recall that $c_{d,s}/(s(1-s))\to4d/\omega_{d-1}$, as $s\to1$; see \cite[Corollary 4.2]{DNPV}. Also, the factors in the preceding expression, except for the first two, converge to $1$. Then we conclude that
\[
	\lim_{s\to1}C_{d,s}=\left(\frac{4d}{\omega_{d-1}}\right)^{\frac12}\left(\frac{\omega_{d-1}}{4}\right)^{\frac12}=\sqrt d.
\]
That is, by letting $s\to1$ in \eqref{eq_interp_sym}, we recover the inequality $|\Delta u|\leq\sqrt d\,\left|D^2u\right|$.

\end{remark}

The inequality in \eqref{eq_interp} controls the tail of the operator through the sup-norm of $u$; if $\sigma\neq0$, the change in the radius of the compensator produces, in addition, lower-order terms involving $|Du(x)|$. If $u$ is Lipschitz-continuous, the tail of the operator can be estimated more efficiently, which lowers the exponent of $\mathscr{D}[u]$. This fact is the subject of the next proposition; it is the key to the optimal exponent in Theorem \ref{thm_main1}. For a bounded function $u$, we denote $\operatorname{osc} u\coloneqq \sup u-\inf u$. Set
\[
	C_4\coloneqq \frac{\omega_{d-1}}{2s-1}\left(1+\frac{|\sigma|}{d}\right)\hspace{.3in}\mbox{and}\hspace{.3in}A_3\coloneqq \left[\left(\frac{2s-1}{1-s}\right)^{\frac{1-s}{s}}+\left(\frac{1-s}{2s-1}\right)^{\frac{2s-1}{s}}\right]C_1^{\frac{2s-1}{s}}C_4^{\frac{1-s}{s}}.
\]

\begin{proposition}[Interpolation inequality for Lipschitz functions]\label{prop_interp_lip}
Let $u\in C^1(\mathbb{R}^d)\cap W^{1,\infty}(\mathbb{R}^d)$, and set $\Lambda\coloneqq \|Du\|_{L^\infty(\mathbb{R}^d)}$. Let $x\in\mathbb{R}^d$ be such that $\mathscr{D}[u](x)<\infty$. Then
\begin{equation}\label{eq_interp_lip}
	|\mathcal{L} u(x)|\leq A_3\,\Lambda^{\frac{1-s}{s}}\,\mathscr{D}[u](x)^{\frac{2s-1}{2s}}+\frac{\omega_{d-1}}{2s}\operatorname{osc} u.
\end{equation}
\end{proposition}

\begin{proof}
First, $\mathcal{L}$ annihilates constants. Also, $\mathscr{D}[u]$ is invariant by the addition of constants. Hence, we can apply \eqref{eq_interp_rough} to $u-\frac12(\sup u+\inf u)$ to get
\begin{equation}\label{eq_interp_rough2}
	|\mathcal{L} u(x)|\leq C_1\mathfrak{d}+\frac{\omega_{d-1}}{2s}\operatorname{osc} u.
\end{equation}
If $\Lambda=0$ or $\mathfrak{d}=0$, the result follows from \eqref{eq_interp_rough2}; hence, we suppose $\Lambda>0$ and $0<\mathfrak{d}<\infty$. Fix $\delta\in(0,1]$. Because $|u(x+z)-u(x)|\leq\min\{\Lambda|z|,\operatorname{osc} u\}$, we have
\[
	\begin{split}
		|I_{\rm out}(\delta)|&\leq\Lambda\int_{\{\delta<|z|\leq1\}}|z|K(z)\,\mathrm{d} z+\operatorname{osc} u\int_{\{|z|>1\}}K(z)\,\mathrm{d} z\\
			&=\frac{\omega_{d-1}\Lambda}{2s-1}\left(\delta^{1-2s}-1\right)+\frac{\omega_{d-1}}{2s}\operatorname{osc} u.
	\end{split}
\]
In addition, $|Du(x)\cdot b_\delta|\leq C_2|\sigma|\Lambda\left(\delta^{1-2s}-1\right)$. These inequalities, combined with the estimate for $I_{\rm in}(\delta)$ in Step 2 of the proof of Proposition \ref{prop_interp}, yield
\[
	|\mathcal{L} u(x)|\leq C_1\,\mathfrak{d}\,\delta^{1-s}+C_4\Lambda\,\delta^{1-2s}+\frac{\omega_{d-1}}{2s}\operatorname{osc} u,
\]
for every $\delta\in(0,1]$. As before, the function $\delta\mapsto C_1\mathfrak{d}\delta^{1-s}+C_4\Lambda\delta^{1-2s}$ attains its minimum in $(0,\infty)$ at
\[
	\delta_3\coloneqq \left(\frac{2s-1}{1-s}\cdot\frac{C_4\Lambda}{C_1\mathfrak{d}}\right)^{\frac1s}.
\]
Its minimum value is $A_3\Lambda^{\frac{1-s}{s}}\mathfrak{d}^{\frac{2s-1}{s}}$. If $\delta_3\leq1$, we take $\delta\coloneqq \delta_3$ in the preceding inequality and obtain \eqref{eq_interp_lip}. Otherwise, we resort to \eqref{eq_interp_rough2}; since $\delta_3>1$, we have $C_1\mathfrak{d}\leq C_1\mathfrak{d}\delta_3^{1-s}\leq A_3\Lambda^{\frac{1-s}{s}}\mathfrak{d}^{\frac{2s-1}{s}}$, and \eqref{eq_interp_lip} follows also in this case.
\end{proof}

Under the scaling $u\mapsto u(\lambda\,\cdot)$, the terms involving $\mathscr{D}[u]$ in \eqref{eq_interp} and \eqref{eq_interp_lip} have the same homogeneity $\lambda^{2s}$ as the nonlocal part of $\mathcal{L} u$. The remaining terms account for the truncation of the compensator and for the tail of the kernel. Arguing as in Remark \ref{rem_limit}, one verifies that \eqref{eq_interp_lip} recovers the inequality $|\Delta u|\leq\sqrt d\,\left|D^2u\right|$, as $s\to1$. We notice that the oscillation, rather than the sup-norm, appears in \eqref{eq_interp_lip}. For periodic functions, we have $\operatorname{osc} u\leq\frac{\sqrt d}{2}\Lambda$; hence, the right-hand side of \eqref{eq_interp_lip} depends on $u$ only through $\Lambda$ and $\mathscr{D}[u](x)$.

\subsection{Uniform bounds}\label{subsec_bounds}

Next we produce bounds for the solutions to \eqref{eq_main} uniform in $\varepsilon$. We resort to the Bernstein method, and follow closely \cite[Theorem 1.25]{Tran}. The novelty lies in the treatment of the nonlocal term, as we combine the Bochner identity in Lemma \ref{lem_bochner} with \eqref{eq_interp_rough}.

\begin{proposition}[Uniform bounds]\label{prop_bounds}
Let $u^\varepsilon$ be a solution to \eqref{eq_main}, agreeing with $u_0$ at $t=0$. Suppose Assumptions [A\ref{A_sub}] and [A\ref{A_H}] are in force. There exist constants $\varepsilon^*\in(0,1]$, $M>0$, and $C_L>0$ such that
\[
	\left\|u^\varepsilon\right\|_{L^\infty(\mathbb{T}^d\times[0,T])}\leq M\hspace{.3in}\mbox{and}\hspace{.3in}\left\|\partial_tu^\varepsilon\right\|_{L^\infty(\mathbb{T}^d\times[0,T])}+\left\|Du^\varepsilon\right\|_{L^\infty(\mathbb{T}^d\times[0,T])}\leq C_L,
\]
for every $\varepsilon\in(0,\varepsilon^*]$. In addition, $\varepsilon^*=\varepsilon^*(d,s)$, while $M$ and $C_L$ depend only on $d$, $s$, $|\sigma|$, $T$, $H$ and $u_0$.
\end{proposition}

\begin{proof}
Let $u^\varepsilon$ be the solution to \eqref{eq_main} given by Proposition \ref{prop_wp}, defined in $\mathbb{T}^d\times[0,\tau]$, for some $\tau\in(0,T]$. We establish the bounds in the statement in $\mathbb{T}^d\times[0,\tau]$, with constants which do not depend on $\tau$; hence Proposition \ref{prop_wp}-(iii), ensures that $u^\varepsilon$ is defined in $\mathbb{T}^d\times[0,T]$. For ease of notation, we write $T$ instead of $\tau$. We split the proof into three steps.

\medskip

\noindent{\bf Step 1 - }We start with the bounds for $u^\varepsilon$ and $\partial_tu^\varepsilon$. Because $u_0\in C^2(\mathbb{T}^d)$, there exists $\bar C>0$ such that
\[
	\left|H(Du_0(x),x)-\varepsilon\mathcal{L} u_0(x)\right|\leq\left\|H(Du_0,\cdot)\right\|_{L^\infty(\mathbb{T}^d)}+\left\|\mathcal{L} u_0\right\|_{L^\infty(\mathbb{T}^d)}=:\bar C,
\]
for every $x\in\mathbb{T}^d$ and $\varepsilon\in(0,1]$. Hence, the functions $\psi^\pm(x,t)\coloneqq u_0(x)\pm \bar Ct$ are a supersolution and a subsolution to \eqref{eq_main}, respectively. The comparison principle yields
\[
	u_0(x)-\bar Ct\leq u^\varepsilon(x,t)\leq u_0(x)+\bar Ct,
\]
for every $(x,t)\in\mathbb{T}^d\times[0,T]$. Also, for $h>0$, the function $u^\varepsilon(\cdot,\cdot+h)$ solves \eqref{eq_main} with initial datum $u^\varepsilon(\cdot,h)$. A further application of the comparison principle implies
\[
	\left\|u^\varepsilon(\cdot,t+h)-u^\varepsilon(\cdot,t)\right\|_{L^\infty(\mathbb{T}^d)}\leq\left\|u^\varepsilon(\cdot,h)-u_0\right\|_{L^\infty(\mathbb{T}^d)}\leq \bar Ch.
\]
Therefore, $|\partial_tu^\varepsilon|\leq \bar C$ in $\mathbb{T}^d\times[0,T]$.

\medskip

\noindent{\bf Step 2 - }Now we derive an inequality for $\psi\coloneqq \frac12|Du^\varepsilon|^2$. Differentiate \eqref{eq_main} with respect to $x_k$, which is possible in light of Proposition \ref{prop_wp}-(ii); because $\mathcal{L}$ commutes with translations, we have $\partial_{x_k}(\mathcal{L} u^\varepsilon)=\mathcal{L}(u^\varepsilon_{x_k})$. Multiplying the resulting equation by $u^\varepsilon_{x_k}$, summing with respect to $k$, and resorting to \eqref{eq_bochner2}, we get
\begin{equation}\label{eq_bern1}
	\partial_t\psi+D_pH\cdot D\psi+D_xH\cdot Du^\varepsilon=\varepsilon\mathcal{L}\psi-\varepsilon\mathscr{D}[u^\varepsilon],
\end{equation}
where $D_pH$ and $D_xH$ are evaluated at $(Du^\varepsilon(x,t),x)$. We use \eqref{eq_interp_rough} to bound $\mathscr{D}[u^\varepsilon]$ from below. Indeed, it follows from that inequality and Step 1 that
\[
	(\mathcal{L} u^\varepsilon)^2\leq2C_3^2M^2+2C_1^2\,\mathscr{D}[u^\varepsilon];
\]
hence,
\[
	-\varepsilon\mathscr{D}[u^\varepsilon]\leq-\frac{\varepsilon}{2C_1^2}(\mathcal{L} u^\varepsilon)^2+\frac{C_3^2}{C_1^2}M^2.
\]
Set
\[
	\varepsilon^*\coloneqq \min\left\{1,\frac{1}{2C_1^2}\right\}.
\]
For $\varepsilon\in(0,\varepsilon^*]$, we have $\varepsilon/(2C_1^2)\geq\varepsilon^2$. Therefore, \eqref{eq_main} and $|\partial_tu^\varepsilon|\leq \bar C$ yield
\[
	-\varepsilon\mathscr{D}[u^\varepsilon]\leq-\left(\varepsilon\mathcal{L} u^\varepsilon\right)^2+\frac{C_3^2}{C_1^2}M^2=-\left(\partial_tu^\varepsilon+H(Du^\varepsilon,x)\right)^2+\frac{C_3^2}{C_1^2}M^2\leq-\frac12H(Du^\varepsilon,x)^2+\tilde C,
\]
where $\tilde C\coloneqq \bar C^2+C_3^2M^2/C_1^2$. By combining the preceding inequality with \eqref{eq_bern1}, we obtain
\begin{equation}\label{eq_bern2}
	\partial_t\psi+D_pH\cdot D\psi-\varepsilon\mathcal{L}\psi+\frac12H(Du^\varepsilon,x)^2+D_xH\cdot Du^\varepsilon\leq\tilde C\hspace{.3in}\mbox{in}\hspace{.1in}\mathbb{T}^d\times(0,T].
\end{equation}

\medskip

\noindent{\bf Step 3 - }Let $(x_0,t_0)\in\mathbb{T}^d\times[0,T]$ be a point of maximum for $\psi$. If $t_0=0$, we get $\|Du^\varepsilon\|_{L^\infty}\leq\|Du_0\|_{L^\infty}$. Suppose otherwise; then $D\psi(x_0,t_0)=0$ and $\partial_t\psi(x_0,t_0)\geq0$. In addition, the inequality in \eqref{eq_maxprinciple} ensures that $\mathcal{L}\psi(x_0,t_0)\leq0$. By evaluating \eqref{eq_bern2} at $(x_0,t_0)$, we conclude that
\[
	\frac12H(p_0,x_0)^2+D_xH(p_0,x_0)\cdot p_0\leq\tilde C,\hspace{.3in}\mbox{with}\hspace{.3in}p_0\coloneqq Du^\varepsilon(x_0,t_0).
\]
Because of the coercivity condition in [A\ref{A_H}], there exists $R_0>0$, depending only on $H$ and $\tilde C$, such that $|p_0|\leq R_0$. Hence, $\|Du^\varepsilon\|_{L^\infty}\leq\max\{\|Du_0\|_{L^\infty},R_0\}$. By setting $C_L\coloneqq \bar C+\max\{\|Du_0\|_{L^\infty},R_0\}$, we complete the proof.
\end{proof}

\subsection{A weighted estimate}\label{subsec_weighted}

The next result is the nonlocal counterpart of the weighted Hessian estimate in \cite[Theorem 2.1]{Evans}. In what follows, $\varepsilon^*$, $M$ and $C_L$ are the constants in Proposition \ref{prop_bounds}, and we set
\begin{equation}\label{eq_CH}
	C_H\coloneqq \sup\left\{|D_xH(p,x)|\;\big|\;|p|\leq C_L,\;x\in\mathbb{T}^d\right\}.
\end{equation}

\begin{proposition}[Weighted estimate]\label{prop_weighted}
Fix $\varepsilon\in(0,\varepsilon^*]$. Let $\rho^\varepsilon$ be the solution to \eqref{eq_adjoint}, with $b\coloneqq D_pH(Du^\varepsilon,x)$, terminal instant $t_1\in(0,T]$ and terminal condition $\alpha\in C^\infty(\mathbb{T}^d)$. Suppose Assumptions [A\ref{A_sub}] and [A\ref{A_H}] are in force. Then
\begin{equation}\label{eq_weighted}
	\varepsilon\int_0^{t_1}\int_{\mathbb{T}^d}\mathscr{D}[u^\varepsilon]\rho^\varepsilon\,\mathrm{d} x\,\mathrm{d} t\leq C_E\coloneqq \frac12\left\|Du_0\right\|^2_{L^\infty(\mathbb{T}^d)}+C_HC_LT.
\end{equation}
\end{proposition}

\begin{proof}
Set $\psi\coloneqq \frac12|Du^\varepsilon|^2$. As in the proof of Proposition \ref{prop_bounds}, we have
\[
	\partial_t\psi+D_pH\cdot D\psi-\varepsilon\mathcal{L}\psi=-D_xH\cdot Du^\varepsilon-\varepsilon\mathscr{D}[u^\varepsilon]
\]
in $\mathbb{T}^d\times(0,t_1]$. Because $u^\varepsilon\in C([0,T];C^2(\mathbb{T}^d))$, the right-hand side of the preceding equation is bounded, and so is $D\psi$. Hence, the duality formula in \eqref{eq_dualityformula}, applied to $w\coloneqq \psi$, yields
\[
	\begin{split}
		\varepsilon\int_0^{t_1}\int_{\mathbb{T}^d}\mathscr{D}[u^\varepsilon]\rho^\varepsilon\,\mathrm{d} x\,\mathrm{d} t=&\int_{\mathbb{T}^d}\psi(x,0)\rho^\varepsilon(x,0)\,\mathrm{d} x-\int_{\mathbb{T}^d}\psi(x,t_1)\alpha(x)\,\mathrm{d} x-\int_0^{t_1}\int_{\mathbb{T}^d}D_xH\cdot Du^\varepsilon\rho^\varepsilon\,\mathrm{d} x\,\mathrm{d} t.
	\end{split}
\]
We estimate the three terms on the right-hand side of the preceding equality. Because of Lemma \ref{lem_rho}, the first one is bounded from above by $\frac12\|Du_0\|^2_{L^\infty(\mathbb{T}^d)}$. The second one is nonpositive, since $\psi\geq0$ and $\alpha\geq0$. Finally, Proposition \ref{prop_bounds}, \eqref{eq_CH} and Lemma \ref{lem_rho} imply that the third term is bounded by $C_HC_Lt_1$.
\end{proof}

\section{Proof of Theorem \ref{thm_main1}}\label{sec_proof1}

In the sequel, we detail the proof of Theorem \ref{thm_main1}.

\begin{proof}[Proof of Theorem \ref{thm_main1}]
Let $\varepsilon^*$ and $C_L$ be the constants in Proposition \ref{prop_bounds}, and $C_E$ be as in \eqref{eq_weighted}. For ease of presentation, we split the proof into four steps.

\medskip

\noindent{\bf Step 1 - }Fix $t_1\in(0,T]$, a probability density $\alpha\in C^\infty(\mathbb{T}^d)$, and $\varepsilon\in(0,\varepsilon^*)$. For $h\neq0$ such that $\varepsilon+h\in(0,\varepsilon^*]$, set
\[
	z_h\coloneqq \frac{u^{\varepsilon+h}-u^\varepsilon}{h}.
\]
Then $z_h(\cdot,0)=0$ and
\[
	\partial_tz_h+b_h\cdot Dz_h-\varepsilon\mathcal{L} z_h=\mathcal{L} u^{\varepsilon+h}\hspace{.3in}\mbox{in}\hspace{.1in}\mathbb{T}^d\times(0,T],
\]
where
\[
	b_h(x,t)\coloneqq \int_0^1D_pH\big(\lambda Du^{\varepsilon+h}(x,t)+(1-\lambda)Du^\varepsilon(x,t),x\big)\,\mathrm{d}\lambda.
\]
Let $\rho_h$ be the solution to \eqref{eq_adjoint} with $b\coloneqq b_h$. The duality formula in \eqref{eq_dualityformula} yields
\[
	\int_{\mathbb{T}^d}z_h(x,t_1)\alpha(x)\,\mathrm{d} x=\int_0^{t_1}\int_{\mathbb{T}^d}\mathcal{L} u^{\varepsilon+h}\rho_h\,\mathrm{d} x\,\mathrm{d} t.
\]

\medskip

\noindent{\bf Step 2 - }Next, we let $h\to0$ in the preceding identity. This passage to the limit relies on three facts. First, because of Lemma \ref{lem_contdep}, we have $u^{\varepsilon+h}\to u^\varepsilon$ in $C([0,T];C^2(\mathbb{T}^d))$, as $h\to0$. In particular,
\[
	Du^{\varepsilon+h}\to Du^\varepsilon\hspace{.3in}\mbox{and}\hspace{.3in}\mathcal{L} u^{\varepsilon+h}\to\mathcal{L} u^\varepsilon,
\]
uniformly in $\mathbb{T}^d\times[0,T]$. Second, since $D_pH$ is uniformly continuous on compact sets, this convergence implies that the averaged drift $b_h$ converges uniformly in $\mathbb{T}^d\times[0,t_1]$ to
\[
	b_0(x,t)\coloneqq D_pH(Du^\varepsilon(x,t),x).
\]
Third, let $\rho^\varepsilon$ be the solution to \eqref{eq_adjoint} with $b\coloneqq b_0$. The stability of the adjoint problem with respect to the uniform convergence of the vector field, stated in Proposition \ref{prop_adjoint}-(i), ensures that $\rho_h\to\rho^\varepsilon$ uniformly in $\mathbb{T}^d\times[0,t_1]$. By combining these facts, we conclude that the map
\[
	\varepsilon\mapsto\int_{\mathbb{T}^d}u^\varepsilon(x,t_1)\alpha(x)\,\mathrm{d} x
\]
is differentiable in $(0,\varepsilon^*)$, and
\begin{equation}\label{eq_proof1a}
	\left|\frac{\,\mathrm{d}}{\,\mathrm{d}\varepsilon}\int_{\mathbb{T}^d}u^\varepsilon(x,t_1)\alpha(x)\,\mathrm{d} x\right|=\left|\int_0^{t_1}\int_{\mathbb{T}^d}\mathcal{L} u^\varepsilon\rho^\varepsilon\,\mathrm{d} x\,\mathrm{d} t\right|\leq\int_0^{t_1}\int_{\mathbb{T}^d}|\mathcal{L} u^\varepsilon|\rho^\varepsilon\,\mathrm{d} x\,\mathrm{d} t,
\end{equation}
since $\rho^\varepsilon\geq0$.

\medskip

\noindent{\bf Step 3 - }We proceed by estimating the right-hand side of \eqref{eq_proof1a}. Fix $(x,t)\in\mathbb{T}^d\times(0,t_1)$. We apply Proposition \ref{prop_interp_lip} to $u^\varepsilon(\cdot,t)$. Because of Proposition \ref{prop_bounds}, and since the oscillation of a periodic function is bounded by $\frac{\sqrt d}{2}$ times its Lipschitz constant, we obtain
\[
	|\mathcal{L} u^\varepsilon(x,t)|\leq A_3\,C_L^{\frac{1-s}{s}}\,\mathscr{D}[u^\varepsilon](x,t)^{\frac{2s-1}{2s}}+\frac{\sqrt d\,\omega_{d-1}}{4s}C_L.
\]
In addition, H\"older's inequality, Lemma \ref{lem_rho} and Proposition \ref{prop_weighted} yield
\[
	\int_0^{t_1}\int_{\mathbb{T}^d}\mathscr{D}[u^\varepsilon]^{\frac{2s-1}{2s}}\rho^\varepsilon\,\mathrm{d} x\,\mathrm{d} t\leq t_1^{\frac{1}{2s}}\left(\int_0^{t_1}\int_{\mathbb{T}^d}\mathscr{D}[u^\varepsilon]\rho^\varepsilon\,\mathrm{d} x\,\mathrm{d} t\right)^{\frac{2s-1}{2s}}\leq t_1^{\frac{1}{2s}}\left(\frac{C_E}{\varepsilon}\right)^{\frac{2s-1}{2s}}.
\]
By combining the preceding inequalities with \eqref{eq_proof1a}, we get
\begin{equation}\label{eq_proof1c}
	\left|\frac{\,\mathrm{d}}{\,\mathrm{d}\varepsilon}\int_{\mathbb{T}^d}u^\varepsilon(x,t_1)\alpha(x)\,\mathrm{d} x\right|\leq C\left(t_1^{\frac{1}{2s}}\varepsilon^{-\frac{2s-1}{2s}}+t_1\right),
\end{equation}
where
\begin{equation}\label{eq_constC}
	C\coloneqq \max\left\{A_3\,C_L^{\frac{1-s}{s}}\,C_E^{\frac{2s-1}{2s}},\frac{\sqrt d\,\omega_{d-1}}{4s}C_L\right\}.
\end{equation}

\medskip

\noindent{\bf Step 4 - }The estimate in \eqref{eq_proof1c} is useful because $\varepsilon^{-\frac{2s-1}{2s}}$ is integrable near the origin. Because the right-hand side of \eqref{eq_proof1c} is bounded in every compact subinterval of $(0,\varepsilon^*)$, the map in Step 2 is Lipschitz-continuous in such subintervals. In particular, it is locally absolutely continuous in $(0,\varepsilon^*)$, and the fundamental theorem of calculus applies. Moreover, it is continuous in $(0,\varepsilon^*]$, because of Lemma \ref{lem_contdep}. Hence, for $0<\varepsilon_2<\varepsilon_1\leq\varepsilon^*$, an integration with respect to $\varepsilon$ gives
\[
	\left|\int_{\mathbb{T}^d}\left(u^{\varepsilon_1}-u^{\varepsilon_2}\right)(x,t_1)\alpha(x)\,\mathrm{d} x\right|\leq C\left(2s\,t_1^{\frac{1}{2s}}\left(\varepsilon_1^{\frac{1}{2s}}-\varepsilon_2^{\frac{1}{2s}}\right)+t_1(\varepsilon_1-\varepsilon_2)\right).
\]
Because the probability density $\alpha$ and $t_1\in(0,T]$ are arbitrary, and $C$ does not depend on them, we obtain \eqref{eq_main1a}. Hence, $(u^\varepsilon)_{\varepsilon}$ converges uniformly in $\mathbb{T}^d\times[0,T]$, as $\varepsilon\to0$, to a function $U$. Proposition \ref{prop_bounds} ensures that $U$ is Lipschitz-continuous, and $U(\cdot,0)=u_0$.

We verify that $U$ is a viscosity solution to \eqref{eq_limit}. Let $\varphi\in C^2(\mathbb{T}^d\times(0,T))$ and suppose $U-\varphi$ attains a strict maximum over $\mathbb{T}^d\times[t_0-r,t_0+r]$ at $(x_0,t_0)$, where $0<t_0-r<t_0+r<T$. Let $(x_\varepsilon,t_\varepsilon)$ be a point of maximum of $u^\varepsilon-\varphi$ over the same set. The uniform convergence implies $(x_\varepsilon,t_\varepsilon)\to(x_0,t_0)$, as $\varepsilon\to0$; in particular, $|t_\varepsilon-t_0|<r$ for $\varepsilon$ sufficiently small. In this case, $\partial_tu^\varepsilon=\partial_t\varphi$ and $Du^\varepsilon=D\varphi$ at $(x_\varepsilon,t_\varepsilon)$. Moreover, $x_\varepsilon$ is a point of maximum of $u^\varepsilon(\cdot,t_\varepsilon)-\varphi(\cdot,t_\varepsilon)$ over $\mathbb{T}^d$, and \eqref{eq_maxprinciple} gives $\mathcal{L} u^\varepsilon\leq\mathcal{L}\varphi$ at $(x_\varepsilon,t_\varepsilon)$. Hence, \eqref{eq_main} yields $\partial_t\varphi+H(D\varphi,x_\varepsilon)\leq\varepsilon\mathcal{L}\varphi$ at $(x_\varepsilon,t_\varepsilon)$. Because $\mathcal{L}\varphi$ is bounded in $\mathbb{T}^d\times[t_0-r,t_0+r]$, by letting $\varepsilon\to0$ we get $\partial_t\varphi+H(D\varphi,x_0)\leq0$ at $(x_0,t_0)$. That is, $U$ is a viscosity subsolution to \eqref{eq_limit}; the supersolution property follows from an analogous argument. The uniqueness of viscosity solutions to \eqref{eq_limit} ensures that $U=u^0$. By letting $\eta\to0$ in \eqref{eq_main1a}, and recalling that $2s>1$, we obtain \eqref{eq_main1b} and complete the proof.
\end{proof}

\begin{remark}[Hamiltonians independent of the space variable]\label{rem_Hp}
If $H=H(p)$, the conclusions of Theorem \ref{thm_main1} hold for $u_0\in W^{1,\infty}(\mathbb{T}^d)$ and every $\varepsilon\in(0,1]$, without the coercivity condition in [A\ref{A_H}]. Indeed, in this case \eqref{eq_main} is invariant under translations; hence, for $h\in\mathbb{R}^d$, the function $u^\varepsilon(\cdot+h,\cdot)$ solves \eqref{eq_main} with initial datum $u_0(\cdot+h)$, and the comparison principle yields
\[
	\left\|u^\varepsilon(\cdot+h,t)-u^\varepsilon(\cdot,t)\right\|_{L^\infty(\mathbb{T}^d)}\leq\left\|u_0(\cdot+h)-u_0\right\|_{L^\infty(\mathbb{T}^d)}\leq\left\|Du_0\right\|_{L^\infty(\mathbb{T}^d)}|h|.
\]
Therefore, $\|Du^\varepsilon\|_{L^\infty}\leq\|Du_0\|_{L^\infty}$. A comparison with the functions $\pm(\|u_0\|_{L^\infty}+|H(0)|t)$ gives $\|u^\varepsilon\|_{L^\infty}\leq\|u_0\|_{L^\infty}+|H(0)|T$. Finally, because $D_xH\equiv0$, Proposition \ref{prop_weighted} holds with $C_E=\frac12\|Du_0\|^2_{L^\infty}$. Since no bound for $\partial_tu^\varepsilon$ is required in the proofs of Proposition \ref{prop_weighted} and Theorem \ref{thm_main1}, and Lemma \ref{lem_contdep} is available in $(0,\infty)$ in this setting, the claim follows through an approximation of the initial datum. In this case, the constant in \eqref{eq_constC} becomes
\[
	C=\max\left\{2^{-\frac{2s-1}{2s}}A_3,\frac{\sqrt d\,\omega_{d-1}}{4s}\right\}\left\|Du_0\right\|_{L^\infty(\mathbb{T}^d)}.
\]
The error is controlled by the Lipschitz constant of the initial datum times $(\varepsilon t)^{1/(2s)}$, up to a term of order $\varepsilon t$. In the local setting, the corresponding estimate is $\sqrt{2dT}\,\|Du_0\|_{L^\infty}\varepsilon^{1/2}$; see \cite[Theorem 4.3]{CGM}.
\end{remark}

\begin{remark}[Comparison with previous results]\label{rem_sharp}
The exponent of $\varepsilon$ in Theorem \ref{thm_main1} is optimal in the class of Lipschitz-continuous initial data, to which the theorem extends if the Hamiltonian does not depend on the space variable; see Remark \ref{rem_Hp} and Proposition \ref{prop_optimal}. For $\sigma=0$, the rate $\varepsilon^{1/(2s)}$ is the subject of \cite[Theorem 6]{Imbert} and \cite[Theorem 6]{DI}. Those results hold for bounded and Lipschitz-continuous initial data, and for a more general class of Hamiltonians; the optimality of the exponent is observed in \cite[Remarks 7]{Imbert} and \cite[Remark 9]{DI}. The arguments in those papers rely on a doubling of variables. As remarked therein, they apply to more general nonlocal operators; hence, we expect them to extend to the nonsymmetric setting.

Theorem \ref{thm_main1} recovers the optimal exponent through an argument of a different nature. It produces explicit constants; within the family of kernels under consideration, the anisotropy affects only the latter, and not the exponents. It also provides information on the dependence of the estimate on time. For small times, the power $t^{1/(2s)}$ in \eqref{eq_main1b} improves upon the factor $\sqrt t$ in \cite[Theorem 6]{Imbert}. Moreover, it matches the behaviour of the example in \cite[Remarks 7]{Imbert}, where the optimal power of $t$ is left as an open question; see the lower bound of order $(\varepsilon t)^{1/(2s)}$ in Proposition \ref{prop_optimal}-(ii). Finally, our argument does not depend on bounds for the second-order derivatives of $u^\varepsilon$ which are uniform in $\varepsilon$. Such bounds are not available in general.
\end{remark}

\begin{remark}[On the role of the Lipschitz regularity]\label{rem_supnorm}
The proof of Theorem \ref{thm_main1} relies on Proposition \ref{prop_interp_lip}, which takes advantage of the Lipschitz continuity of the solutions to estimate the tail of the operator. If one resorts to Proposition \ref{prop_interp} instead, which controls the tail through the sup-norm of the solutions, the same argument yields
\[
	\left\|u^\varepsilon-u^0\right\|_{L^\infty(\mathbb{T}^d\times[0,T])}\leq(1+s)C\varepsilon^{\frac{1}{1+s}},
\]
with
\[
	C\coloneqq A_1M^{\frac{1-s}{1+s}}T^{\frac{1}{1+s}}C_E^{\frac{s}{1+s}}+A_2\left(|\sigma|C_L\right)^{\frac{1-s}{s}}T^{\frac{1}{2s}}C_E^{\frac{2s-1}{2s}}+C_2|\sigma|C_LT.
\]
Indeed, it suffices to apply H\"older's inequality with the exponents $\frac{s}{1+s}$ and $\frac{2s-1}{2s}$, and to notice that $\frac{2s-1}{2s}<\frac{s}{1+s}$. Because $\frac{1}{1+s}<\frac{1}{2s}$, this rate is not optimal. The gap between the two exponents accounts for the information encoded in the Lipschitz regularity of the solutions. Both exponents converge to $\frac12$, as $s\to1$.
\end{remark}

\begin{remark}[General stable operators]\label{rem_general}
It is natural to consider operators of the form \eqref{eq_L} with a kernel $K$ driven by any nonnegative function $a$ defined on $\mathbb{S}^{d-1}$. We distinguish two levels of generality. The pointwise results in Section \ref{sec_adjoint} use the structure of the kernel only through its nonnegativity, its homogeneity, and the values of the integrals of $|z|^2K$, $K$ and $zK$ over balls, their complements, and annuli, respectively. Hence, Lemma \ref{lem_bochner} and Propositions \ref{prop_interp} and \ref{prop_interp_lip} hold for every nonnegative $a\in L^\infty(\mathbb{S}^{d-1})$, with $\omega_{d-1}$ replaced with $\|a\|_{L^1(\mathbb{S}^{d-1})}$, and $C_2|\sigma|$ replaced with $(2s-1)^{-1}\big|\int_{\mathbb{S}^{d-1}}\theta\,a(\theta)\,\mathrm{d}\theta\big|$. In particular, these results do not require the kernel to be positive; the case $\mathscr{D}[u](x)=0$ is covered by Step 4 in the proof of Proposition \ref{prop_interp}, which uses no information on the zero set of the kernel.

In contrast, Theorems \ref{thm_main1} and \ref{thm_main2} depend, in addition, on the well-posedness and the regularity of the solutions to the regularised problem, and on the properties of the adjoint problem. These facts require further conditions on the kernel. Suppose $a\in C^\infty(\mathbb{S}^{d-1})$ and $\inf_{\mathbb{S}^{d-1}}a>0$. Under this regularity and nondegeneracy condition, the symbol of the operator is smooth away from the origin, it is the sum of a homogeneous function of degree $2s$ and a linear one, and its real part is bounded from above by a negative multiple of $|\xi|^{2s}$. Because the arguments in Section \ref{sec_semigroup} and in Appendix \ref{sec_appendix} depend on the kernel only through these properties, and through its nonnegativity, they apply to this class of operators. As a consequence, the conclusions of Theorems \ref{thm_main1} and \ref{thm_main2} hold in this setting, with the obvious modifications in the constants. We do not claim them for merely bounded, or degenerate, functions $a$.
\end{remark}

\begin{remark}[Rates in H\"older spaces]\label{rem_holder}
Theorem \ref{thm_main1} and the uniform Lipschitz bound in Proposition \ref{prop_bounds} yield convergence rates in H\"older spaces. Indeed, let $0\leq\eta<\varepsilon\leq\varepsilon^*$ and set $w\coloneqq u^\varepsilon(\cdot,t)-u^\eta(\cdot,t)$. Because $u^0$ is the uniform limit of $(u^\varepsilon)_\varepsilon$, it is Lipschitz-continuous with constant $C_L$. Hence, for $\gamma\in(0,1)$ and $x,y\in\mathbb{T}^d$, we have
\[
	|w(x)-w(y)|\leq\min\left\{2\left\|w\right\|_{L^\infty(\mathbb{T}^d)},2C_L|x-y|\right\}\leq2\left\|w\right\|_{L^\infty(\mathbb{T}^d)}^{1-\gamma}C_L^\gamma|x-y|^\gamma.
\]
Since $r\mapsto r^{\frac{1}{2s}}$ is subadditive and $\varepsilon-\eta\leq1$, Theorem \ref{thm_main1} bounds $\|w\|_{L^\infty(\mathbb{T}^d)}$ by a multiple of $(\varepsilon-\eta)^{\frac{1}{2s}}$. Therefore, there exists $C>0$ such that
\[
	\sup_{t\in[0,T]}\left[u^\varepsilon(\cdot,t)-u^\eta(\cdot,t)\right]_{C^{0,\gamma}(\mathbb{T}^d)}\leq C(\varepsilon-\eta)^{\frac{1-\gamma}{2s}},
\]
for every $\gamma\in(0,1)$ and $0\leq\eta<\varepsilon\leq\varepsilon^*$.
\end{remark}

\section{Proof of Theorem \ref{thm_main2}}\label{sec_Lp}

We transfer the duality programme in \cite{CGM} to the nonlocal, nonsymmetric setting. Three properties of the operator $\mathcal{L}$ are critical in this endeavour. First, the duality relation in \eqref{eq_duality}. Second, the conservation of mass in \eqref{eq_zeroav}. Finally, the dissipation of the $L^r$-norms by its adjoint. All of them are shared with the Laplacian, and none of them requires the symmetry of the kernel. The main nonlocal ingredient is an estimate for $\mathcal{L} u^\varepsilon$ in $L^p$, which has no counterpart in the local setting for $p>1$.

\subsection{Semiconcavity and its consequences}\label{subsec_semiconc}

We start with the propagation of semiconcavity, which is the role of Assumption [A\ref{A_conv}]. Recall that $C_0$ stands for the semiconcavity constant of the initial datum.

\begin{proposition}[Propagation of semiconcavity]\label{prop_semiconc}
Let $\varepsilon>0$ and let $u^\varepsilon$ be the solution to \eqref{eq_main}, with initial datum $u_0\in C^2(\mathbb{T}^d)$, defined in $\mathbb{T}^d\times[0,T]$. Set $\Lambda\coloneqq \|Du^\varepsilon\|_{L^\infty(\mathbb{T}^d\times[0,T])}$. Suppose $p\mapsto H(p,x)$ is convex in $\{|p|\leq\Lambda\}$, for every $x\in\mathbb{T}^d$, and denote by $\Xi$ and $\Pi$ the suprema of $|D^2_{xp}H|$ and $|D^2_{xx}H|$ over $\{|p|\leq\Lambda\}\times\mathbb{T}^d$, respectively.
\begin{enumerate}
	\item[(i)] We have
	\[
		u^\varepsilon(x+z,t)+u^\varepsilon(x-z,t)-2u^\varepsilon(x,t)\leq\left(e^{2\Xi t}C_0+\Pi\int_0^te^{2\Xi(t-r)}\,\mathrm{d} r\right)|z|^2,
	\]
	for every $x,z\in\mathbb{R}^d$ and $t\in[0,T]$. If $\Xi=0$, the right-hand side equals $(C_0+\Pi t)|z|^2$. In particular, if $H$ does not depend on the space variable, the semiconcavity constant of the initial datum is preserved.
	\item[(ii)] If there exists $\theta>0$ such that $D^2_{pp}H(p,x)\geq\theta I$, for every $|p|\leq\Lambda$ and $x\in\mathbb{T}^d$, then
	\[
		u^\varepsilon(x+z,t)+u^\varepsilon(x-z,t)-2u^\varepsilon(x,t)\leq\left(C_0+\Big(\frac{\Xi^2}{\theta}+\Pi\Big)t\right)|z|^2,
	\]
	for every $x,z\in\mathbb{R}^d$ and $t\in[0,T]$.
	\item[(iii)] If $H$ does not depend on the space variable, and there exists $\theta>0$ such that $D^2H(p)\geq\theta I$, for every $|p|\leq\Lambda$, then
	\[
		u^\varepsilon(x+z,t)+u^\varepsilon(x-z,t)-2u^\varepsilon(x,t)\leq\frac{|z|^2}{\theta t},
	\]
	for every $x,z\in\mathbb{R}^d$ and $t\in(0,T]$.
\end{enumerate}
\end{proposition}
\begin{proof}
For ease of notation, we write $u$ instead of $u^\varepsilon$. Set
\[
	\Phi(x,z,t)\coloneqq u(x+z,t)+u(x-z,t)-2u(x,t).
\]
Let $\theta\geq0$ be such that $D^2_{pp}H(p,x)\geq\theta I$, for every $|p|\leq\Lambda$ and $x\in\mathbb{T}^d$; because of the convexity of the Hamiltonian, $\theta=0$ is admissible. We split the proof into three steps.

\medskip

\noindent{\bf Step 1 - }Let $\mathcal{C}:(0,T]\to(0,\infty)$ be continuously differentiable and suppose the function
\[
	\Psi(x,z,t)\coloneqq \Phi(x,z,t)-\mathcal{C}(t)|z|^2
\]
attains a positive maximum over $\mathbb{T}^d\times\mathbb{R}^d\times(0,T]$ at a point $(x_0,z_0,t_0)$. Since $\Psi(x,0,t)=0$, we have $z_0\neq0$. We claim that
\begin{equation}\label{eq_doubling}
	\mathcal{C}'(t_0)\leq-\theta\,\mathcal{C}(t_0)^2+2\,\Xi\,\mathcal{C}(t_0)+\Pi.
\end{equation}
Indeed, by differentiating $\Psi$ with respect to $x$ and $z$ at the point of maximum, we obtain
\[
	Du(x_0+z_0,t_0)=p_0+\mathcal{C}(t_0)z_0\hspace{.3in}\mbox{and}\hspace{.3in}Du(x_0-z_0,t_0)=p_0-\mathcal{C}(t_0)z_0,
\]
where $p_0\coloneqq Du(x_0,t_0)$. Also, $\partial_t\Psi(x_0,z_0,t_0)\geq0$; that is, $\partial_t\Phi(x_0,z_0,t_0)\geq\mathcal{C}'(t_0)|z_0|^2$. Finally, because $x_0$ is a point of maximum for $\Phi(\cdot,z_0,t_0)$, the inequality in \eqref{eq_maxprinciple} yields $\mathcal{L}\Phi(\cdot,z_0,t_0)(x_0)\leq0$. Since $\mathcal{L}$ commutes with translations, it follows from \eqref{eq_main} that
\[
	\partial_t\Phi(x_0,z_0,t_0)\leq-\big(g(1)-g(0)\big),
\]
where
\[
	g(r)\coloneqq H\big(p_0+r\,\mathcal{C}(t_0)z_0,x_0+rz_0\big)+H\big(p_0-r\,\mathcal{C}(t_0)z_0,x_0-rz_0\big),
\]
for $r\in[0,1]$. Because $H\in C^2$, the function $g$ is twice continuously differentiable, and $g'(0)=0$. Moreover, the points $p_0\pm r\,\mathcal{C}(t_0)z_0$ belong to the segment connecting $Du(x_0-z_0,t_0)$ and $Du(x_0+z_0,t_0)$; hence, their norm is at most $\Lambda$. As a consequence,
\[
	g''(r)\geq2\left(\theta\,\mathcal{C}(t_0)^2-2\,\Xi\,\mathcal{C}(t_0)-\Pi\right)|z_0|^2,
\]
for every $r\in[0,1]$. Since $g(1)-g(0)=\int_0^1(1-r)g''(r)\,\mathrm{d} r$, we conclude that
\[
	\mathcal{C}'(t_0)|z_0|^2\leq\partial_t\Phi(x_0,z_0,t_0)\leq-\left(\theta\,\mathcal{C}(t_0)^2-2\,\Xi\,\mathcal{C}(t_0)-\Pi\right)|z_0|^2,
\]
which yields \eqref{eq_doubling}.

\medskip

\noindent{\bf Step 2 - }We prove (i) and (ii). Fix $\delta>0$. In the setting of (i), we take $\theta=0$ in \eqref{eq_doubling}, and denote by $\mathcal{C}$ the solution to $\mathcal{C}'=2\,\Xi\,\mathcal{C}+\Pi+\delta$, with $\mathcal{C}(0)=C_0+\delta$; that is,
\[
	\mathcal{C}(t)\coloneqq e^{2\Xi t}(C_0+\delta)+(\Pi+\delta)\int_0^te^{2\Xi(t-r)}\,\mathrm{d} r.
\]
In the setting of (ii), we have $-\theta r^2+2\,\Xi\,r\leq\Xi^2/\theta$, for every $r\in\mathbb{R}$, and take $\mathcal{C}(t)\coloneqq C_0+(\Xi^2/\theta+\Pi)t+\delta(1+t)$. In both cases, $\mathcal{C}\geq\delta$ and $\mathcal{C}(0)=C_0+\delta$, whereas the right-hand side of \eqref{eq_doubling} is at most $\mathcal{C}'(t_0)-\delta$, regardless of the point $t_0$. Because $u_0$ is semiconcave with constant $C_0$, we have $\Psi(x,z,0)\leq-\delta|z|^2\leq0$. Also, $\Psi(x,z,t)\leq4\|u\|_{L^\infty}-\delta|z|^2$. Hence, if $\Psi$ were positive at some point, it would attain a positive maximum over $\mathbb{T}^d\times\mathbb{R}^d\times[0,T]$ at a point $(x_0,z_0,t_0)$, with $t_0>0$, and \eqref{eq_doubling} would imply $\mathcal{C}'(t_0)\leq\mathcal{C}'(t_0)-\delta$, which is a contradiction. Therefore, $\Psi\leq0$, and we conclude by letting $\delta\to0$.

\medskip

\noindent{\bf Step 3 - }Concerning (iii), we have $\Xi=\Pi=0$. Fix $\delta>0$ and take $\mathcal{C}(t)\coloneqq \frac{1+\delta}{\theta t}$. Suppose the supremum of $\Psi$ over $\mathbb{T}^d\times\mathbb{R}^d\times(0,T]$ is a positive number $m$. In the set $\{\Psi\geq m/2\}$, we have $\Phi\geq m/2$. Because $\Phi\leq2\Lambda|z|$ and $\Phi\leq4\|u\|_{L^\infty}$, in this set $|z|$ is bounded from below by a positive constant, and $\mathcal{C}(t)|z|^2\leq4\|u\|_{L^\infty}$. Thus, $t$ is bounded from below by a positive constant, and $|z|$ is bounded from above. Hence, the supremum is attained at a point $(x_0,z_0,t_0)$, with $t_0>0$, and \eqref{eq_doubling} gives
\[
	-\frac{1+\delta}{\theta t_0^2}\leq-\frac{(1+\delta)^2}{\theta t_0^2},
\]
which is a contradiction. Therefore, $\Psi\leq0$, and we conclude by letting $\delta\to0$.
\end{proof}

Proposition \ref{prop_semiconc}-(i) requires neither the coercivity nor the uniform convexity of the Hamiltonian. Under Assumptions [A\ref{A_sub}] and [A\ref{A_H}], Proposition \ref{prop_bounds} gives $\Lambda\leq C_L$, for every $\varepsilon\in(0,\varepsilon^*]$. Let $\Xi$ and $\Pi$ be the suprema of $|D^2_{xp}H|$ and $|D^2_{xx}H|$ over $\{|p|\leq C_L\}\times\mathbb{T}^d$, and set
\[
	C_{sc}\coloneqq e^{2\Xi T}C_0+\Pi\int_0^Te^{2\Xi(T-r)}\,\mathrm{d} r.
\]
Under Assumptions [A\ref{A_sub}]-[A\ref{A_conv}], Proposition \ref{prop_semiconc}-(i) ensures that
\begin{equation}\label{eq_unifsemic}
	u^\varepsilon(x+z,t)+u^\varepsilon(x-z,t)-2u^\varepsilon(x,t)\leq C_{sc}|z|^2,
\end{equation}
for every $x,z\in\mathbb{R}^d$, $t\in[0,T]$ and $\varepsilon\in(0,\varepsilon^*]$. If the Hamiltonian is separable, then $\Xi=0$ and $C_{sc}=C_0+\Pi T$. Moreover, if there exists $\theta>0$ such that $D^2_{pp}H\geq\theta I$ in $\{|p|\leq C_L\}\times\mathbb{T}^d$, Proposition \ref{prop_semiconc}-(ii) shows that \eqref{eq_unifsemic} also holds with $C_{sc}$ replaced with $C_0+(\Xi^2/\theta+\Pi)T$. We also notice that the convexity of the Hamiltonian is used in the sequel only in the set $\{|p|\leq C_L\}\times\mathbb{T}^d$.

In the next lemma we prove that semiconcavity yields a one-sided bound for $\mathcal{L} u$.

\begin{lemma}[One-sided bound]\label{lem_onesided}
Let $u\in C^2(\mathbb{T}^d)$ be semiconcave, with constant $C\geq0$, and set $M\coloneqq \|u\|_{L^\infty(\mathbb{T}^d)}$. Then
\[
	\mathcal{L} u(x)\leq\omega_{d-1}\left(\frac{C}{4(1-s)}+\frac{M}{s}\right),
\]
for every $x\in\mathbb{T}^d$.
\end{lemma}

\begin{proof}
Because of semiconcavity, the integrand in \eqref{eq_L} is bounded from above by $\frac C2|z|^2K(z)$ in $\{|z|\leq1\}$, and by $2MK(z)$ in $\{|z|>1\}$. We notice that
\[
	\int_{\{|z|\leq1\}}|z|^2K(z)\,\mathrm{d} z=\frac{\omega_{d-1}}{2-2s}\hspace{.3in}\mbox{and}\hspace{.3in}\int_{\{|z|>1\}}K(z)\,\mathrm{d} z=\frac{\omega_{d-1}}{2s},
\]
since the contributions of the odd part of the kernel vanish by symmetry. The result follows.
\end{proof}

A first consequence of Lemma \ref{lem_onesided} is a one-sided rate of convergence in the sup-norm. It requires the uniform semiconcavity in \eqref{eq_unifsemic}, but not the convexity of the Hamiltonian. It is the nonlocal counterpart of \cite[Theorem 4.6]{CGM}.

\begin{proposition}[One-sided rate]\label{prop_oneside}
Suppose Assumptions [A\ref{A_sub}] and [A\ref{A_H}] are in force. Suppose further that \eqref{eq_unifsemic} holds, for some constant $C_{sc}\geq0$. Then
\[
	u^\varepsilon(x,t)-u^\eta(x,t)\leq N_+T(\varepsilon-\eta),\hspace{.3in}\mbox{with}\hspace{.3in}N_+\coloneqq \omega_{d-1}\left(\frac{C_{sc}}{4(1-s)}+\frac{M}{s}\right),
\]
for every $(x,t)\in\mathbb{T}^d\times[0,T]$ and $0\leq\eta\leq\varepsilon\leq\varepsilon^*$, where $M$ is the constant in Proposition \ref{prop_bounds}.
\end{proposition}

\begin{proof}
Suppose $\eta>0$; the case $\eta=0$ follows from Theorem \ref{thm_main1}, by taking the limit. Set $w\coloneqq u^\varepsilon-u^\eta$. Then $w$ solves
\begin{equation}\label{eq_w}
	\partial_tw+\bar b\cdot Dw-\eta\mathcal{L} w=(\varepsilon-\eta)\mathcal{L} u^\varepsilon\hspace{.3in}\mbox{in}\hspace{.1in}\mathbb{T}^d\times(0,T),
\end{equation}
with $w(\cdot,0)=0$, where
\begin{equation}\label{eq_barb}
	\bar b(x,t)\coloneqq \int_0^1D_pH\big(\lambda Du^\varepsilon(x,t)+(1-\lambda)Du^\eta(x,t),x\big)\,\mathrm{d}\lambda.
\end{equation}
Fix $t_1\in(0,T]$ and a probability density $\alpha\in C^\infty(\mathbb{T}^d)$. Let $\rho$ be the solution to \eqref{eq_adjoint}, with $b\coloneqq \bar b$ and $\varepsilon$ replaced with $\eta$. Because of \eqref{eq_w}, the duality formula in \eqref{eq_dualityformula}, applied to $w$, yields
\begin{equation}\label{eq_dualityw}
	\int_{\mathbb{T}^d}w(x,t_1)\alpha(x)\,\mathrm{d} x=(\varepsilon-\eta)\int_0^{t_1}\int_{\mathbb{T}^d}\mathcal{L} u^\varepsilon\rho\,\mathrm{d} x\,\mathrm{d} t.
\end{equation}
Lemma \ref{lem_onesided} and Proposition \ref{prop_bounds} ensure that $\mathcal{L} u^\varepsilon\leq N_+$. Because of Lemma \ref{lem_rho}, the right-hand side of \eqref{eq_dualityw} is bounded from above by $N_+t_1(\varepsilon-\eta)$. Since $\alpha$ is arbitrary, the proof is complete.
\end{proof}

To produce two-sided estimates, a one-sided bound for $\mathcal{L} u^\varepsilon$ does not suffice. The next lemma is the main novelty of this section. It states that, for Lipschitz-continuous and semiconcave functions, $\mathcal{L} u$ is bounded in $L^p$, for every $p<p_s$, with an explicit control on the constant as $p\to p_s$.

\begin{lemma}[Estimate in $L^p$]\label{lem_LpL}
Let $u\in C^2(\mathbb{T}^d)$ be semiconcave, with constant $C\geq0$, and set $\Lambda\coloneqq \|Du\|_{L^\infty(\mathbb{T}^d)}$. Then
\[
	\left\|\mathcal{L} u\right\|_{L^p(\mathbb{T}^d)}\leq\frac{p}{p+1}\cdot\frac{\omega_{d-1}}{\frac1p-\frac1{p_s}}\,(2\Lambda)^{1-\frac1p}\big((d+1)C\big)^{\frac1p}+\frac{\sqrt d\,\omega_{d-1}}{4s}\Lambda,
\]
for every $p\in[1,p_s)$; if $p=1$, the factor $(2\Lambda)^{1-\frac1p}$ is understood as $1$.
\end{lemma}

\begin{proof}
If $\Lambda=0$, then $u$ is constant, $\mathcal{L} u\equiv0$, and there is nothing to prove; hence, we suppose $\Lambda>0$. We split the proof into two steps.

\medskip

\noindent{\bf Step 1 - }We start with an estimate for the translations of the gradient. Because $CI-D^2u\geq0$, the operator norm of this matrix is bounded by its trace. Since the integral of $\Delta u$ over $\mathbb{T}^d$ vanishes, we get
\[
	\int_{\mathbb{T}^d}\left|D^2u\right|\,\mathrm{d} x\leq\int_{\mathbb{T}^d}\operatorname{Tr}\left(CI-D^2u\right)\,\mathrm{d} x+C=(d+1)C.
\]
Hence, for every $h\in\mathbb{R}^d$, we have $\|Du(\cdot+h)-Du\|_{L^1(\mathbb{T}^d)}\leq(d+1)C|h|$. By interpolating this inequality with the bound $\|Du(\cdot+h)-Du\|_{L^\infty(\mathbb{T}^d)}\leq2\Lambda$, we conclude that
\begin{equation}\label{eq_besov}
	\left\|Du(\cdot+h)-Du\right\|_{L^p(\mathbb{T}^d)}\leq(2\Lambda)^{1-\frac1p}\big((d+1)C\big)^{\frac1p}|h|^{\frac1p},
\end{equation}
for every $h\in\mathbb{R}^d$ and $p\in[1,\infty)$.

\medskip

\noindent{\bf Step 2 - }For $|z|\leq1$, write
\[
	u(x+z)-u(x)-z\cdot Du(x)=\int_0^1z\cdot\big(Du(x+rz)-Du(x)\big)\,\mathrm{d} r,
\]
whereas, for $|z|>1$, we have $|u(x+z)-u(x)|\leq\operatorname{osc} u\leq\frac{\sqrt d}{2}\Lambda$. Minkowski's inequality, \eqref{eq_besov} and the identity $\int_0^1r^{\frac1p}\,\mathrm{d} r=\frac{p}{p+1}$ yield
\[
	\begin{split}
		\left\|\mathcal{L} u\right\|_{L^p(\mathbb{T}^d)}&\leq\int_{\{|z|\leq1\}}|z|\int_0^1\left\|Du(\cdot+rz)-Du\right\|_{L^p(\mathbb{T}^d)}\,\mathrm{d} r\,K(z)\,\mathrm{d} z+\frac{\sqrt d}{2}\Lambda\int_{\{|z|>1\}}K(z)\,\mathrm{d} z\\
			&\leq\frac{p}{p+1}(2\Lambda)^{1-\frac1p}\big((d+1)C\big)^{\frac1p}\int_{\{|z|\leq1\}}|z|^{1+\frac1p}K(z)\,\mathrm{d} z+\frac{\sqrt d\,\omega_{d-1}}{4s}\Lambda.
	\end{split}
\]
Finally, the contribution of the odd part of the kernel vanishes by symmetry, and
\[
	\int_{\{|z|\leq1\}}|z|^{1+\frac1p}K(z)\,\mathrm{d} z=\omega_{d-1}\int_0^1r^{\frac1p-2s}\,\mathrm{d} r=\frac{\omega_{d-1}}{1+\frac1p-2s}.
\]
The preceding integral is finite if and only if $p<p_s$; since $1+\frac1p-2s=\frac1p-\frac1{p_s}$, the proof is complete.
\end{proof}

The inequality in \eqref{eq_besov} states that the gradient of a Lipschitz-continuous and semiconcave function has fractional differentiability of order $1/p$ in $L^p$, in the sense of Nikol'skii. Because $\mathcal{L}$ acts on $Du$ as an operator of order $2s-1$, the restriction $p<p_s$ is natural. For $p=1$, Lemma \ref{lem_LpL} bounds $\mathcal{L} u$ in $L^1$ in terms of the total variation of the gradient. In this case, one can also combine Lemma \ref{lem_onesided} with the fact that $\mathcal{L} u$ has zero average on the torus. Indeed, because of \eqref{eq_zeroav}, the norm of $\mathcal{L} u$ in $L^1(\mathbb{T}^d)$ equals twice the integral of its positive part. Since $\mathcal{L}$ annihilates constants, we can apply Lemma \ref{lem_onesided} to $u-\frac12(\sup u+\inf u)$, whose sup-norm is $\frac12\operatorname{osc}u$, to conclude that
\begin{equation}\label{eq_L1zero}
	\left\|\mathcal{L} u\right\|_{L^1(\mathbb{T}^d)}\leq\frac{\omega_{d-1}}{2(1-s)}\,C+\frac{\omega_{d-1}}{s}\operatorname{osc}u,
\end{equation}
for every $u\in C^2(\mathbb{T}^d)$ which is semiconcave with constant $C\geq0$. Unlike the estimate in Lemma \ref{lem_LpL}, with $p=1$, this inequality does not involve the dimensional factor $d+1$.

The estimate in Lemma \ref{lem_LpL} degenerates as $p\to p_s$. At the threshold, a weak-type estimate is available. Set
\[
	A_4\coloneqq \frac{(d+1)\,\omega_{d-1}}{4(1-s)},\hspace{.3in}A_5\coloneqq \frac{2\,\omega_{d-1}}{2s-1}\hspace{.3in}\mbox{and}\hspace{.3in}A_6\coloneqq \frac{\sqrt d\,\omega_{d-1}}{4s}.
\]

\begin{lemma}[Weak-type estimate at the threshold]\label{lem_weak}
Let $u\in C^2(\mathbb{T}^d)$ be semiconcave, with constant $C\geq0$, and set $\Lambda\coloneqq \|Du\|_{L^\infty(\mathbb{T}^d)}$. Set
\[
	N_*(C,\Lambda)\coloneqq \max\left\{4A_5\Lambda,\,4A_6\Lambda,\,(2A_4C)^{2s-1}(4A_5\Lambda)^{2-2s}\right\}.
\]
Then, for every $\lambda>0$, 
\begin{equation}\label{eq_weak}
	\left|\left\{x\in\mathbb{T}^d\;:\;|\mathcal{L} u(x)|>\lambda\right\}\right|\leq\left(\frac{N_*(C,\Lambda)}{\lambda}\right)^{p_s},
\end{equation}
\end{lemma}

\begin{proof}
If $\Lambda=0$, then $u$ is constant, $\mathcal{L} u\equiv0$, and there is nothing to prove; hence, we suppose $\Lambda>0$. For $\delta\in(0,1]$, write $\mathcal{L} u=F_\delta+G_\delta$, where
\[
	F_\delta(x)\coloneqq \int_{\{|z|<\delta\}}\big(u(x+z)-u(x)-z\cdot Du(x)\big)K(z)\,\mathrm{d} z.
\]
Arguing as in Step 2 of the proof of Lemma \ref{lem_LpL}, with $p=1$, we get
\[
	\left\|F_\delta\right\|_{L^1(\mathbb{T}^d)}\leq\int_{\{|z|<\delta\}}|z|\int_0^1(d+1)C\,r|z|\,\mathrm{d} r\,K(z)\,\mathrm{d} z=\frac{(d+1)C}{2}\cdot\frac{\omega_{d-1}\delta^{2-2s}}{2-2s}=A_4C\delta^{2-2s}.
\]
Concerning $G_\delta$, we bound $|u(x+z)-u(x)-z\cdot Du(x)|$ by $2\Lambda|z|$ in $\{\delta\leq|z|\leq1\}$, and $|u(x+z)-u(x)|$ by $\operatorname{osc}u\leq\frac{\sqrt d}{2}\Lambda$ in $\{|z|>1\}$. Since the odd part of the kernel vanish by symmetry, we obtain
\[
	\left\|G_\delta\right\|_{L^\infty(\mathbb{T}^d)}\leq2\Lambda\,\omega_{d-1}\int_\delta^1r^{-2s}\,\mathrm{d} r+\frac{\sqrt d}{2}\Lambda\frac{\omega_{d-1}}{2s}\leq A_5\Lambda\delta^{1-2s}+A_6\Lambda.
\]
Now, let $\lambda>0$. If $\lambda<\max\{4A_5\Lambda,4A_6\Lambda\}$, then $(N_*(C,\Lambda)/\lambda)^{p_s}>1$, and \eqref{eq_weak} holds trivially, since the measure of $\mathbb{T}^d$ is one. Otherwise, set $\delta\coloneqq (4A_5\Lambda/\lambda)^{\frac{1}{2s-1}}\in(0,1]$. Then $A_5\Lambda\delta^{1-2s}=\frac\lambda4$ and $A_6\Lambda\leq\frac\lambda4$; hence, $|G_\delta|\leq\frac\lambda2$, and Chebyshev's inequality yields
\[
	\left|\left\{|\mathcal{L} u|>\lambda\right\}\right|\leq\left|\left\{|F_\delta|>\frac\lambda2\right\}\right|\leq\frac{2A_4C\delta^{2-2s}}{\lambda}=2A_4C\left(4A_5\Lambda\right)^{\frac{2-2s}{2s-1}}\lambda^{-\frac{1}{2s-1}}.
\]
Since $\frac{1}{2s-1}=p_s$, the right-hand side equals $((2A_4C)^{2s-1}(4A_5\Lambda)^{2-2s}/\lambda)^{p_s}$, and the proof is complete.
\end{proof}

The proof of Lemma \ref{lem_weak} is a real interpolation argument. The singular part of the operator is controlled in $L^1$ by the total variation of the gradient. The remaining part is bounded, with a constant which blows up as $\delta\to 0$. The resulting exponent is $p_s$ because $\mathcal{L}$ acts on $Du$ as an operator of order $2s-1$.

The exponent $p_s$ in \eqref{eq_weak} cannot be improved uniformly over this class, in any dimension. To verify this fact, denote by $G$ the $1$-periodic extension of $y\mapsto2y^2-|y|$, for $|y|\leq\frac12$, and set $g(x)\coloneqq G(x_1)$. The function $G$ is smooth away from $\frac12\mathbb{Z}$, Lipschitz-continuous with constant $1$, and semiconcave with constant $4$. Because $g$ depends only on $x_1$, we can integrate the kernel with respect to the remaining variables, as in Section \ref{subsec_opt_red}. Up to a bounded term, stemming from the truncation of the compensator, $\mathcal{L} g(x)$ is given by the one-dimensional operator with kernel $\tilde K(\zeta)=(\mathcal{A}+\mu\,\mathcal{B}\operatorname{sgn}\zeta)|\zeta|^{-1-2s}$, acting on $G$ at $x_1$. Here, $\mu\coloneqq \sigma\cdot\nu$, with $\nu\coloneqq (1,0,\ldots,0)$, and $\mathcal{A}\geq\mathcal{B}>0$ are the constants in \eqref{eq_1dkernel}; if $d=1$, then $\mathcal{A}=\mathcal{B}=1$. For $0<y<\frac14$ and $|\zeta|<\frac14$, we have $G(y+\zeta)-G(y)-\zeta G'(y)=2\zeta^2-2(y+\zeta)^-$, and the last term vanishes unless $\zeta<-y$; a similar identity holds for $y<0$. Since the remaining contributions to $\mathcal{L} g(x)$ are bounded, we get
\[
	\mathcal{L} g(x)=-2(\mathcal{A}-\mu\,\mathcal{B}\operatorname{sgn}x_1)\int_{|x_1|}^{\frac14}\big(r-|x_1|\big)r^{-1-2s}\,\mathrm{d} r+O(1)=-\frac{\mathcal{A}-\mu\,\mathcal{B}\operatorname{sgn}x_1}{s(2s-1)}\,|x_1|^{1-2s}+O(1),
\]
as $x_1\to0$. Because $|\mu|\leq1$, on one side of the hyperplane $\{x_1=0\}$, at least, the coefficient of $|x_1|^{1-2s}$ is at most $-\frac{\mathcal{A}}{s(2s-1)}$; if $d=1$ and $|\sigma|=1$, the singularity occurs only on that side. As a consequence, there exist $c,\lambda_0>0$ such that $|\{|\mathcal{L} g|>\lambda\}|\geq(c/\lambda)^{p_s}$, for every $\lambda\geq\lambda_0$. In particular, $\mathcal{L} g\notin L^{p_s}(\mathbb{T}^d)$.

Now, set $g_\delta(x)\coloneqq (G\ast\zeta_\delta)(x_1)$, where $(\zeta_\delta)_{\delta>0}$ is a standard mollifying family in $\mathbb{R}$. The functions $g_\delta$ are smooth, with Lipschitz constants at most $1$ and semiconcavity constants at most $4$. Moreover, if $x_1\notin\frac12\mathbb{Z}$, the second derivatives of $g_\delta$ are bounded in a neighbourhood of $x$, uniformly in $\delta$, and the dominated convergence theorem gives $\mathcal{L} g_\delta(x)\to\mathcal{L} g(x)$, as $\delta\to0$. Hence, Fatou's lemma implies that $\|\mathcal{L} g_\delta\|_{L^{p_s}(\mathbb{T}^d)}\to\infty$, as $\delta\to0$; that is, the estimate in Lemma \ref{lem_LpL} does not extend to $p=p_s$. Similarly, suppose \eqref{eq_weak} held with an exponent $q>p_s$ instead of $p_s$, and a constant $N$ depending on $u$ only through $C$ and $\Lambda$. By applying it to $g_\delta$ and resorting to Fatou's lemma, we would obtain $|\{|\mathcal{L} g|>\lambda\}|\leq(N/\lambda)^q$, for every $\lambda>0$, which contradicts the preceding lower bound for $\lambda$ sufficiently large. In brief, the Lipschitz and semiconcavity constants of $u$ control $\mathcal{L} u$ in $L^p$, for every $p<p_s$, and in the weak $L^{p_s}$-space, whereas they control it neither in $L^{p_s}$ nor in the weak $L^q$-space, for $q>p_s$.

Semiconcavity enters the proof of Lemma \ref{lem_weak} only through the bound $(d+1)C$ for the $L^1$-norm of $D^2u$. Hence, for every $u\in C^2(\mathbb{T}^d)$, the inequality in \eqref{eq_weak} holds with the quantity $2A_4C$, in the definition of $N_*(C,\Lambda)$, replaced with $\frac{\omega_{d-1}}{2(1-s)}\|D^2u\|_{L^1(\mathbb{T}^d)}$. 

\subsection{Stability of the adjoint equation in Lebesgue spaces}\label{subsec_Lr}

To produce estimates in $L^p$, we need to consider the adjoint equation with terminal data in $L^{p'}$, which may change sign. In this setting, the mass of the solutions is no longer the relevant quantity, and we resort to the following stability result. For its counterpart in the local setting, we refer the reader to \cite[Theorem A.3]{CGM}.

\begin{lemma}[Stability in $L^r$]\label{lem_Lr}
Fix $\eta>0$, $t_1\in(0,T]$ and $\phi\in C^\infty(\mathbb{T}^d)$. Let $b:\mathbb{T}^d\times[0,t_1]\to\mathbb{R}^d$ be continuous and continuously differentiable with respect to $x$, with $D_xb\in C(\mathbb{T}^d\times[0,t_1])$, and suppose there exists a nonnegative function $\Lambda_0\in C([0,t_1])$ such that $\operatorname{div} b(x,t)\leq\Lambda_0(t)$, for every $(x,t)\in\mathbb{T}^d\times[0,t_1]$.
Let $\rho$ be the solution to
\[
	\begin{cases}
		-\partial_t\rho-\operatorname{div}(b\,\rho)=\eta\mathcal{L}^*\rho&\hspace{.2in}\mbox{in}\hspace{.1in}\mathbb{T}^d\times(0,t_1)\\
		\rho(\cdot,t_1)=\phi&\hspace{.2in}\mbox{in}\hspace{.1in}\mathbb{T}^d.
	\end{cases}
\]
Then, for every $r\in[1,\infty]$ and $t\in[0,t_1]$, we have
\[
	\left\|\rho(\cdot,t)\right\|_{L^r(\mathbb{T}^d)}\leq\exp\left(\Big(1-\frac1r\Big)\int_t^{t_1}\Lambda_0(\tau)\,\mathrm{d}\tau\right)\left\|\phi\right\|_{L^r(\mathbb{T}^d)}.
\]
\end{lemma}

\begin{proof}
We split the proof into three steps.

\medskip

\noindent{\bf Step 1 - }We start with the case $r\in[2,\infty)$. Because of Proposition \ref{prop_adjoint}-(iv), we can suppose that $\rho$ is smooth in the space variable, continuously differentiable with respect to $t$, and satisfies the equation pointwise; the general case follows by approximation, since the estimate in the statement is stable under uniform convergence. Set $\Phi(\tau)\coloneqq |\tau|^r$; then $\Phi\in C^2(\mathbb{R})$ is convex. We claim that
\begin{equation}\label{eq_kato}
	\int_{\mathbb{T}^d}\Phi'(\rho)\,\mathcal{L}^*\rho\,\mathrm{d} x\leq0.
\end{equation}
Indeed, the convexity of $\Phi$ yields
\[
	\Phi(\rho(x+z))-\Phi(\rho(x))-z\cdot D\left[\Phi(\rho)\right](x)\mathbf{1}_{\{|z|\leq1\}}\geq\Phi'(\rho(x))\Big(\rho(x+z)-\rho(x)-z\cdot D\rho(x)\mathbf{1}_{\{|z|\leq1\}}\Big),
\]
for every $x,z\in\mathbb{R}^d$. Multiplying the preceding inequality by $K(-z)\geq0$ and integrating with respect to $z$, we obtain $\mathcal{L}^*\left[\Phi(\rho)\right]\geq\Phi'(\rho)\mathcal{L}^*\rho$. An integration over $\mathbb{T}^d$, combined with \eqref{eq_zeroav}, leads to \eqref{eq_kato}.

Now, set $\hat\rho(x,t)\coloneqq \rho(x,t_1-t)$ and $\hat b(x,t)\coloneqq b(x,t_1-t)$. Then $\partial_t\hat\rho=\operatorname{div}(\hat b\hat\rho)+\eta\mathcal{L}^*\hat\rho$. Since $\Phi'(\tau)\tau=r\Phi(\tau)$, an integration by parts yields
\[
	\int_{\mathbb{T}^d}\Phi'(\hat\rho)\operatorname{div}(\hat b\hat\rho)\,\mathrm{d} x=\int_{\mathbb{T}^d}\hat b\cdot D\left[\Phi(\hat\rho)\right]+r\,\Phi(\hat\rho)\operatorname{div}\hat b\,\mathrm{d} x=(r-1)\int_{\mathbb{T}^d}\operatorname{div}\hat b\,|\hat\rho|^r\,\mathrm{d} x.
\]
Therefore, because of \eqref{eq_kato},
\[
	\frac{\,\mathrm{d}}{\,\mathrm{d} t}\int_{\mathbb{T}^d}|\hat\rho|^r\,\mathrm{d} x\leq(r-1)\Lambda_0(t_1-t)\int_{\mathbb{T}^d}|\hat\rho|^r\,\mathrm{d} x,
\]
and Gronwall's inequality yields the result for $r\in[2,\infty)$. The case $r=\infty$ follows by taking the limit.

\medskip

\noindent{\bf Step 2 - }Next, we consider the case $r=1$. The map $\phi\mapsto\rho(\cdot,t)$ is linear. Moreover, it preserves both the nonnegativity and the integral over $\mathbb{T}^d$. Hence, $\|\rho(\cdot,t)\|_{L^1(\mathbb{T}^d)}\leq\|\phi\|_{L^1(\mathbb{T}^d)}$; see Proposition \ref{prop_adjoint}-(ii).

\medskip

\noindent{\bf Step 3 - }The remaining cases follow from Steps 1 and 2 by interpolation. Fix $t\in[0,t_1]$ and consider the linear map $\phi\mapsto\rho(\cdot,t)$, defined in $C^\infty(\mathbb{T}^d)$. Because of Step 2, it extends by density to a bounded operator in $L^1(\mathbb{T}^d)$, with norm at most one. This extension is also bounded in $L^\infty(\mathbb{T}^d)$, with the constant in Step 1. Indeed, if $\phi\in L^\infty(\mathbb{T}^d)$, its mollifications are smooth, converge to $\phi$ in $L^1(\mathbb{T}^d)$, and their sup-norms are at most $\|\phi\|_{L^\infty(\mathbb{T}^d)}$; hence, the bound in Step 1, with $r=\infty$, passes to the limit. The Riesz--Thorin Theorem, applied to the extended operator, with the endpoints $r=1$ and $r=\infty$, completes the proof.
\end{proof}

\begin{remark}\label{rem_SV}
If $\sigma=0$, the inequality in \eqref{eq_kato} can be quantified through the Stroock--Varopoulos inequality; see \cite{Varopoulos}. The argument in the proof of Lemma \ref{lem_Lr} relies solely on the nonnegativity of the kernel and \eqref{eq_zeroav}.
\end{remark}

In the proof of Theorem \ref{thm_main2}, we apply Lemma \ref{lem_Lr} to the vector field $\bar b$ in \eqref{eq_barb}. We verify that convexity and semiconcavity yield a one-sided bound for its divergence. Let $C_L$ be the constant in Proposition \ref{prop_bounds} and set $\Theta$ and $\Xi$ as $\sup\left|D^2_{pp}H(p,x)\right|$ and $\sup\left|D^2_{xp}H(p,x)\right|$ over $\{|p|\leq C_L\}\times\mathbb{T}^d$, respectively.

\begin{lemma}[Divergence of the averaged drift]\label{lem_div}
Suppose Assumptions [A\ref{A_sub}]-[A\ref{A_conv}] are in force. Let $\varepsilon,\eta\in(0,\varepsilon^*]$ and consider $\bar b$ as in \eqref{eq_barb}. Then
\[
	\operatorname{div}\bar b\leq d\left(\Xi+\Theta C_{sc}\right)\hspace{.3in}\mbox{in}\hspace{.1in}\mathbb{T}^d\times(0,T].
\]
\end{lemma}

\begin{proof}
For $\lambda\in[0,1]$, set $u_\lambda\coloneqq \lambda u^\varepsilon+(1-\lambda)u^\eta$. By differentiating under the integral sign, we get
\[
	\operatorname{div}\bar b=\int_0^1\operatorname{Tr}\left(D^2_{xp}H\right)+\operatorname{Tr}\left(D^2_{pp}H\,D^2u_\lambda\right)\,\mathrm{d}\lambda,
\]
where the derivatives of $H$ are evaluated at $(Du_\lambda,x)$. Because of Proposition \ref{prop_bounds}, we have $|Du_\lambda|\leq C_L$. Also, \eqref{eq_unifsemic} implies $D^2u_\lambda\leq C_{sc}I$, since convex combinations preserve semiconcavity, whereas Assumption [A\ref{A_conv}] ensures $D^2_{pp}H\geq0$. Recall that, if $A$ and $B$ are symmetric matrices, with $A\geq0$ and $B\leq0$, then $\operatorname{Tr}(AB)=\operatorname{Tr}(A^{\frac12}BA^{\frac12})\leq0$; we notice that $A$ and $B$ are not required to commute. Hence,
\[
	\operatorname{Tr}\left(D^2_{pp}H\,D^2u_\lambda\right)\leq C_{sc}\operatorname{Tr}\left(D^2_{pp}H\right)\leq dC_{sc}\Theta.
\]
Finally, $|\operatorname{Tr}(D^2_{xp}H)|\leq d\,\Xi$. We combine these inequalities and integrate in $\lambda$ to finish the proof.
\end{proof}

\begin{remark}[On the role of convexity]\label{rem_convexity}
The proof of Lemma \ref{lem_div} requires the matrix $D^2_{pp}H$ to be positive semi-definite. In particular, a lower bound of the form $D^2_{pp}H(p,x)\geq\big(C|p|^{\gamma-2}-\tilde C\big)I$, which is compatible with nonconvex Hamiltonians, does not suffice for our argument; compare with assumption (H4) in \cite{CGM}.
\end{remark}

Now we combine the previous ingredients to establish the convergence rates in $L^p$. We set
\[
	\Lambda_0\coloneqq d\left(\Xi+\Theta C_{sc}\right).
\]

\begin{proof}[Proof of Theorem \ref{thm_main2}]
We split the proof into four steps. The first two address the range $p<p_s$, the third one concerns the weak-type estimate, and the last one the range $p\geq p_s$.

\medskip

\noindent{\bf Step 1 - }Let $p\in[1,p_s)$ and denote by $p'$ its conjugate exponent. Let $0<\eta\leq\varepsilon\leq\varepsilon^*$ and set $w\coloneqq u^\varepsilon-u^\eta$. As before, $w$ solves \eqref{eq_w}, with $w(\cdot,0)=0$. Fix $t_1\in(0,T]$ and $\phi\in C^\infty(\mathbb{T}^d)$, with $\|\phi\|_{L^{p'}(\mathbb{T}^d)}\leq1$. Let $\rho$ be the solution to
\[
	\begin{cases}
		-\partial_t\rho-\operatorname{div}(\bar b\,\rho)=\eta\mathcal{L}^*\rho&\hspace{.2in}\mbox{in}\hspace{.1in}\mathbb{T}^d\times(0,t_1)\\
		\rho(\cdot,t_1)=\phi&\hspace{.2in}\mbox{in}\hspace{.1in}\mathbb{T}^d,
	\end{cases}
\]
where $\bar b$ is given by \eqref{eq_barb}. Because of \eqref{eq_w}, the duality formula in Proposition \ref{prop_adjoint}-(iii) and H\"older's inequality yield
\begin{equation}\label{eq_proof2a}
	\begin{split}
		\int_{\mathbb{T}^d}w(x,t_1)\phi(x)\,\mathrm{d} x&=(\varepsilon-\eta)\int_0^{t_1}\int_{\mathbb{T}^d}\mathcal{L} u^\varepsilon\rho\,\mathrm{d} x\,\mathrm{d} t\leq(\varepsilon-\eta)\int_0^{t_1}\left\|\mathcal{L} u^\varepsilon(\cdot,t)\right\|_{L^p(\mathbb{T}^d)}\left\|\rho(\cdot,t)\right\|_{L^{p'}(\mathbb{T}^d)}\,\mathrm{d} t.
	\end{split}
\end{equation}

\medskip

\noindent{\bf Step 2 - }We estimate the two norms on the right-hand side of \eqref{eq_proof2a}. Because of Proposition \ref{prop_bounds} and \eqref{eq_unifsemic}, Lemma \ref{lem_LpL} yields
\[
	\left\|\mathcal{L} u^\varepsilon(\cdot,t)\right\|_{L^p(\mathbb{T}^d)}\leq N_p\coloneqq \frac{p}{p+1}\cdot\frac{\omega_{d-1}}{\frac1p-\frac1{p_s}}\,(2C_L)^{1-\frac1p}\big((d+1)C_{sc}\big)^{\frac1p}+\frac{\sqrt d\,\omega_{d-1}}{4s}C_L.
\]
Concerning the adjoint variable, Lemmas \ref{lem_Lr} and \ref{lem_div} imply
\[
	\left\|\rho(\cdot,t)\right\|_{L^{p'}(\mathbb{T}^d)}\leq e^{\frac{\Lambda_0}{p}(t_1-t)}\leq e^{\frac{\Lambda_0T}{p}},
\]
for every $t\in[0,t_1]$. It is at this point that the uniform semiconcavity of the solutions plays a critical role. By combining these inequalities with \eqref{eq_proof2a}, and taking the supremum with respect to $\phi$, we conclude that
\[
	\left\|u^\varepsilon(\cdot,t_1)-u^\eta(\cdot,t_1)\right\|_{L^p(\mathbb{T}^d)}\leq TN_pe^{\frac{\Lambda_0T}{p}}(\varepsilon-\eta),
\]
for every $t_1\in(0,T]$ and $0<\eta\leq\varepsilon\leq\varepsilon^*$. Finally, because $u^\eta\to u^0$ uniformly in $\mathbb{T}^d\times[0,T]$, as $\eta\to0$, the preceding inequality also holds for $\eta=0$. This is \eqref{eq_main2a}.

\medskip

\noindent{\bf Step 3 - }We prove (ii). Let $0<\eta\leq\varepsilon\leq\varepsilon^*$, fix $t_1\in(0,T]$ and $\lambda>0$, and set $w\coloneqq u^\varepsilon-u^\eta$ and
\[
	E\coloneqq \left\{x\in\mathbb{T}^d\;:\;w(x,t_1)>\lambda\right\}.
\]
If $|E|=0$, there is nothing to prove; hence, we suppose $|E|>0$. Let $(\zeta_n)_{n\in\mathbb{N}}$ be a standard mollifying sequence, set $\alpha_n\coloneqq (\mathbf{1}_E\ast\zeta_n)/|E|$, and let $\rho_n$ be the solution to \eqref{eq_adjoint}, with $b\coloneqq \bar b$, $\varepsilon$ replaced with $\eta$, and terminal datum $\alpha_n$. Then $\alpha_n\in C^\infty(\mathbb{T}^d)$ is a probability density, with $\alpha_n\leq|E|^{-1}$. Because of Lemma \ref{lem_rho}, Lemma \ref{lem_Lr}, with $r=\infty$, and Lemma \ref{lem_div}, we have
\[
	\rho_n\geq0,\hspace{.3in}\int_{\mathbb{T}^d}\rho_n(x,t)\,\mathrm{d} x=1\hspace{.3in}\mbox{and}\hspace{.3in}\rho_n\leq\frac{e^{\Lambda_0T}}{|E|}=:L,
\]
in $\mathbb{T}^d\times[0,t_1]$. Fix $t\in[0,t_1]$ and set $f\coloneqq \mathcal{L} u^\varepsilon(\cdot,t)$ and $g\coloneqq \rho_n(\cdot,t)$. Because of \eqref{eq_unifsemic} and Proposition \ref{prop_bounds}, Lemma \ref{lem_weak} applies to $u^\varepsilon(\cdot,t)$, with $C=C_{sc}$ and $\Lambda\leq C_L$. Because $N_*(C,\Lambda)$ is nondecreasing with respect to $\Lambda$, we conclude that $|\{|f|>\mu\}|\leq(\bar N/\mu)^{p_s}$, for every $\mu>0$, where $\bar N\coloneqq N_*(C_{sc},C_L)$. Since $\int_{\mathbb{T}^d}g\mathbf{1}_{\{|f|>\mu\}}\,\mathrm{d} x\leq\min\{1,L|\{|f|>\mu\}|\}$, for every $\mu>0$, we get
\[
	\int_{\mathbb{T}^d}|f|g\,\mathrm{d} x=\int_0^\infty\int_{\mathbb{T}^d}g\mathbf{1}_{\{|f|>\mu\}}\,\mathrm{d} x\,\mathrm{d}\mu\leq\int_0^\infty\min\left\{1,L\left(\frac{\bar N}{\mu}\right)^{p_s}\right\}\mathrm{d}\mu=p_s'\,\bar NL^{\frac{1}{p_s}},
\]
where $p_s'$ is the conjugate exponent of $p_s$; to compute the last integral, we split it at $\mu_0\coloneqq \bar NL^{1/p_s}$. Hence, the duality formula in \eqref{eq_dualityformula} yields
\[
	\int_{\mathbb{T}^d}w(x,t_1)\alpha_n(x)\,\mathrm{d} x=(\varepsilon-\eta)\int_0^{t_1}\int_{\mathbb{T}^d}\mathcal{L} u^\varepsilon\rho_n\,\mathrm{d} x\,\mathrm{d} t\leq(\varepsilon-\eta)\,T\,p_s'\,\bar N\,e^{\frac{\Lambda_0T}{p_s}}|E|^{-\frac{1}{p_s}}.
\]
As $n\to\infty$, the left-hand side converges to the average of $w(\cdot,t_1)$ over $E$, which is larger than $\lambda$. Therefore,
\[
	|E|\leq e^{\Lambda_0T}\left(\frac{p_s'\,\bar N\,T(\varepsilon-\eta)}{\lambda}\right)^{p_s}.
\]
The same argument, applied to $-w$, bounds the measure of the set where $w(\cdot,t_1)<-\lambda$. Hence, \eqref{eq_main2w} holds with $C\coloneqq (2e^{\Lambda_0T})^{1/p_s}p_s'\bar NT$, for $\eta>0$. Finally, let $\eta\to0$. Because $u^\eta\to u^0$ uniformly, for every $\lambda'<\lambda$ the set where $|u^\varepsilon-u^0|>\lambda$ is contained in the set where $|u^\varepsilon-u^\eta|>\lambda'$, for $\eta$ sufficiently small. By letting $\lambda'\to\lambda$, we obtain \eqref{eq_main2w} for $\eta=0$.

\medskip

\noindent{\bf Step 4 - }It remains to prove (iii). Fix $t\in[0,T]$ and $0\leq\eta<\varepsilon\leq\varepsilon^*$, and set $h\coloneqq \varepsilon-\eta\in(0,1]$ and $w\coloneqq u^\varepsilon(\cdot,t)-u^\eta(\cdot,t)$. Because $r\mapsto r^{\frac{1}{2s}}$ is subadditive in $[0,\infty)$, we have $\varepsilon^{\frac{1}{2s}}-\eta^{\frac{1}{2s}}\leq h^{\frac{1}{2s}}$; moreover, $h\leq h^{\frac{1}{2s}}$, since $h\leq1$ and $2s>1$. Hence, Theorem \ref{thm_main1} and (ii) ensure that there exists $C>0$ such that
\[
	|\{|w|>\mu\}|\leq\left(\frac{A}{\mu}\right)^{p_s},\hspace{.3in}\mbox{for every}\hspace{.1in}\mu>0,\hspace{.3in}\mbox{and}\hspace{.3in}\left\|w\right\|_{L^\infty(\mathbb{T}^d)}\leq B,
\]
with $A\coloneqq Ch$ and $B\coloneqq Ch^{\frac{1}{2s}}$. We may suppose $A<B$; otherwise, $\|w\|_{L^p}\leq B\leq A=Ch$, and the result follows, since $\frac{p+1}{2sp}\leq1$ and $h\leq1$. The layer-cake formula gives
\[
	\left\|w\right\|_{L^p(\mathbb{T}^d)}^p=p\int_0^B\mu^{p-1}|\{|w|>\mu\}|\,\mathrm{d}\mu\leq p\int_0^A\mu^{p-1}\,\mathrm{d}\mu+pA^{p_s}\int_A^B\mu^{p-1-p_s}\,\mathrm{d}\mu.
\]
If $p>p_s$, the right-hand side is at most $\frac{p}{p-p_s}A^{p_s}B^{p-p_s}$. Hence,
\[
	\left\|w\right\|_{L^p(\mathbb{T}^d)}\leq\left(\frac{p}{p-p_s}\right)^{\frac1p}A^{\frac{p_s}{p}}B^{1-\frac{p_s}{p}}=\left(\frac{p}{p-p_s}\right)^{\frac1p}C\,h^{\frac{p_s}{p}+\frac{1}{2s}\left(1-\frac{p_s}{p}\right)}.
\]
Because $1-\frac{1}{2s}=\frac{1}{2s\,p_s}$, the exponent equals $\frac{1}{2s}+\frac{1}{2sp}=\frac{p+1}{2sp}$. If $p=p_s$, the right-hand side equals $A^{p_s}(1+p_s\ln(B/A))$, and $\ln(B/A)=\frac{2s-1}{2s}|\ln h|$; since $p_s\frac{2s-1}{2s}=\frac{1}{2s}\leq1$, we obtain
\[
	\left\|w\right\|_{L^{p_s}(\mathbb{T}^d)}\leq Ch\left(1+|\ln h|\right)^{\frac{1}{p_s}}.
\]
This completes the proof of \eqref{eq_main2b}.
\end{proof}


\begin{remark}[Lipschitz-continuous and semiconcave data]\label{rem_Hp2}
Suppose $H=H(p)$ is convex. Then the conclusions of Theorem \ref{thm_main2} hold for every $u_0\in W^{1,\infty}(\mathbb{T}^d)$ which is semiconcave with constant $C_0$, and every $\varepsilon\in(0,1]$, without the coercivity condition in [A\ref{A_H}]. Indeed, let $(\zeta_\delta)_{\delta>0}$ be a standard mollifying family and set $u_0^\delta\coloneqq u_0\ast\zeta_\delta$. Then $u_0^\delta\in C^\infty(\mathbb{T}^d)$ is semiconcave with constant $C_0$, and $\|Du_0^\delta\|_{L^\infty}\leq\|Du_0\|_{L^\infty}$. Because of Remark \ref{rem_Hp} and Proposition \ref{prop_semiconc}-(i), the corresponding solutions $u^{\varepsilon,\delta}$ satisfy \eqref{eq_unifsemic} with $C_{sc}=C_0$, as well as the bounds required in the proof of Theorem \ref{thm_main2}, uniformly in $\delta$. Moreover, in this case, the constants in Theorems \ref{thm_main1} and \ref{thm_main2} depend on the initial datum only through $\|Du_0\|_{L^\infty}$ and $C_0$. Finally, the comparison principle yields
\[
	\left\|u^{\varepsilon,\delta}-u^{\varepsilon,\delta'}\right\|_{L^\infty(\mathbb{T}^d\times[0,T])}\leq\left\|u_0^\delta-u_0^{\delta'}\right\|_{L^\infty(\mathbb{T}^d)}.
\]
Hence, $(u^{\varepsilon,\delta})_{\delta>0}$ converges uniformly, as $\delta\to0$, to the viscosity solution $u^\varepsilon$ to \eqref{eq_main} with initial datum $u_0$, and the estimates pass to the limit.
\end{remark}

\begin{remark}[The limit $s\to1$]\label{rem_limitLp}
We examine the behaviour of the estimates in Theorem \ref{thm_main2} as $s\to1$, in the setting of Remark \ref{rem_Hp2}. Suppose $H=H(p)$ is convex, and $u_0\in W^{1,\infty}(\mathbb{T}^d)$ is semiconcave with constant $C_0$; set $\Lambda\coloneqq \|Du_0\|_{L^\infty(\mathbb{T}^d)}$. In this setting, $C_L=\Lambda$, $C_{sc}=C_0$ and $\Lambda_0=d\,\Theta C_0$, where $\Theta$ is the supremum of $|D^2H|$ in $\{|p|\leq\Lambda\}$; none of these quantities depends on $s$. To compare with the local theory, we consider the normalised operator $c_{d,s}\mathcal{L}$, which equals $-(-\Delta)^s$ if $\sigma=0$; see \eqref{eq_fraclap}. The solution to \eqref{eq_main}, with $\varepsilon\mathcal{L}$ replaced with $\varepsilon c_{d,s}\mathcal{L}$, is $u^{c_{d,s}\varepsilon}$. Recall that $c_{d,s}/(s(1-s))\to4d/\omega_{d-1}$, as $s\to1$.

Fix $p\in(1,\infty)$ and $s_0\in(\frac12,1)$ such that $s_0>\frac{p+1}{2p}$; that is, $p_{s_0}<p$. Because $s\mapsto p_s$ is decreasing, we have $p_s\leq p_{s_0}<p$, for every $s\in[s_0,1)$. Let $\varepsilon_0\in(0,1]$ be such that $c_{d,s}\varepsilon_0\leq1$, for every $s\in[s_0,1)$. Fix also $t\in(0,T]$ and set $w\coloneqq u^{c_{d,s}\varepsilon}(\cdot,t)-u^0(\cdot,t)$. In what follows, $C$ denotes a constant which does not depend on $s\in[s_0,1)$, nor on $\varepsilon\in(0,\varepsilon_0]$, and which may change from line to line.

We start with the bounds whose constants remain bounded as $s\to1$. Because of Remark \ref{rem_Hp}, the sup-norm estimate involves the constant $c_{d,s}^{\frac{1}{2s}}A_3$. The factor $C_1^{\frac{2s-1}{s}}$ in $A_3$ is of order $(1-s)^{-\frac{2s-1}{2s}}$, whereas $c_{d,s}^{\frac{1}{2s}}$ is of order $(1-s)^{\frac{1}{2s}}$, and the remaining factors are bounded; hence, $\|w\|_{L^\infty(\mathbb{T}^d)}\leq C\varepsilon^{\frac{1}{2s}}$. Concerning the rate in $L^1$, we argue as in the proof of Theorem \ref{thm_main2}-(i), with $p=1$, and resort to \eqref{eq_L1zero} instead of Lemma \ref{lem_LpL}. Because the oscillation of the solutions is at most $\frac{\sqrt d}{2}\Lambda$, we get $\|w\|_{L^1(\mathbb{T}^d)}\leq Te^{\Lambda_0T}c_{d,s}\tilde N_1\varepsilon$, where
\[
	c_{d,s}\tilde N_1\coloneqq \frac{c_{d,s}\,\omega_{d-1}}{2(1-s)}\,C_0+\frac{c_{d,s}\sqrt d\,\omega_{d-1}}{2s}\Lambda\longrightarrow2d\,C_0,
\]
as $s\to1$. That is, the factor $(1-s)^{-1}$ in \eqref{eq_L1zero} is compensated by the normalisation. Hence, $\|w\|_{L^1(\mathbb{T}^d)}\leq C\varepsilon$, and the interpolation inequality for Lebesgue norms yields
\[
	\left\|w\right\|_{L^p(\mathbb{T}^d)}\leq\left\|w\right\|_{L^1(\mathbb{T}^d)}^{\frac1p}\left\|w\right\|_{L^\infty(\mathbb{T}^d)}^{1-\frac1p}\leq C\varepsilon^{\frac{2s+p-1}{2sp}}.
\]
As $s\to1$, the exponent converges to $\frac12+\frac1{2p}$. Therefore, we recover the rate of order $\varepsilon$ in $L^1$ and the exponent in \cite[Corollary 4.17]{CGM}, with constants which remain bounded. Moreover, the limit $2d\,C_0$ is the constant in the corresponding local estimate. Indeed, if $u\in C^2(\mathbb{T}^d)$ satisfies $D^2u\leq C_0I$, then $\Delta u\leq d\,C_0$; since $\Delta u$ has zero average in $\mathbb{T}^d$, we get $\|\Delta u\|_{L^1(\mathbb{T}^d)}\leq2d\,C_0$.

In contrast, the constants that our proof produces in Theorem \ref{thm_main2}-(ii) and (iii) blow up as $s\to1$. We do not claim that every estimate with these exponents must have constants which diverge in that limit. In the normalised setting, the constant $c_{d,s}N_*(C_0,\Lambda)$ stemming from Lemma \ref{lem_weak} remains bounded, since $c_{d,s}A_4$ is bounded and $(c_{d,s}A_5)^{2-2s}\to1$. However, the constant in \eqref{eq_main2w} contains the factor $p_s'=\frac{1}{2-2s}$, which accounts for the pairing between a function in the weak $L^{p_s}$-space and a density bounded in $L^1$ and in $L^\infty$. As $s\to1$, we have $p_s\to1$, and this pairing degenerates; indeed, a function in the weak $L^1$-space need not be integrable. The constant in \eqref{eq_main2b} involves, in addition, the factor $(\frac{p}{p-p_s})^{\frac1p}$; see Step 4 in the proof of Theorem \ref{thm_main2}. Because of our choice of $s_0$, this factor is at most $(\frac{p}{p-p_{s_0}})^{\frac1p}$, for every $s\in[s_0,1)$. Consequently, the constant furnished by our argument in \eqref{eq_main2b} is bounded by a multiple of $(1-s)^{-p_s/p}$. By combining both estimates, we obtain
\[
	\left\|w\right\|_{L^p(\mathbb{T}^d)}\leq C\min\left\{\varepsilon^{\frac{2s+p-1}{2sp}},\,(1-s)^{-\frac{p_s}{p}}\varepsilon^{\frac{p+1}{2sp}}\right\},
\]
for every $s\in[s_0,1)$ and $\varepsilon\in(0,\varepsilon_0]$. We stress that this uniformity requires $p-p_s$ to be bounded away from zero, which is the reason for the restriction on $s_0$. We compare the two expressions in the preceding minimum. The ratio of the second one to the first equals $(1-s)^{-\frac{p_s}{p}}\varepsilon^{\frac{1-s}{sp}}$; hence, the second expression is smaller than the first precisely when $(1-s)|\ln\varepsilon|>s\,p_s\ln\frac{1}{1-s}$. That is, the bound with the sharp exponent is the smaller one if $(1-s)|\ln\varepsilon|$ is large compared with $\ln\frac{1}{1-s}$; otherwise, the uniform bound is the smaller one, and it converges to the local one as $s\to1$.

The logarithmic correction at $p=p_s$ is a nonlocal phenomenon. We close this remark with a heuristic computation, which suggests that its amplitude decreases as $s\to1$. For the normalised operator, the L\'evy measure of $(t,\infty)$ on the heavy side is a multiple of $c_{d,s}t^{-2s}$, which is of order $(1-s)t^{-2s}$. This suggests that the function $\Phi$ in the proof of Lemma \ref{lem_kink} decays as $(1-s)|r|^{1-2s}$ and, in view of the computation in Step 3 of that proof, that the error in $L^{p_s}$ for the profiles in Proposition \ref{prop_optimal}-(ii) is of order
\[
	\varepsilon\left(1+(1-s)^{p_s}|\ln\varepsilon|\right)^{\frac{1}{p_s}}.
\]
For fixed $s$, this expression exhibits the logarithmic correction in \eqref{eq_main2b}, with the same power. We do not prove this asymptotic behaviour. In fact, Lemma \ref{lem_stable1d}-(ii) does not keep track of the dependence of its constant on $s$, and a tail estimate for each fixed $s$ does not control the transition between the core and the tail of the stable law as $s\to1$. The computation suggests that a refined estimate, uniform as $s\to1$, should account for the decreasing amplitude of the algebraic tail. Establishing such an estimate would require quantitative information on the stable densities in the joint regime $s\to1$ and $\varepsilon\to0$, which lies outside the scope of the present work. Our upper bound captures the logarithm and its power, but its constant is not uniform in $s$.
\end{remark}

\subsection{Consequences and extensions}\label{subsec_further}

In the sequel we gather some consequences of the previous results. We start with the convergence of the gradients and its counterpart for scalar conservation laws.

Under the assumptions of Theorem \ref{thm_main2}, the gradients converge in $L^1$, with a rate. The argument follows its counterpart in the local setting, which goes back to \cite{Kruzhkov}; see \cite[Remark 4.19]{CGM}. Fix $t\in[0,T]$ and $0\leq\eta<\varepsilon\leq\varepsilon^*$, and set $w\coloneqq u^\varepsilon(\cdot,t)-u^\eta(\cdot,t)$. For $h>0$ and $i\in\{1,\ldots,d\}$, write
\[
	\partial_{x_i}w(x)=\frac{w(x+he_i)-w(x)}{h}-\frac1h\int_0^h\big(\partial_{x_i}w(x+re_i)-\partial_{x_i}w(x)\big)\,\mathrm{d} r.
\]
An integration over $\mathbb{T}^d$ yields
\[
	\left\|\partial_{x_i}w\right\|_{L^1(\mathbb{T}^d)}\leq\frac2h\left\|w\right\|_{L^1(\mathbb{T}^d)}+\frac h2\left|\partial^2_{x_ix_i}w\right|(\mathbb{T}^d),
\]
where $|\partial^2_{x_ix_i}w|(\mathbb{T}^d)$ stands for the total variation of the measure $\partial^2_{x_ix_i}w$. Because of \eqref{eq_unifsemic} and the uniform convergence $u^\eta\to u^0$, as $\eta\to0$, both $u^\varepsilon(\cdot,t)$ and $u^\eta(\cdot,t)$ are semiconcave with constant $C_{sc}$. If $u$ is any of those functions, then $C_{sc}-\partial^2_{x_ix_i}u$ is a nonnegative measure, and $\partial^2_{x_ix_i}u$ has zero average in $\mathbb{T}^d$; hence, $|\partial^2_{x_ix_i}u|(\mathbb{T}^d)\leq2C_{sc}$, and $|\partial^2_{x_ix_i}w|(\mathbb{T}^d)\leq4C_{sc}$. By optimising with respect to $h$ and resorting to Theorem \ref{thm_main2}-(i), with $p=1$, we obtain
\begin{equation}\label{eq_hallspreto}
	\left\|Du^\varepsilon-Du^\eta\right\|_{L^\infty(0,T;L^1(\mathbb{T}^d))}\leq C(\varepsilon-\eta)^{\frac12},
\end{equation}
for every $0\leq\eta<\varepsilon\leq\varepsilon^*$. Since the gradients are uniformly bounded, a further interpolation gives a rate of order $(\varepsilon-\eta)^{\frac{1}{2p}}$ in $L^p(\mathbb{T}^d)$, for every $p\in[1,\infty)$. Because $Du^\varepsilon\in C([0,T];L^p(\mathbb{T}^d))$, for every $\varepsilon\in(0,\varepsilon^*]$, these estimates imply that $(Du^\varepsilon)_\varepsilon$ is a Cauchy family in that space, as $\varepsilon\to0$; since $u^\varepsilon\to u^0$ uniformly, its limit is $Du^0$. In particular, $Du^0\in C([0,T];L^p(\mathbb{T}^d))$, for every $p\in[1,\infty)$. We notice that the exponents above do not depend on $s$; they are not optimal if $d=1$.

Indeed, in the one-dimensional setting, the rate in \eqref{eq_hallspreto} can be improved. For $\eta=0$, the next result is the periodic, nonsymmetric counterpart of \cite[Theorem 1.3]{Droniou}, which concerns the whole space, with $\sigma=0$ and initial data in $L^\infty(\mathbb{R}^d)\cap L^1(\mathbb{R}^d)\cap BV(\mathbb{R}^d)$. As in that paper, the proof relies on a doubling of variables. 

\begin{proposition}[Gradients in the one-dimensional setting]\label{prop_grad1d}
Let $d=1$ and suppose $H=H(p)\in C^2(\mathbb{R})$ is convex. Let $u_0\in W^{1,\infty}(\mathbb{T})$ be semiconcave with constant $C_0$. There exists $C>0$, depending only on $s$, such that
\[
	\left\|\partial_xu^\varepsilon(\cdot,t)-\partial_xu^\eta(\cdot,t)\right\|_{L^1(\mathbb{T})}\leq C\,C_0\big((\varepsilon-\eta)t\big)^{\frac{1}{2s}},
\]
for every $t\in[0,T]$ and $0\leq\eta\leq\varepsilon\leq1$.
\end{proposition}

\begin{proof}
For ease of notation, we set $v^\varepsilon\coloneqq \partial_xu^\varepsilon$. It suffices to consider $u_0\in C^\infty(\mathbb{T})$ and $0<\eta<\varepsilon$. Indeed, the case $\eta=\varepsilon$ is trivial, and the remaining ones follow by taking limits, with respect to the approximation in Remark \ref{rem_Hp2} and as $\eta\to0$, since the uniform convergence of functions which are semiconcave with the same constant implies the convergence of their gradients in $L^1$. In this setting, $v^\varepsilon$ solves $\partial_tv^\varepsilon+\partial_x(H(v^\varepsilon))=\varepsilon\mathcal{L} v^\varepsilon$ in $\mathbb{T}\times(0,T]$. Moreover, Proposition \ref{prop_semiconc}-(i) gives $\partial_xv^\varepsilon\leq C_0$. Since $v^\varepsilon(\cdot,t)$ and $\partial_xv^\varepsilon(\cdot,t)$ have zero average in $\mathbb{T}$, we get
\begin{equation}\label{eq_tv}
	\left\|v^\varepsilon(\cdot,t)\right\|_{L^\infty(\mathbb{T})}\leq\left\|\partial_xv^\varepsilon(\cdot,t)\right\|_{L^1(\mathbb{T})}\leq2C_0,
\end{equation}
for every $t\in[0,T]$ and $\varepsilon>0$. We split the remainder of the proof into three steps.

\medskip

\noindent{\bf Step 1 - }We start by doubling the variables. Let $(\zeta_\delta)_{\delta>0}$ be a standard mollifying family in $\mathbb{R}$. For $\delta\in(0,\frac12]$, we regard $\zeta_\delta$ as a $1$-periodic function, and notice that $\|\zeta_\delta'\|_{L^1(\mathbb{T})}\leq c_0\delta^{-1}$, for some $c_0>0$. For $\kappa>0$, set $\Phi_\kappa(r)\coloneqq (r^2+\kappa^2)^{\frac12}$, $W(x,y,t)\coloneqq v^\varepsilon(x,t)-v^\eta(y,t)$ and
\[
	E_\kappa(t)\coloneqq \int_{\mathbb{T}}\int_{\mathbb{T}}\Phi_\kappa\big(W(x,y,t)\big)\zeta_\delta(x-y)\,\mathrm{d} x\,\mathrm{d} y.
\]
For a twice continuously differentiable function $F$ in $\mathbb{T}\times\mathbb{T}$, we denote by $\mathcal{L}_xF$ the function obtained by applying $\mathcal{L}$ with respect to the variable $x$, and set
\[
	\mathcal{L}_{\rm diag}F(x,y)\coloneqq \int_{\mathbb{R}}\Big(F(x+z,y+z)-F(x,y)-z\,(\partial_x+\partial_y)F(x,y)\mathbf{1}_{\{|z|\leq1\}}\Big)K(z)\,\mathrm{d} z,
\]
which acts along the diagonal direction. We have
\[
	\varepsilon\mathcal{L} v^\varepsilon(x,t)-\eta\mathcal{L} v^\eta(y,t)=\eta\,\mathcal{L}_{\rm diag}W(x,y,t)+(\varepsilon-\eta)\mathcal{L}_xW(x,y,t).
\]
Because $\Phi_\kappa$ is convex, the argument in the proof of \eqref{eq_kato} yields $\Phi_\kappa'(W)\mathcal{L}_{\rm diag}W\leq\mathcal{L}_{\rm diag}[\Phi_\kappa(W)]$, as well as $\Phi_\kappa'(W)\mathcal{L}_xW\leq\mathcal{L}_x[\Phi_\kappa(W)]$. Moreover, the function $(x,y)\mapsto\zeta_\delta(x-y)$ is invariant under translations along the diagonal. Hence, a change of variables and an integration by parts show that the integral of $\mathcal{L}_{\rm diag}[\Phi_\kappa(W)]\,\zeta_\delta(x-y)$ over $\mathbb{T}\times\mathbb{T}$ vanishes. Therefore, the equations satisfied by $v^\varepsilon$ and $v^\eta$, combined with \eqref{eq_duality}, yield
\begin{equation}\label{eq_doubling1d}
	E_\kappa'(t)\leq J_\kappa(t)+(\varepsilon-\eta)I_x(t),
\end{equation}
for every $t\in(0,T]$. Here, $I_x$ stands for the integral over $\mathbb{T}\times\mathbb{T}$ of $\Phi_\kappa(W(x,y,t))\,\mathcal{L}^*_x[\zeta_\delta(\cdot-y)](x)$, and $J_\kappa$ gathers the terms involving the Hamiltonian. An integration by parts shows that $J_\kappa$ is the integral of $(Q^1_\kappa-Q^2_\kappa)(v^\varepsilon(x,t),v^\eta(y,t))\,\zeta_\delta'(x-y)$, where
\[
	Q^1_\kappa(\alpha,\beta)\coloneqq \int_\beta^\alpha\Phi_\kappa'(r-\beta)H'(r)\,\mathrm{d} r\hspace{.3in}\mbox{and}\hspace{.3in}Q^2_\kappa(\alpha,\beta)\coloneqq \int_\beta^\alpha\Phi_\kappa'(\alpha-r)H'(r)\,\mathrm{d} r.
\]
As $\kappa\to0$, both functions converge to $(\alpha,\beta)\mapsto\operatorname{sgn}(\alpha-\beta)\big(H(\alpha)-H(\beta)\big)$, uniformly on compact sets. Hence, $J_\kappa\to0$, uniformly in $[0,T]$.

\medskip

\noindent{\bf Step 2 - }Next, we estimate $I_x$. Recall that $\mathcal{L}^*$ is defined as in \eqref{eq_L}, with $K(z)$ replaced with $K(-z)$, and that $K(z)=(1+\sigma\operatorname{sgn}z)|z|^{-1-2s}$, since $d=1$. Hence, $I_x=\int_{\mathbb{R}}\Theta(z)K(z)\,\mathrm{d} z$, where $\Theta(z)$ stands for the integral over $\mathbb{T}\times\mathbb{T}$ of
\[
	\Phi_\kappa\big(W(x,y,t)\big)\Big(\zeta_\delta(x-y-z)-\zeta_\delta(x-y)+z\,\zeta_\delta'(x-y)\mathbf{1}_{\{|z|\leq1\}}\Big).
\]
If $|z|\leq\delta$, we write the term in parentheses as $z^2\int_0^1(1-r)\zeta_\delta''(x-y-rz)\,\mathrm{d} r$ and integrate by parts with respect to $x$. Because $|\Phi_\kappa'|\leq1$, we get $|\Theta(z)|\leq\frac{c_0}{2\delta}|z|^2\|\partial_xv^\varepsilon(\cdot,t)\|_{L^1(\mathbb{T})}$. If $|z|>\delta$, a change of variables and the inequality $|\Phi_\kappa(\alpha)-\Phi_\kappa(\beta)|\leq|\alpha-\beta|$ bound the contribution of $\zeta_\delta(x-y-z)-\zeta_\delta(x-y)$ by $\|v^\varepsilon(\cdot+z,t)-v^\varepsilon(\cdot,t)\|_{L^1(\mathbb{T})}$, whereas an integration by parts bounds the contribution of the remaining term by $|z|\|\partial_xv^\varepsilon(\cdot,t)\|_{L^1(\mathbb{T})}$. Hence, $|\Theta(z)|\leq2|z|\|\partial_xv^\varepsilon(\cdot,t)\|_{L^1(\mathbb{T})}$ in this case. The integrals of $|z|^2K(z)$ over $\{|z|\leq\delta\}$ and of $|z|K(z)$ over $\{|z|>\delta\}$ equal $\frac{\delta^{2-2s}}{1-s}$ and $\frac{2\delta^{1-2s}}{2s-1}$, respectively. Therefore, it follows from \eqref{eq_tv} that $|I_x|\leq2c_1C_0\delta^{1-2s}$, with $c_1\coloneqq \frac{c_0}{2(1-s)}+\frac{4}{2s-1}$.

\medskip

\noindent{\bf Step 3 - }We integrate \eqref{eq_doubling1d} and let $\kappa\to0$. Denote by $E_0$ the quantity $E_\kappa$, with $\Phi_\kappa$ replaced with the absolute value. Steps 1 and 2 yield $E_0(t)\leq E_0(0)+2c_1C_0(\varepsilon-\eta)t\,\delta^{1-2s}$. Because $v^\varepsilon(\cdot,0)=v^\eta(\cdot,0)$, and $\zeta_\delta$ is supported in $(-\delta,\delta)$, it follows from \eqref{eq_tv} that $E_0(0)\leq2C_0\delta$. Similarly, $E_0(t)$ differs from $\|v^\varepsilon(\cdot,t)-v^\eta(\cdot,t)\|_{L^1(\mathbb{T})}$ by at most $2C_0\delta$. Therefore,
\[
	\left\|v^\varepsilon(\cdot,t)-v^\eta(\cdot,t)\right\|_{L^1(\mathbb{T})}\leq4C_0\delta+2c_1C_0(\varepsilon-\eta)t\,\delta^{1-2s},
\]
for every $\delta\in(0,\frac12]$. Let $t>0$. If $((\varepsilon-\eta)t)^{\frac{1}{2s}}\leq\frac12$, we take $\delta\coloneqq ((\varepsilon-\eta)t)^{\frac{1}{2s}}$. Otherwise, \eqref{eq_tv} bounds the left-hand side by $4C_0$, which is smaller than $8C_0((\varepsilon-\eta)t)^{\frac{1}{2s}}$. Since $c_1>2$, the result follows in both cases, with $C\coloneqq 4+2c_1$.
\end{proof}

\begin{remark}[Fractal conservation laws]\label{rem_scl}
In the one-dimensional setting, our results have consequences for scalar conservation laws regularised by nonsymmetric stable operators. Let $d=1$ and suppose $H=H(p)$ is convex. Because $\mathcal{L}$ commutes with translations, the function $v^\varepsilon\coloneqq \partial_xu^\varepsilon$ solves
\[
	\partial_tv^\varepsilon+\partial_x\big(H(v^\varepsilon)\big)=\varepsilon\mathcal{L} v^\varepsilon\hspace{.3in}\mbox{in}\hspace{.1in}\mathbb{T}\times(0,T),
\]
with $v^\varepsilon(\cdot,0)=\partial_xu_0$. In this context, the semiconcavity of the initial datum amounts to the one-sided Lipschitz condition $\partial_xv^\varepsilon(\cdot,0)\leq C_0$, and Proposition \ref{prop_semiconc}-(i) states that this condition is propagated by the regularised problem, uniformly in $\varepsilon$; that is, $\partial_xv^\varepsilon\leq C_0$ in $\mathbb{T}\times[0,T]$.

The function $v^0\coloneqq \partial_xu^0$ is the entropy solution to $\partial_tv^0+\partial_x(H(v^0))=0$, with initial datum $\partial_xu_0$. Indeed, let $\Phi\in C^2(\mathbb{R})$ be convex and let $Q$ be such that $Q'=\Phi'H'$. Arguing as in the proof of \eqref{eq_kato}, we get $\partial_t\Phi(v^\varepsilon)+\partial_x(Q(v^\varepsilon))\leq\varepsilon\mathcal{L}[\Phi(v^\varepsilon)]$. Because of \eqref{eq_hallspreto}, $v^\varepsilon\to v^0$ in $C([0,T];L^1(\mathbb{T}))$, with uniform bounds. By testing this inequality against nonnegative smooth functions, resorting to \eqref{eq_duality}, and letting $\varepsilon\to0$, we conclude that $\partial_t\Phi(v^0)+\partial_x(Q(v^0))\leq0$ in the sense of distributions; the Kruzhkov entropies follow by approximation.

Theorem \ref{thm_main2} and Proposition \ref{prop_grad1d} imply
\[
	\left\|v^\varepsilon-v^0\right\|_{L^\infty(0,T;W^{-1,p}(\mathbb{T}))}\leq C_p\,\varepsilon\hspace{.3in}\mbox{and}\hspace{.3in}\left\|v^\varepsilon(\cdot,t)-v^0(\cdot,t)\right\|_{L^1(\mathbb{T})}\leq C(\varepsilon t)^{\frac{1}{2s}},
\]
for every $p\in[1,p_s)$ and $t\in[0,T]$. For $p=1$, the first inequality is the nonlocal, nonsymmetric counterpart of the convergence rate in the weak ${\rm Lip}'$-topology available for the classical vanishing viscosity method; see \cite{Tadmor}. The exponent in the second one cannot be improved. Indeed, for the Hamiltonians and the profiles in Proposition \ref{prop_optimal}-(ii), the representation of the solutions in the proof of that proposition shows that $u^\varepsilon(\cdot,t)-u^0(\cdot,t)$ has zero average in $\mathbb{T}$. Hence, this function vanishes at some point, and its sup-norm is at most $\|v^\varepsilon(\cdot,t)-v^0(\cdot,t)\|_{L^1(\mathbb{T})}$. Therefore, the latter is bounded from below by $c\,(\varepsilon t)^{\frac{1}{2s}}$, if $\varepsilon t<\tau_0$.

In higher dimensions, the gradient of $u^\varepsilon$ solves a system of equations, and the argument in the proof of Proposition \ref{prop_grad1d} is not available. Whether the gradients of the solutions to \eqref{eq_main} converge in $L^1$ with the rate $\varepsilon^{1/(2s)}$, if $d\geq2$, is, to the best of our knowledge, an open question.
\end{remark}

We close this section with the analysis of merely Lipschitz-continuous initial data, for uniformly convex Hamiltonians which do not depend on the space variable. In this setting, the semiconcavity constant of the solutions behaves as $t^{-1}$, and the bound for the divergence in Lemma \ref{lem_div} is no longer integrable near $t=0$. Nevertheless, the rate of order $\varepsilon$ in $L^p$ remains available in a range of parameters.

\begin{proposition}[Lipschitz-continuous initial data]\label{prop_lipdata}
Let $H=H(p)\in C^2(\mathbb{R}^d)$ and $u_0\in W^{1,\infty}(\mathbb{T}^d)$, and set $\Lambda\coloneqq \|Du_0\|_{L^\infty(\mathbb{T}^d)}$. Suppose there exist constants $0<\theta\leq\Theta$ such that
\[
	\theta I\leq D^2H(p)\leq\Theta I,
\]
for every $|p|\leq\Lambda$, and set $\gamma\coloneqq \frac{d\,\Theta}{\theta}$. For $\varepsilon\in(0,1]$, let $u^\varepsilon$ be the solution to \eqref{eq_main} with initial datum $u_0$.
\begin{enumerate}
	\item[(i)] For every $x,z\in\mathbb{R}^d$, $t\in(0,T]$ and $\varepsilon\in(0,1]$, we have
	\[
		u^\varepsilon(x+z,t)+u^\varepsilon(x-z,t)-2u^\varepsilon(x,t)\leq\frac{|z|^2}{\theta t}.
	\]
	\item[(ii)] There exists $C>0$ such that
	\[
		u^\varepsilon(x,t)-u^\eta(x,t)\leq C(\varepsilon-\eta),
	\]
	for every $(x,t)\in\mathbb{T}^d\times[0,T]$ and $0\leq\eta\leq\varepsilon\leq1$.
	\item[(iii)] Suppose $(1+\gamma)(2s-1)<1$. For every $p\in(1+\gamma,p_s)$, there exists $C_p>0$ such that
	\[
		\left\|u^\varepsilon-u^\eta\right\|_{L^\infty(0,T;L^p(\mathbb{T}^d))}\leq C_p(\varepsilon-\eta),
	\]
	for every $0\leq\eta\leq\varepsilon\leq1$. In particular, the same estimate holds in $L^q(\mathbb{T}^d)$, for every $q\in[1,p]$.
\end{enumerate}
The constants $C$ and $C_p$ depend only on $p$, $d$, $s$, $|\sigma|$, $T$, $\theta$, $\Theta$ and $\Lambda$.
\end{proposition}

\begin{proof}
If $\Lambda=0$, the initial datum is constant, and $u^\varepsilon(x,t)=u_0-tH(0)$, for every $\varepsilon\in[0,1]$; hence, the conclusions hold trivially. In the sequel, we suppose $\Lambda>0$. Because of the approximation argument in Remark \ref{rem_Hp2}, it suffices to establish the result for $u_0\in C^\infty(\mathbb{T}^d)$, with constants depending on the initial datum only through $\Lambda$. In this case, the solutions are classical, and $\|Du^\varepsilon\|_{L^\infty}\leq\Lambda$; see Remark \ref{rem_Hp}. In particular, (i) follows from Proposition \ref{prop_semiconc}-(iii). We also suppose $\eta>0$; the case $\eta=0$ follows from Theorem \ref{thm_main1}, by taking the limit. We divide the remainder of the proof into three steps.

\medskip

\noindent{\bf Step 1 - }We start with a one-sided bound for $\mathcal{L} u^\varepsilon$. Let $u\in C^2(\mathbb{T}^d)$ be semiconcave with constant $\mathcal{C}>0$, with $\|Du\|_{L^\infty}\leq\Lambda$, and fix $\delta\in(0,1]$. Arguing as in the proofs of Lemma \ref{lem_onesided} and Proposition \ref{prop_interp_lip}, we obtain
\[
	\mathcal{L} u(x)\leq\frac{\omega_{d-1}\,\mathcal{C}}{4(1-s)}\delta^{2-2s}+C_4\Lambda\delta^{1-2s}+\frac{\sqrt d\,\omega_{d-1}}{4s}\Lambda,
\]
for every $x\in\mathbb{T}^d$. Indeed, the first term on the right-hand side bounds $I_{\rm in}(\delta)$ from above because of semiconcavity. The remaining ones bound $I_{\rm out}(\delta)$ and the drift term. Taking $\mathcal{C}\coloneqq (\theta t)^{-1}$ and $\delta\coloneqq \min\{1,\theta\Lambda t\}$, we conclude that
\begin{equation}\label{eq_lip1}
	\mathcal{L} u^\varepsilon(x,t)\leq c_0\Lambda\left(1+(\theta\Lambda t)^{1-2s}\right),\hspace{.3in}\mbox{with}\hspace{.3in}c_0\coloneqq \frac{\omega_{d-1}}{4(1-s)}+C_4+\frac{\sqrt d\,\omega_{d-1}}{4s},
\end{equation}
for every $(x,t)\in\mathbb{T}^d\times(0,T]$. Since $2s-1<1$, the right-hand side of \eqref{eq_lip1} is integrable in $(0,T)$.

\medskip

\noindent{\bf Step 2 - }Now we prove (ii). Set $w\coloneqq u^\varepsilon-u^\eta$, which solves \eqref{eq_w}, and fix $0<t_0<t_1\leq T$ and a probability density $\alpha\in C^\infty(\mathbb{T}^d)$. Let $\rho$ be the solution to the adjoint problem in $\mathbb{T}^d\times(t_0,t_1)$, with vector field $\bar b$, as in \eqref{eq_barb}, viscosity $\eta$, and terminal datum $\alpha$. The duality formula in Proposition \ref{prop_adjoint}-(iii), in the interval $(t_0,t_1)$, yields
\[
	\int_{\mathbb{T}^d}w(x,t_1)\alpha(x)\,\mathrm{d} x=\int_{\mathbb{T}^d}w(x,t_0)\rho(x,t_0)\,\mathrm{d} x+(\varepsilon-\eta)\int_{t_0}^{t_1}\int_{\mathbb{T}^d}\mathcal{L} u^\varepsilon\rho\,\mathrm{d} x\,\mathrm{d} t.
\]
Because $\rho\geq0$ has unit mass, \eqref{eq_lip1} implies
\[
	\int_{\mathbb{T}^d}w(x,t_1)\alpha(x)\,\mathrm{d} x\leq\left\|w(\cdot,t_0)\right\|_{L^\infty(\mathbb{T}^d)}+(\varepsilon-\eta)c_0\Lambda\int_0^T\left(1+(\theta\Lambda t)^{1-2s}\right)\,\mathrm{d} t.
\]
Since $w$ is continuous and vanishes at $t=0$, we let $t_0\to0$ to conclude the proof of (ii).

\medskip

\noindent{\bf Step 3 - }It remains to verify (iii). Fix $p\in(1+\gamma,p_s)$ and $\phi\in C^\infty(\mathbb{T}^d)$, with $\|\phi\|_{L^{p'}(\mathbb{T}^d)}\leq1$, and let $\rho$ be as in Step 2, with terminal datum $\phi$. Because of (i), Lemma \ref{lem_LpL} gives
\[
	\left\|\mathcal{L} u^\varepsilon(\cdot,t)\right\|_{L^p(\mathbb{T}^d)}\leq\frac{p}{p+1}\cdot\frac{\omega_{d-1}}{\frac1p-\frac1{p_s}}(2\Lambda)^{1-\frac1p}\left(\frac{d+1}{\theta t}\right)^{\frac1p}+\frac{\sqrt d\,\omega_{d-1}}{4s}\Lambda\leq N\left(1+t^{-\frac1p}\right),
\]
for some constant $N>0$. In addition, arguing as in the proof of Lemma \ref{lem_div}, we get
\[
	\operatorname{div}\bar b(x,t)\leq\frac{d\,\Theta}{\theta t}=\frac\gamma t,
\]
for every $(x,t)\in\mathbb{T}^d\times(0,T]$. Hence, Lemma \ref{lem_Lr}, in the interval $(t_0,t_1)$ and with $\Lambda_0(t)\coloneqq \gamma/t$, implies
\[
	\left\|\rho(\cdot,t)\right\|_{L^{p'}(\mathbb{T}^d)}\leq\exp\left(\frac1p\int_t^{t_1}\frac\gamma\tau\,\mathrm{d}\tau\right)=\left(\frac{t_1}{t}\right)^{\frac\gamma p},
\]
for every $t\in[t_0,t_1]$. Moreover, since the measure of $\mathbb{T}^d$ is one, we have $\|\rho(\cdot,t_0)\|_{L^1(\mathbb{T}^d)}\leq\|\phi\|_{L^1(\mathbb{T}^d)}$, and the latter is at most $1$. By combining these inequalities with the duality formula, we obtain
\[
	\int_{\mathbb{T}^d}w(x,t_1)\phi(x)\,\mathrm{d} x\leq\left\|w(\cdot,t_0)\right\|_{L^\infty(\mathbb{T}^d)}+(\varepsilon-\eta)NT^{\frac\gamma p}\int_0^T\left(t^{-\frac\gamma p}+t^{-\frac{1+\gamma}{p}}\right)\,\mathrm{d} t.
\]
The integral on the right-hand side is finite, since $p>1+\gamma$. We let $t_0\to0$ and take the supremum with respect to $\phi$ to complete the proof.
\end{proof}

\begin{remark}[On the condition in Proposition \ref{prop_lipdata}-(iii)]\label{rem_lipcond}
Because $\gamma\geq d$, the condition $(1+\gamma)(2s-1)<1$ requires $s<\frac{d+2}{2(d+1)}$. For instance, if $d=1$ and $H(p)=\frac12|p|^2$, it amounts to $s<\frac34$. If the condition fails, the argument in Step 3 breaks down, since the product of the bounds for $\mathcal{L} u^\varepsilon$ and for the adjoint variable is no longer integrable near $t=0$. In this case, we do not know whether the rate of order $\varepsilon$ in $L^1$ holds for Lipschitz-continuous initial data. This is the reason why Theorem \ref{thm_main2} relies on the uniform semiconcavity in \eqref{eq_unifsemic}, which stems from the semiconcavity of the initial datum. In contrast, the one-sided estimate in Proposition \ref{prop_lipdata}-(ii) requires no restriction on the parameters.

Under the condition in Proposition \ref{prop_lipdata}-(iii), the conclusions of Theorem \ref{thm_main2}-(ii) and (iii) also hold for Lipschitz-continuous initial data. Indeed, we argue as in Step 3 of the proof of Theorem \ref{thm_main2}, in the interval $(t_0,t_1)$, with terminal datum $\alpha_n$. Because of Proposition \ref{prop_lipdata}-(i), Lemma \ref{lem_weak} applies to $u^\varepsilon(\cdot,t)$ with $C=(\theta t)^{-1}$; hence, the corresponding constant satisfies $N_*((\theta t)^{-1},\Lambda)\leq N(1+t^{-(2s-1)})$, for some $N>0$. In addition, Lemma \ref{lem_Lr}, with $r=\infty$ and $\Lambda_0(t)=\gamma/t$, gives $\|\rho_n(\cdot,t)\|_{L^\infty}\leq(t_1/t)^\gamma|E|^{-1}$. The product $N_*((\theta t)^{-1},\Lambda)\|\rho_n(\cdot,t)\|_{L^\infty}^{1/p_s}$ is bounded by a multiple of $(1+t^{-(2s-1)})t^{-\gamma(2s-1)}|E|^{-1/p_s}$, which is integrable near $t=0$ precisely when $(1+\gamma)(2s-1)<1$. Since $\rho_n\geq0$ has unit mass, the term involving $w(\cdot,t_0)$ vanishes as $t_0\to0$. This yields \eqref{eq_main2w}, and Step 4 applies verbatim, since Theorem \ref{thm_main1} holds for Lipschitz-continuous initial data; see Remark \ref{rem_Hp}.
\end{remark}

\section{The semigroup generated by \texorpdfstring{$\mathcal{L}$}{L}}\label{sec_semigroup}

In this section we examine the semigroup generated by $\mathcal{L}$. We compute the symbol of the operator, establish the decay of the associated kernel, and derive the smoothing effect of the semigroup. These facts are used in Section \ref{sec_optimal}, in the analysis of the optimality of the exponents, and in Appendix \ref{sec_appendix}, in the study of \eqref{eq_main} and of the adjoint problem. Throughout this section, Assumption [A\ref{A_sub}] is in force, and the dimension $d$, the order $2s$ and the vector $\sigma$ are fixed; the constants depend on these quantities, and we do not display this dependence.

We start with the Fourier symbol of $\mathcal{L}$. We use the convention $\hat\varphi(\xi)\coloneqq \int_{\mathbb{R}^d}\varphi(x)e^{-ix\cdot\xi}\,\mathrm{d} x$, for $\varphi\in L^1(\mathbb{R}^d)$. With a slight abuse of notation, we denote by $\hat{\mathcal{L}}$ the Fourier multiplier associated with $\mathcal{L}$; that is, the function such that $\widehat{\mathcal{L}\varphi}=\hat{\mathcal{L}}\hat\varphi$, for every $\varphi$ in the Schwartz class. Because the kernel is not symmetric, the sign in the exponential defining the Fourier transform determines the sign of the imaginary part of $\hat{\mathcal{L}}$.

\begin{lemma}[Fourier symbol]\label{lem_symbol}
There exist constants $\lambda_{d,s}>0$, $\kappa_{d,s}\neq0$ and $\beta_{d,s}>0$, depending only on $d$ and $s$, such that
\begin{equation}\label{eq_symbol}
	\hat{\mathcal{L}}(\xi)=-\lambda_{d,s}|\xi|^{2s}+i\kappa_{d,s}|\xi|^{2s}\big(\sigma\cdot\bar\xi\,\big)+i\beta_{d,s}(\sigma\cdot\xi),
\end{equation}
for every $\xi\neq0$, where $\bar\xi\coloneqq \xi/|\xi|$, and $\hat{\mathcal{L}}(0)=0$. Moreover, $\lambda_{d,s}=c_{d,s}^{-1}$ and $\beta_{d,s}=\dfrac{\omega_{d-1}}{d(2s-1)}$.
\end{lemma}

\begin{proof}
In polar coordinates $z=r\theta$, we have $K(z)\,\mathrm{d} z=a(\theta)r^{-1-2s}\,\mathrm{d} r\,\mathrm{d}\theta$. Hence,
\[
	\hat{\mathcal{L}}(\xi)=\int_{\mathbb{R}^d}\left(e^{iz\cdot\xi}-1-iz\cdot\xi\mathbf{1}_{\{|z|\leq1\}}\right)K(z)\,\mathrm{d} z=\int_{\mathbb{S}^{d-1}}\Psi_{2s}(\xi\cdot\theta)a(\theta)\,\mathrm{d}\theta,
\]
where
\[
	\Psi_{2s}(\tau)\coloneqq \int_0^\infty\left(e^{i\tau r}-1-i\tau r\mathbf{1}_{\{r\leq1\}}\right)r^{-1-2s}\,\mathrm{d} r
\]
is the characteristic exponent of a one-dimensional, spectrally one-sided stable process, with the truncation of the compensator in \eqref{eq_L}; the resulting linear term accounts for the deterministic drift discussed in Section \ref{subsec_operators}. Because $2s\in(1,2)$, a classical computation yields
\[
	\Psi_{2s}(\tau)=-\gamma_s|\tau|^{2s}\left(1-i\tan(\pi s)\operatorname{sgn}\tau\right)+\frac{i\tau}{2s-1},
\]
where $\gamma_s\coloneqq -\Gamma(-2s)\cos(\pi s)>0$; see, for instance, \cite[Section 14]{Sato}. We notice that $\tan(\pi s)\neq0$ for $s\in(1/2,1)$.

Now, recall $a(\theta)=1+\sigma\cdot\theta$ and split the integral according to the parity in $\theta$. The real part of $\Psi_{2s}(\xi\cdot\theta)$ is even in $\theta$. Therefore, its integral against $\sigma\cdot\theta$ vanishes, whereas its integral against $1$ gives $-\lambda_{d,s}|\xi|^{2s}$, with
\[
	\lambda_{d,s}\coloneqq \gamma_s\int_{\mathbb{S}^{d-1}}\big|\bar\xi\cdot\theta\big|^{2s}\,\mathrm{d}\theta,
\]
which does not depend on $\bar\xi$. The imaginary part of $\Psi_{2s}(\xi\cdot\theta)$ is odd in $\theta$. Hence, its integral against $1$ vanishes, and its integral against $\sigma\cdot\theta$ gives
\[
	\gamma_s\tan(\pi s)\,\sigma\cdot W(\xi)+\frac{1}{2s-1}\,\sigma\cdot\int_{\mathbb{S}^{d-1}}\theta(\xi\cdot\theta)\,\mathrm{d}\theta,
\]
where
\[
	W(\xi)\coloneqq \int_{\mathbb{S}^{d-1}}(\xi\cdot\theta)|\xi\cdot\theta|^{2s-1}\theta\,\mathrm{d}\theta.
\]
The map $W$ is homogeneous of degree $2s$ and commutes with orthogonal transformations. Therefore, $W(\xi)=w_{d,s}|\xi|^{2s}\bar\xi$, where
\[
	w_{d,s}\coloneqq \int_{\mathbb{S}^{d-1}}\big|\bar\xi\cdot\theta\big|^{2s+1}\,\mathrm{d}\theta>0.
\]
Finally,
\[
	\int_{\mathbb{S}^{d-1}}\theta(\xi\cdot\theta)\,\mathrm{d}\theta=\frac{\omega_{d-1}}{d}\,\xi.
\]
By combining these computations, we obtain \eqref{eq_symbol}, with $\kappa_{d,s}\coloneqq \gamma_sw_{d,s}\tan(\pi s)$ and $\beta_{d,s}$ as in the statement of the lemma. The identity $\lambda_{d,s}=c_{d,s}^{-1}$ follows from \eqref{eq_fraclap}, by taking $\sigma=0$.
\end{proof}

The local drift in \eqref{eq_symbol} stems from the truncation of the compensator in \eqref{eq_L}. We continue with an elementary result on the decay of Fourier integrals.

\begin{lemma}\label{lem_fourier}
Let $a>0$ and fix an integer $N>d+a$. Let $m\in C^\infty(\mathbb{R}^d\setminus\{0\})$ and suppose there exists $C_m>0$ such that, for every multi-index $\gamma$ with $|\gamma|\leq N$, we have
\[
	|\partial^\gamma m(\xi)|\leq C_m|\xi|^{a-|\gamma|}\hspace{.1in}\mbox{if}\hspace{.1in}0<|\xi|\leq1,\hspace{.3in}\mbox{and}\hspace{.3in}|\partial^\gamma m(\xi)|\leq C_m|\xi|^{-d-1}\hspace{.1in}\mbox{if}\hspace{.1in}|\xi|\geq\frac12.
\]
Then $m\in L^1(\mathbb{R}^d)$ and there exists $C>0$ such that
\[
	\left|\int_{\mathbb{R}^d}m(\xi)e^{iy\cdot\xi}\,\mathrm{d}\xi\right|\leq\frac{C}{(1+|y|)^{d+a}},
\]
for every $y\in\mathbb{R}^d$.
\end{lemma}

\begin{proof}
Let $\vartheta\in C^\infty_c(\mathbb{R}^d)$ be supported in $\{1/2<|\xi|<2\}$ and such that $\sum_{j\in\mathbb{Z}}\vartheta(2^j\xi)=1$, for every $\xi\neq0$. Set $m_j(\xi)\coloneqq \vartheta(2^j\xi)m(\xi)$, for $j\geq1$, and $m_\infty\coloneqq m-\sum_{j\geq1}m_j$. Denote by $\check m_j$ and $\check m_\infty$ the corresponding Fourier integrals.

The function $m_\infty$ is smooth and supported in $\{|\xi|\geq1/2\}$, and $\partial^\gamma m_\infty\in L^1(\mathbb{R}^d)$ for $|\gamma|\leq N$. Integrating by parts, we get $|y^\gamma\check m_\infty(y)|\leq C$, for $|\gamma|\leq N$; hence, $|\check m_\infty(y)|\leq C(1+|y|)^{-N}$. For $j\geq1$, the function $m_j$ is supported in $\{2^{-j-1}<|\xi|<2^{-j+1}\}$, whose measure is bounded by $C2^{-jd}$, and satisfies $|\partial^\gamma m_j|\leq C2^{-j(a-|\gamma|)}$, for $|\gamma|\leq N$. Therefore,
\[
	|\check m_j(y)|\leq C\min\left\{2^{-j(d+a)},\,2^{j(N-d-a)}|y|^{-N}\right\}.
\]
If $|y|\leq1$, we use the first bound and sum with respect to $j\geq1$. If $|y|>1$, we use the second bound for $2^j\leq|y|$, and the first one otherwise; since $N>d+a$, both sums are bounded by $C|y|^{-d-a}$. The result follows.
\end{proof}

In the sequel we examine the kernel of the semigroup generated by $\mathcal{L}$. Recall the symbol $\hat{\mathcal{L}}$ in \eqref{eq_symbol} and set
\[
	\psi(\xi)\coloneqq \hat{\mathcal{L}}(\xi)-i\beta_{d,s}(\sigma\cdot\xi)=-\lambda_{d,s}|\xi|^{2s}+i\kappa_{d,s}|\xi|^{2s-1}(\sigma\cdot\xi).
\]
The function $\psi$ is smooth in $\mathbb{R}^d\setminus\{0\}$ and homogeneous of degree $2s$. Moreover, since $2s>1$, a computation similar to the one in the proof of Lemma \ref{lem_symbol} yields
\begin{equation}\label{eq_LK}
	\psi(\xi)=\int_{\mathbb{R}^d}\left(e^{iz\cdot\xi}-1-iz\cdot\xi\right)K(z)\,\mathrm{d} z.
\end{equation}

\begin{lemma}[Stable kernel]\label{lem_kernel}
For $\tau>0$, set
\[
	q_\tau(y)\coloneqq \frac{1}{(2\pi)^d}\int_{\mathbb{R}^d}e^{\tau\psi(\xi)}e^{iy\cdot\xi}\,\mathrm{d}\xi\hspace{.3in}\mbox{and}\hspace{.3in}p_\tau(y)\coloneqq q_\tau(y+\tau\beta_{d,s}\sigma).
\]
Then $p_\tau\in C^\infty(\mathbb{R}^d)$ is a probability density, $\hat p_\tau=e^{\tau\hat{\mathcal{L}}}$, and $q_\tau(y)=\tau^{-\frac{d}{2s}}q_1(\tau^{-\frac{1}{2s}}y)$. In addition, for every multi-index $k$, there exists $C_k>0$ such that
\begin{equation}\label{eq_kernel_decay}
	\left|D^kq_1(y)\right|\leq\frac{C_k}{(1+|y|)^{d+2s+|k|}},
\end{equation}
for every $y\in\mathbb{R}^d$. In particular, for every $a\in[0,1]$, we have
\begin{equation}\label{eq_kernel_L1}
	\int_{\mathbb{R}^d}|y|^a\left|D^kq_\tau(y)\right|\,\mathrm{d} y\leq C_k\,\tau^{\frac{a-|k|}{2s}}.
\end{equation}
\end{lemma}

\begin{proof}
Because of \eqref{eq_LK} and the L\'evy--Khintchine formula, $e^{\tau\psi}$ is the characteristic function of a random vector $X_\tau$ in $\mathbb{R}^d$; that is, $\mathbb{E}\,e^{i\xi\cdot X_\tau}=e^{\tau\psi(\xi)}$, for every $\xi\in\mathbb{R}^d$; see \cite[Theorem 8.1]{Sato}. Since $|e^{\tau\psi(\xi)}|=e^{-\tau\lambda_{d,s}|\xi|^{2s}}$, the law of $X_\tau$ has a smooth density. With our convention for the Fourier transform, the characteristic function of a random vector is the Fourier transform of the law of its reflection. Hence, the Fourier inversion formula ensures that $q_\tau$ is the density of $-X_\tau$. In particular, $q_\tau$ is a probability density, and $\hat q_\tau=e^{\tau\psi}$. The scaling property follows from the homogeneity of $\psi$, and the identity $\hat p_\tau=e^{\tau\hat{\mathcal{L}}}$ from the definition of $p_\tau$.

To prove \eqref{eq_kernel_decay}, let $\chi\in C^\infty_c(\mathbb{R}^d)$ be such that $\chi\equiv1$ in $B_1$, and write
\[
	(i\xi)^ke^{\psi(\xi)}=(i\xi)^k\chi(\xi)+m(\xi),\hspace{.3in}\mbox{with}\hspace{.3in}m(\xi)\coloneqq (i\xi)^k\left(e^{\psi(\xi)}-\chi(\xi)\right).
\]
The first term on the right-hand side is the Fourier transform of a function in the Schwartz class. Concerning the second one, the homogeneity of $\psi$ gives $|\partial^\gamma\psi(\xi)|\leq C_\gamma|\xi|^{2s-|\gamma|}$. Hence, for $0<|\xi|\leq1$, we have $|\partial^\gamma(e^{\psi}-1)(\xi)|\leq C_\gamma|\xi|^{2s-|\gamma|}$, and Leibniz's rule yields $|\partial^\gamma m(\xi)|\leq C_\gamma|\xi|^{2s+|k|-|\gamma|}$. For $|\xi|\geq1/2$, all the derivatives of $m$ decay faster than any power of $|\xi|$. An application of Lemma \ref{lem_fourier}, with $a\coloneqq 2s+|k|$, leads to \eqref{eq_kernel_decay}. Finally, \eqref{eq_kernel_L1} follows from \eqref{eq_kernel_decay} and the scaling property, since $a\leq1<2s+|k|$.
\end{proof}

For $g\in C(\mathbb{T}^d)$ and $\tau>0$, we set
\[
	\mathcal{S}_\tau g\coloneqq p_\tau\ast g,
\]
and $\mathcal{S}_0g\coloneqq g$. Because $p_\tau$ is a probability density with $\hat p_\tau=e^{\tau\hat{\mathcal{L}}}$, the family $(\mathcal{S}_\tau)_{\tau\geq0}$ is a semigroup of positivity-preserving contractions in $C(\mathbb{T}^d)$, with $\mathcal{S}_\tau1=1$. It commutes with derivatives and with $\mathcal{L}$, and it acts on the Fourier coefficients of $g$ as multiplication by $e^{\tau\hat{\mathcal{L}}(2\pi k)}$, for $k\in\mathbb{Z}^d$. Moreover, the scaling property in Lemma \ref{lem_kernel} implies that $\mathcal{S}_\tau g\to g$ uniformly, as $\tau\to0$, for every $g\in C(\mathbb{T}^d)$. We denote by $(\mathcal{S}^*_\tau)_{\tau\geq0}$ the semigroup associated with $\mathcal{L}^*$; it is given by the convolution with $p_\tau(-\,\cdot)$, and enjoys the same properties. We proceed with the smoothing effect of the semigroup.

\begin{lemma}[Smoothing]\label{lem_smoothing}
Let $a\in[0,1]$ and $\gamma\in(0,1)$, and let $k\geq1$ be an integer. There exists $C>0$ such that
\begin{equation}\label{eq_smoothing}
	\left\|D^k\mathcal{S}_\tau g\right\|_{L^\infty(\mathbb{T}^d)}+\tau^{\frac{\gamma}{2s}}\left[D^k\mathcal{S}_\tau g\right]_{\gamma}\leq C\tau^{-\frac{k-a}{2s}}\left\|g\right\|_{C^a(\mathbb{T}^d)},
\end{equation}
for every $g\in C^a(\mathbb{T}^d)$ and $\tau\in(0,1]$; if $a=0$ or $a=1$, the norm on the right-hand side stands for the norm in $C(\mathbb{T}^d)$ or in $W^{1,\infty}(\mathbb{T}^d)$, respectively. In addition, for every $g\in C^2(\mathbb{T}^d)$ and $\tau>0$, we have
\begin{equation}\label{eq_generator}
	\mathcal{S}_\tau g-g=\int_0^\tau\mathcal{S}_r\,\mathcal{L} g\,\mathrm{d} r.
\end{equation}
\end{lemma}

\begin{proof}
Since $k\geq1$, the integral of $D^kp_\tau$ over $\mathbb{R}^d$ vanishes. Hence,
\[
	D^k\mathcal{S}_\tau g(x)=\int_{\mathbb{R}^d}D^kp_\tau(y)\big(g(x-y)-g(x)\big)\,\mathrm{d} y.
\]
Recall that $p_\tau$ is a translation of $q_\tau$ by $\tau\beta_{d,s}\sigma$, and notice that $|\tau\beta_{d,s}\sigma|^a\leq C\tau^{\frac{a}{2s}}$, for $\tau\in(0,1]$. Hence, \eqref{eq_kernel_L1} holds with $q_\tau$ replaced with $p_\tau$. Since $|g(x-y)-g(x)|\leq2\|g\|_{C^a}|y|^a$, where the factor $2$ is required only if $a=0$, we obtain the bound for the first term on the left-hand side of \eqref{eq_smoothing}. The bound for the H\"older seminorm follows from the preceding one, applied to $k$ and $k+1$, and the inequality $[f]_\gamma\leq2\|f\|_{L^\infty}^{1-\gamma}\|Df\|_{L^\infty}^\gamma$. Finally, \eqref{eq_generator} is immediate if $g$ is a trigonometric polynomial. Because trigonometric polynomials are dense in $C^2(\mathbb{T}^d)$, and $\mathcal{L}:C^2(\mathbb{T}^d)\to C(\mathbb{T}^d)$ is bounded, the general case follows by approximation.
\end{proof}

If $\tau>1$, the semigroup property and the contractivity of $\mathcal{S}_{\tau-1}$ imply that \eqref{eq_smoothing} holds with $\tau$ replaced with $1$ on both sides. In what follows, we use this fact without further mention; it affects only the constants in our estimates.

\section{Optimality of the exponents}\label{sec_optimal}

In this section we make precise the sense in which the exponents in Theorems \ref{thm_main1} and \ref{thm_main2} are optimal. Throughout this section, Assumption [A\ref{A_sub}] is in force. Our findings are the subject of the next proposition. Its proof relies on properties of one-dimensional stable laws, and is detailed in Subsections \ref{subsec_opt_red}--\ref{subsec_opt_corner}.

\begin{proposition}[Optimality of the exponents]\label{prop_optimal}
Let $e\in\mathbb{S}^{d-1}$ and $u_0\in W^{1,\infty}(\mathbb{T}^d)$, and set $\Lambda\coloneqq \|Du_0\|_{L^\infty(\mathbb{T}^d)}$. Let $H\in C^2(\mathbb{R}^d)$ be such that $H(p)=e\cdot p$, for every $|p|\leq\Lambda$.
\begin{enumerate}
	\item[(i)] Suppose $u_0\in C^\infty(\mathbb{T}^d)$ is nonconstant. There exist $c>0$ and $\varepsilon_0>0$ such that
	\[
		\left\|u^\varepsilon(\cdot,t)-u^0(\cdot,t)\right\|_{L^p(\mathbb{T}^d)}\geq\left\|u^\varepsilon(\cdot,t)-u^0(\cdot,t)\right\|_{L^1(\mathbb{T}^d)}\geq c\,\varepsilon\,t,
	\]
	for every $p\in[1,\infty]$, $t\in[0,T]$ and $\varepsilon\in(0,\varepsilon_0)$.
	\item[(ii)] Suppose $u_0(x)=G(x_1)$, where $G:\mathbb{R}\to\mathbb{R}$ is a $1$-periodic, Lipschitz-continuous and semiconcave function, satisfying the assumptions of Lemma \ref{lem_corner}. There exist $c>0$ and $\tau_0\in(0,1]$ such that
	\[
		\left\|u^\varepsilon(\cdot,t)-u^0(\cdot,t)\right\|_{L^\infty(\mathbb{T}^d)}\geq c\,(\varepsilon t)^{\frac{1}{2s}},
	\]
	for every $t\in(0,T]$ and $\varepsilon>0$ such that $\varepsilon t<\tau_0$. In addition, for every $p\in[p_s,\infty)$, there exist $c_p>0$ and $\tau_p\in(0,1]$ such that
	\[
		\left\|u^\varepsilon(\cdot,t)-u^0(\cdot,t)\right\|_{L^p(\mathbb{T}^d)}\geq
		\begin{cases}
			c_p\,(\varepsilon t)^{\frac{p+1}{2sp}}&\hspace{.2in}\mbox{if}\hspace{.1in}p>p_s\\
			c_p\,\varepsilon t\,|\ln(\varepsilon t)|^{\frac{1}{p_s}}&\hspace{.2in}\mbox{if}\hspace{.1in}p=p_s,
		\end{cases}
	\]
	for every $t\in(0,T]$ and $\varepsilon>0$ such that $\varepsilon t<\tau_p$.
\end{enumerate}
\end{proposition}

The class of Hamiltonians in Proposition \ref{prop_optimal} contains the linear one, $H(p)=e\cdot p$. This Hamiltonian satisfies the coercivity condition in [A\ref{A_H}] only if $d=1$; indeed, if $d\geq2$, it vanishes on the hyperplane orthogonal to $e$. The class also contains
\[
	H_\Lambda(p)\coloneqq e\cdot p+\Big(\big(|p|^2-\Lambda^2\big)^+\Big)^3.
\]
The function $r\mapsto((r-\Lambda^2)^+)^3$ is of class $C^2$, convex and nondecreasing. Hence, $H_\Lambda\in C^2(\mathbb{R}^d)$ is convex. Moreover, $H_\Lambda(p)\geq(|p|^2-\Lambda^2)^3-|p|$ if $|p|\geq\Lambda$, and $H_\Lambda(p)\to\infty$ as $|p|\to\infty$. Therefore, $H_\Lambda$ satisfies the conditions on the Hamiltonian in Assumptions [A\ref{A_H}] and [A\ref{A_conv}], in every dimension. An example of a profile as in Proposition \ref{prop_optimal}-(ii) is the function $G$ introduced after Lemma \ref{lem_weak}; its corners are located at the points of $\frac12\mathbb{Z}$, where the quantity $a$ in \eqref{eq_corner} equals $-1$.

\begin{remark}[On the notion of optimality]\label{rem_optimal}
We make precise the scope of Proposition \ref{prop_optimal}. If the Hamiltonian does not depend on the space variable, Theorems \ref{thm_main1} and \ref{thm_main2} hold for Lipschitz-continuous and semiconcave initial data, with constants depending on the initial data only through their Lipschitz and semiconcavity constants; see Remarks \ref{rem_Hp} and \ref{rem_Hp2}. Proposition \ref{prop_optimal} shows that the exponents in both theorems are attained in this class. It also shows that the logarithmic correction in \eqref{eq_main2b}, at $p=p_s$, is unavoidable, and that its power cannot be improved. Moreover, the Hamiltonian in these examples can be taken as $H_\Lambda$, which satisfies the conditions on the Hamiltonian in Assumptions [A\ref{A_H}] and [A\ref{A_conv}].

The initial datum in Proposition \ref{prop_optimal}-(i) is smooth; hence, it falls within the scope of Assumption [A\ref{A_H}]. This is not the case for the profile in Proposition \ref{prop_optimal}-(ii). However, the conclusion can be transferred to smooth initial data, in a uniform sense. Indeed, let $G$ be as in Proposition \ref{prop_optimal}-(ii), set $\Lambda\coloneqq \operatorname{Lip}(G)$ and $G_\delta\coloneqq G\ast\zeta_\delta$, where $(\zeta_\delta)_{\delta>0}$ is a standard mollifying family. The functions $G_\delta$ are smooth, and their Lipschitz and semiconcavity constants are bounded by those of $G$. In particular, the Hamiltonian $H_\Lambda$ and the initial datum $x\mapsto G_\delta(x_1)$ satisfy Assumptions [A\ref{A_H}] and [A\ref{A_conv}]. Because of the comparison principle, the solutions associated with the initial data $G_\delta$ and $G$ differ by at most $\Lambda\delta$, in the sup-norm, for every $\varepsilon\geq0$. By taking $\delta$ much smaller than the lower bounds in Proposition \ref{prop_optimal}-(ii), we conclude that, under Assumptions [A\ref{A_sub}]-[A\ref{A_conv}], no uniform estimate with a better exponent holds, in the sense that no such estimate is available with a constant depending on the initial data only through their Lipschitz and semiconcavity constants.

This uniform statement must be distinguished from the optimality of the exponents for a fixed initial datum as in Assumption [A\ref{A_H}], at the expense of constants depending on higher-order norms. Proposition \ref{prop_optimal} does not address this question. In fact, for the Hamiltonians in that proposition and a fixed smooth initial datum, we have $\|u^\varepsilon(\cdot,t)-u^0(\cdot,t)\|_{L^\infty(\mathbb{T}^d)}\leq\varepsilon t\|\mathcal{L} u_0\|_{L^\infty(\mathbb{T}^d)}$, because of \eqref{eq_generator}. Hence, the error is at most of order $\varepsilon$ in $L^p(\mathbb{T}^d)$, for every $p\in[1,\infty]$, and the exponents smaller than one are not attained; if the initial datum is not constant, Proposition \ref{prop_optimal}-(i) provides the matching lower bound. For nonlinear Hamiltonians, the solutions to \eqref{eq_limit} may develop gradient discontinuities in finite time, even if the initial datum is smooth. The profiles in Proposition \ref{prop_optimal}-(ii) suggest a mechanism through which such discontinuities may slow down the convergence; however, we do not know whether the exponents in Theorems \ref{thm_main1} and \ref{thm_main2} are attained for a fixed smooth initial datum. We do not pursue this direction here.
\end{remark}

The remainder of this section is devoted to the proof of Proposition \ref{prop_optimal}. We start with the facts required in the analysis of its second part. They concern the semigroup generated by $\mathcal{L}$, acting on functions which depend on a single direction. In what follows, we fix $\nu\in\mathbb{S}^{d-1}$ and set $\mu\coloneqq \sigma\cdot\nu\in[-1,1]$.

\subsection{Reduction to one dimension}\label{subsec_opt_red}

Recall the functions $p_\tau$ and $q_\tau$ in Lemma \ref{lem_kernel}, and denote by $\nu^\perp$ the hyperplane orthogonal to $\nu$. For $\tau>0$ and $w\in\mathbb{R}$, set
\[
	\tilde p_\tau(w)\coloneqq \int_{\nu^\perp}p_\tau(w\nu+y)\,\mathrm{d}\mathcal{H}^{d-1}(y)\hspace{.3in}\mbox{and}\hspace{.3in}\tilde q_\tau(w)\coloneqq \int_{\nu^\perp}q_\tau(w\nu+y)\,\mathrm{d}\mathcal{H}^{d-1}(y);
\]
if $d=1$, we set $\tilde p_\tau(w)\coloneqq p_\tau(w\nu)$ and $\tilde q_\tau(w)\coloneqq q_\tau(w\nu)$. That is, $\tilde p_\tau$ and $\tilde q_\tau$ are the densities of the images of the measures $p_\tau(y)\,\mathrm{d} y$ and $q_\tau(y)\,\mathrm{d} y$ under the map $y\mapsto\nu\cdot y$. In particular, they are probability densities in $\mathbb{R}$. Because $p_\tau(y)=q_\tau(y+\tau\beta_{d,s}\sigma)$ and $q_\tau(y)=\tau^{-\frac{d}{2s}}q_1(\tau^{-\frac{1}{2s}}y)$, the invariance of $\nu^\perp$ under translations and dilations yields
\begin{equation}\label{eq_ptilde}
	\tilde p_\tau(w)=\tau^{-\frac{1}{2s}}\tilde q_1\left(\tau^{-\frac{1}{2s}}(w+h_\tau)\right),\hspace{.3in}\mbox{with}\hspace{.3in}h_\tau\coloneqq \tau\beta_{d,s}\mu.
\end{equation}
Moreover, if $G:\mathbb{R}\to\mathbb{R}$ is Lipschitz-continuous and $g(x)\coloneqq G(\nu\cdot x)$, Fubini's Theorem gives
\begin{equation}\label{eq_reduction}
	(p_\tau\ast g)(x)=(\tilde p_\tau\ast G)(\nu\cdot x),
\end{equation}
for every $x\in\mathbb{R}^d$. This identity holds in the whole space, for every direction $\nu$. We notice, however, that $g$ need not be $\mathbb{Z}^d$-periodic; it is so if $G$ is $1$-periodic and $\nu$ is a coordinate direction, as in Proposition \ref{prop_optimal}-(ii).

Similarly, the image of the measure $K(z)\,\mathrm{d} z$ under the map $z\mapsto\nu\cdot z$ has the density
\begin{equation}\label{eq_1dkernel}
	\tilde K(\zeta)\coloneqq \left(\mathcal{A}+\mu\,\mathcal{B}\operatorname{sgn}\zeta\right)|\zeta|^{-1-2s},
\end{equation}
where
\[
	\mathcal{A}\coloneqq \int_{\nu^\perp}\frac{\,\mathrm{d}\mathcal{H}^{d-1}(y)}{\left(1+|y|^2\right)^{\frac{d+2s}{2}}}\hspace{.3in}\mbox{and}\hspace{.3in}\mathcal{B}\coloneqq \int_{\nu^\perp}\frac{\,\mathrm{d}\mathcal{H}^{d-1}(y)}{\left(1+|y|^2\right)^{\frac{d+2s+1}{2}}};
\]
if $d=1$, we set $\mathcal{A}=\mathcal{B}=1$. Indeed, for $\zeta\neq0$ and $y\in\nu^\perp$, we have $|\zeta\nu+y|^2=\zeta^2+|y|^2$, and the change of variables $y=|\zeta|y'$ shows that the even part of the kernel contributes with $\mathcal{A}|\zeta|^{-1-2s}$. As for the odd part, write $\sigma\cdot(\zeta\nu+y)=\mu\zeta+\sigma\cdot y$; the term involving $\sigma\cdot y$ is odd in $y$, and does not contribute, whereas the remaining one contributes with $\mu\,\mathcal{B}\operatorname{sgn}(\zeta)|\zeta|^{-1-2s}$. Notice that $\mathcal{B}\leq\mathcal{A}$.

\subsection{One-dimensional stable laws}\label{subsec_opt_laws}

Next, we examine the density $\tilde q_1$. Its Fourier transform is $\eta\mapsto e^{\psi(\eta\nu)}$, with $\psi(\eta\nu)=-\lambda_{d,s}|\eta|^{2s}+i\kappa_{d,s}\,\mu\,|\eta|^{2s-1}\eta$. Hence, $\tilde q_1$ depends only on $d$, $s$ and $\mu$, and so do the constants in the next lemma; for ease of notation, we index them only by $\mu$.

\begin{lemma}[One-dimensional stable laws]\label{lem_stable1d}
There exists $C_\mu>0$, depending only on $d$, $s$ and $\mu$, such that
\begin{equation}\label{eq_tail}
	\tilde q_1(w)\leq\frac{C_\mu}{(1+|w|)^{1+2s}}\hspace{.3in}\mbox{and}\hspace{.3in}\int_{\mathbb{R}} w\,\tilde q_1(w)\,\mathrm{d} w=0,
\end{equation}
for every $w\in\mathbb{R}$. Moreover, the following hold.
\begin{enumerate}
	\item[(i)] For every $\tau>0$ and $\delta_0>0$, we have
	\begin{equation}\label{eq_aux_corner}
		\begin{split}
			\tau^{\frac1s}\int_{\{\tau^{\frac{1}{2s}}|w|<\delta_0\}}|w|^2\tilde q_1(w)\,\mathrm{d} w&\leq\frac{C_\mu\delta_0^{2-2s}}{1-s}\,\tau,\\
			\tau^{\frac{1}{2s}}\int_{\{\tau^{\frac{1}{2s}}|w|\geq\delta_0\}}|w|\tilde q_1(w)\,\mathrm{d} w&\leq\frac{2C_\mu\delta_0^{1-2s}}{2s-1}\,\tau.
		\end{split}
	\end{equation}
	\item[(ii)] Set $\varsigma\coloneqq 1$ if $\mu\geq0$, and $\varsigma\coloneqq -1$ otherwise. There exists $c_\mu>0$, depending only on $d$, $s$ and $\mu$, such that
	\begin{equation}\label{eq_tail_onesided}
		\int_{\{\varsigma w<-t\}}\tilde q_1(w)\,\mathrm{d} w\geq\frac{c_\mu}{(1+t)^{2s}},
	\end{equation}
	for every $t\geq0$.
\end{enumerate}
\end{lemma}
\begin{proof}
We split the proof into three steps.

\medskip

\noindent{\bf Step 1 - }We prove \eqref{eq_tail}. Because of \eqref{eq_kernel_decay}, with $k=0$, there exists $C>0$ such that $q_1(y)\leq C(1+|y|)^{-d-2s}$. If $d=1$, the first inequality in \eqref{eq_tail} follows. If $d\geq2$, we have $|w\nu+y|\geq(|w|+|y|)/\sqrt2$, for every $y\in\nu^\perp$; hence, the change of variables $y=(1+|w|)y'$ gives
\[
	\tilde q_1(w)\leq2^{\frac{d+2s}{2}}C\int_{\nu^\perp}\frac{\,\mathrm{d}\mathcal{H}^{d-1}(y)}{(1+|w|+|y|)^{d+2s}}\leq\frac{2^{\frac{d+2s}{2}}C}{(1+|w|)^{1+2s}}\int_{\nu^\perp}\frac{\,\mathrm{d}\mathcal{H}^{d-1}(y')}{(1+|y'|)^{d+2s}},
\]
and the last integral is finite. In particular, $q_1$ and $\tilde q_1$ have finite first moments. The Fourier transform of $q_1$ is $e^{\psi}$, where $\psi$ is the function in \eqref{eq_LK}. Because $\psi$ is homogeneous of degree $2s>1$, it is differentiable at the origin, with vanishing gradient; hence, $\int_{\mathbb{R}^d}y\,q_1(y)\,\mathrm{d} y=0$. Therefore, the integral of $w\,\tilde q_1(w)$ equals $\nu\cdot\int_{\mathbb{R}^d}y\,q_1(y)\,\mathrm{d} y=0$.

\medskip

\noindent{\bf Step 2 - }We prove (i). Set $R\coloneqq \delta_0\tau^{-\frac{1}{2s}}$. The first inequality in \eqref{eq_tail} yields
\[
	\tau^{\frac1s}\int_{\{|w|<R\}}|w|^2\tilde q_1(w)\,\mathrm{d} w\leq2C_\mu\tau^{\frac1s}\int_0^Rw^{1-2s}\,\mathrm{d} w=\frac{C_\mu}{1-s}\tau^{\frac1s}R^{2-2s},
\]
and $\tau^{\frac1s}R^{2-2s}=\delta_0^{2-2s}\tau$. Similarly,
\[
	\tau^{\frac{1}{2s}}\int_{\{|w|\geq R\}}|w|\tilde q_1(w)\,\mathrm{d} w\leq2C_\mu\tau^{\frac{1}{2s}}\int_R^\infty w^{-2s}\,\mathrm{d} w=\frac{2C_\mu}{2s-1}\tau^{\frac{1}{2s}}R^{1-2s},
\]
with $\tau^{\frac{1}{2s}}R^{1-2s}=\delta_0^{1-2s}\tau$.

\medskip

\noindent{\bf Step 3 - }Finally, we prove (ii). We suppose $\mu\geq0$; the remaining case follows by a reflection. Let $Z$ be a random variable with density $\tilde q_1$ and set $Y\coloneqq -Z$, so that the left-hand side of \eqref{eq_tail_onesided} equals $\mathbb{P}(Y>t)$. Because of \eqref{eq_LK}, the Fourier transform of $\tilde q_1$ is $e^{\tilde\psi}$, where
\begin{equation}\label{eq_LK1d}
	\tilde\psi(\eta)\coloneqq \psi(\eta\nu)=\int_{\mathbb{R}}\left(e^{i\eta\zeta}-1-i\eta\zeta\right)\tilde K(\zeta)\,\mathrm{d}\zeta.
\end{equation}
Denote by $\mathcal{G}$ the operator
\[
	\mathcal{G}f(x)\coloneqq \int_{\mathbb{R}}\Big(f(x+\zeta)-f(x)-\zeta f'(x)\Big)\tilde K(\zeta)\,\mathrm{d}\zeta.
\]
Because of \eqref{eq_LK1d}, $\mathcal{G}$ is the Fourier multiplier with symbol $\tilde\psi$. Hence, for every $f\in C^\infty_c(\mathbb{R})$, the convolution with the functions $\tilde q_r(w)=r^{-\frac{1}{2s}}\tilde q_1(r^{-\frac{1}{2s}}w)$, whose Fourier transforms are $e^{r\tilde\psi}$, satisfies $\tilde q_1\ast f-f=\int_0^1{\tilde q_r\ast\mathcal{G}f}\,\mathrm{d} r$. Evaluating this identity at the origin, we get
\begin{equation}\label{eq_dynkin}
	\mathbb{E}f(Y)=f(0)+\int_0^1\mathbb{E}\left[\mathcal{G}f\big(r^{\frac{1}{2s}}Y\big)\right]\,\mathrm{d} r.
\end{equation}
Let $f_1\in C^\infty_c(\mathbb{R})$ be such that $0\leq f_1\leq1$, with $f_1\equiv1$ in $[1,2]$ and $f_1\equiv0$ outside $[1/2,4]$. For $t>0$, set $f(x)\coloneqq f_1(x/t)$. The homogeneity of $\tilde K$ yields $\mathcal{G}f(x)=t^{-2s}\,\mathcal{G}f_1(x/t)$. If $x\leq\frac14$, both $f_1$ and $f_1'$ vanish at $x$; hence,
\[
	\mathcal{G}f_1(x)=\int_{\mathbb{R}} f_1(x+\zeta)\tilde K(\zeta)\,\mathrm{d}\zeta\geq0.
\]
Moreover, if $|x|\leq\frac14$, the preceding integral is bounded from below by the integral of $\tilde K$ over $[1-x,2-x]\subset[3/4,9/4]$. Since $\mu\geq0$, \eqref{eq_1dkernel} gives
\[
	\mathcal{G}f_1(x)\geq2c_+,\hspace{.3in}\mbox{with}\hspace{.3in}c_+\coloneqq \frac12\mathcal{A}\left(\frac49\right)^{1+2s}.
\]
Finally, $\mathcal{G}f_1$ is bounded. By combining these facts with \eqref{eq_dynkin}, and noticing that $f(0)=0$ and $f\leq\mathbf{1}_{(t/2,\infty)}$, we get
\[
	\mathbb{P}\Big(Y>\frac t2\Big)\geq\mathbb{E}f(Y)\geq t^{-2s}\int_0^1\left(2c_+\,\mathbb{P}\Big(r^{\frac{1}{2s}}|Y|\leq\frac t4\Big)-\left\|\mathcal{G}f_1\right\|_{L^\infty(\mathbb{R})}\mathbb{P}\Big(r^{\frac{1}{2s}}|Y|>\frac t4\Big)\right)\,\mathrm{d} r.
\]
For $r\in(0,1]$, the first inequality in \eqref{eq_tail} gives $\mathbb{P}(r^{\frac{1}{2s}}|Y|>t/4)\leq\mathbb{P}(|Y|>t/4)\leq Ct^{-2s}$. Therefore, there exists $t_0>0$ such that the integrand in the preceding expression is bounded from below by $c_+$, for every $t\geq t_0$. As a consequence, $\mathbb{P}(Y>t/2)\geq c_+t^{-2s}$, for $t\geq t_0$. Since $t\mapsto\mathbb{P}(Y>t)$ is nonincreasing and positive in $[0,t_0]$, we obtain \eqref{eq_tail_onesided}.
\end{proof}

\subsection{Profiles with a corner}\label{subsec_opt_corner}

We denote by
\[
	m_\mu\coloneqq \int_{\mathbb{R}}|w|\tilde q_1(w)\,\mathrm{d} w>0
\]
the first absolute moment of $\tilde q_1$. Because $\tilde q_1$ has zero mean, the integrals of the positive and negative parts of $w$ against $\tilde q_1$ are both equal to $\frac12m_\mu$. We start with a lower bound at the corner.

\begin{lemma}[Lower bound at the corner]\label{lem_corner}
Let $G:\mathbb{R}\to\mathbb{R}$ be Lipschitz-continuous. Suppose there exist $y_0\in\mathbb{R}$ and $\delta_0\in(0,1]$ such that $G\in C^2(I_0\setminus\{y_0\})$, with $G''\in L^\infty(I_0\setminus\{y_0\})$, where $I_0\coloneqq (y_0-\delta_0,y_0+\delta_0)$, and
\begin{equation}\label{eq_corner}
	a\coloneqq \frac12\left(G'(y_0^+)-G'(y_0^-)\right)\neq0.
\end{equation}
Set $V_\tau\coloneqq \tilde p_\tau\ast G$. There exists $\tau_0\in(0,1]$ such that
\[
	|V_\tau(y_0)-G(y_0)|\geq\frac12|a|\,m_\mu\,\tau^{\frac{1}{2s}},
\]
for every $\tau\in(0,\tau_0)$.
\end{lemma}

\begin{proof}
Because of \eqref{eq_ptilde}, a change of variables in the convolution yields
\begin{equation}\label{eq_cornerrep}
	V_\tau(y)-G(y)=\int_{\mathbb{R}}\Big(G\big(y-\tau^{\frac{1}{2s}}w+h_\tau\big)-G(y)\Big)\tilde q_1(w)\,\mathrm{d} w,
\end{equation}
for every $y\in\mathbb{R}$. Because $G\in C^2(I_0\setminus\{y_0\})$, with bounded second derivatives, a one-sided Taylor expansion at $y_0$ gives
\[
	G(y_0+x)-G(y_0)=G'(y_0^+)x^+-G'(y_0^-)x^-+R(x),
\]
where $x^\pm$ stand for the positive and negative parts of $x$, and $|R(x)|\leq\frac12\|G''\|_{L^\infty(I_0\setminus\{y_0\})}|x|^2$ if $|x|<\delta_0$, whereas $|R(x)|\leq2\operatorname{Lip}(G)|x|$ for every $x\in\mathbb{R}$. Taking $x\coloneqq -\tau^{\frac{1}{2s}}w$ in the preceding expansion and integrating against $\tilde q_1$, we get
\[
	\int_{\mathbb{R}}\Big(G\big(y_0-\tau^{\frac{1}{2s}}w\big)-G(y_0)\Big)\tilde q_1(w)\,\mathrm{d} w=a\,m_\mu\,\tau^{\frac{1}{2s}}+E_\tau,
\]
where, because of \eqref{eq_aux_corner}, $|E_\tau|\leq C_G\tau$, for some constant $C_G>0$. In addition, the Lipschitz continuity of $G$ ensures that the contribution of the translation $h_\tau$ in \eqref{eq_cornerrep} is bounded by $\operatorname{Lip}(G)\beta_{d,s}|\mu|\tau$. As a consequence,
\[
	|V_\tau(y_0)-G(y_0)|\geq|a|\,m_\mu\,\tau^{\frac{1}{2s}}-\big(C_G+\operatorname{Lip}(G)\beta_{d,s}|\mu|\big)\tau.
\]
Since $\frac1{2s}<1$, there exists $\tau_0\in(0,1]$ such that the right-hand side of the preceding inequality is bounded from below by $\frac12|a|m_\mu\tau^{\frac1{2s}}$, for every $\tau\in(0,\tau_0)$.
\end{proof}

We continue with the analysis in Lebesgue spaces. In this topology, the relevant quantity is no longer the value of the error at the corner, but its decay away from it. Recall that $p_s=\frac{1}{2s-1}$.

\begin{lemma}[Lower bounds in $L^p$]\label{lem_kink}
Let $G$, $y_0$, $\delta_0$, $a$ and $V_\tau$ be as in Lemma \ref{lem_corner}, and set $J_0\coloneqq (y_0-\delta_0/2,y_0+\delta_0/2)$. For every $p\in[p_s,\infty)$, there exist constants $c>0$ and $\tau_0\in(0,1]$ such that
\[
	\left\|V_\tau-G\right\|_{L^p(J_0)}\geq
	\begin{cases}
		c\,\tau^{\frac{p+1}{2sp}}&\hspace{.2in}\mbox{if}\hspace{.1in}p>p_s\\
		c\,\tau|\ln\tau|^{\frac{1}{p_s}}&\hspace{.2in}\mbox{if}\hspace{.1in}p=p_s,
	\end{cases}
\]
for every $\tau\in(0,\tau_0)$.
\end{lemma}

\begin{proof}
We split the proof into three steps.

\medskip

\noindent{\bf Step 1 - }We start by removing the corner. Set $G_0(y)\coloneqq a|y-y_0|$ and $G_1\coloneqq G-G_0$. Because of \eqref{eq_corner}, the one-sided derivatives of $G_1$ at $y_0$ coincide. Hence, $G_1\in C^1(I_0)$ and $G_1'$ is Lipschitz-continuous in $I_0$, with constant $\|G''\|_{L^\infty(I_0\setminus\{y_0\})}$; in addition, $\operatorname{Lip}(G_1)\leq2\operatorname{Lip}(G)$. As a consequence, for every $y\in J_0$, we have
\[
	G_1(y+x)-G_1(y)=G_1'(y)x+R_y(x),
\]
with $|R_y(x)|\leq\frac12\|G''\|_{L^\infty(I_0\setminus\{y_0\})}|x|^2$ if $|x|<\delta_0/2$, and $|R_y(x)|\leq4\operatorname{Lip}(G)|x|$ for every $x\in\mathbb{R}$. The identity in \eqref{eq_cornerrep} holds with $G$ replaced with $G_1$. Because $\tilde q_1$ has zero mean, the linear term in the preceding expansion does not contribute to the integral. Hence, Lemma \ref{lem_stable1d}-(i), with $\delta_0$ replaced with $\delta_0/2$, and the Lipschitz continuity of $G_1$, used to control the translation $h_\tau$, imply that there exists $C_G>0$ such that
\begin{equation}\label{eq_kink1}
	\left|\tilde p_\tau\ast G_1(y)-G_1(y)\right|\leq C_G\tau,
\end{equation}
for every $y\in J_0$ and $\tau\in(0,1]$.

\medskip

\noindent{\bf Step 2 - }Now we compute the contribution of the corner. Let $Z$ be a random variable with density $\tilde q_1$, and set
\[
	\Phi(r)\coloneqq \mathbb{E}|r-Z|-|r|,
\]
for $r\in\mathbb{R}$. Because the translation $h_\tau$ produces an error bounded by $|a||h_\tau|$, we have
\begin{equation}\label{eq_kink2}
	\left|\tilde p_\tau\ast G_0(y)-G_0(y)-a\,\tau^{\frac{1}{2s}}\Phi\left(\tau^{-\frac{1}{2s}}(y-y_0)\right)\right|\leq|a|\beta_{d,s}\tau,
\end{equation}
for every $y\in\mathbb{R}$. If $r>0$, the quantity $|r-Z|-|r|$ equals $-Z$ in the event $\{Z\leq r\}$, and $Z-2r$ otherwise; if $r<0$, it equals $Z$ in the event $\{Z\geq r\}$, and $2r-Z$ otherwise. Since $Z$ has zero mean, we get
\[
	\Phi(r)=
	\begin{cases}
		\displaystyle2\int_r^\infty\mathbb{P}(Z>t)\,\mathrm{d} t&\hspace{.2in}\mbox{if}\hspace{.1in}r>0\\[.15in]
		\displaystyle2\int_{|r|}^\infty\mathbb{P}(Z<-t)\,\mathrm{d} t&\hspace{.2in}\mbox{if}\hspace{.1in}r<0.
	\end{cases}
\]
In particular, $\Phi\geq0$ and $\Phi(0)=m_\mu$. Moreover, let $\varsigma$ be as in Lemma \ref{lem_stable1d}-(ii). It follows from \eqref{eq_tail_onesided} that there exists $c_1>0$ such that
\begin{equation}\label{eq_kink3}
	\Phi(r)\geq c_1(1+|r|)^{1-2s},
\end{equation}
for every $r\in\mathbb{R}$ such that $\varsigma r\leq0$.

\medskip

\noindent{\bf Step 3 - }Set $R_\tau\coloneqq \frac{\delta_0}{2}\tau^{-\frac{1}{2s}}$ and denote by $J_0^\varsigma$ the set of points $y\in J_0$ such that $\varsigma(y-y_0)\leq0$. A change of variables gives
\[
	\left\|\tau^{\frac{1}{2s}}\Phi\left(\tau^{-\frac{1}{2s}}(\cdot-y_0)\right)\right\|_{L^p(J_0^\varsigma)}^p=\tau^{\frac{p+1}{2s}}\int_{\{0\leq-\varsigma r<R_\tau\}}\Phi(r)^p\,\mathrm{d} r.
\]
If $p>p_s$, we bound the preceding integral from below by its value with $R_\tau$ replaced with $1$, provided $\tau\leq(\delta_0/2)^{2s}$. If $p=p_s$, we have $p(2s-1)=1$, and \eqref{eq_kink3} implies that the integral is bounded from below by a positive multiple of $\ln(1+R_\tau)$; hence, by a positive multiple of $|\ln\tau|$, for $\tau$ sufficiently small. In both cases, there exists $c_0>0$ such that the left-hand side of the preceding identity is bounded from below by $(2c_0\,\omega_p(\tau)/|a|)^p$, where
\[
	\omega_p(\tau)\coloneqq 
	\begin{cases}
		\tau^{\frac{p+1}{2sp}}&\hspace{.2in}\mbox{if}\hspace{.1in}p>p_s\\
		\tau|\ln\tau|^{\frac{1}{p_s}}&\hspace{.2in}\mbox{if}\hspace{.1in}p=p_s.
	\end{cases}
\]
Finally, because $V_\tau-G=(\tilde p_\tau\ast G_0-G_0)+(\tilde p_\tau\ast G_1-G_1)$, the inequalities in \eqref{eq_kink1} and \eqref{eq_kink2} lead to
\[
	\left\|V_\tau-G\right\|_{L^p(J_0)}\geq\left\|V_\tau-G\right\|_{L^p(J_0^\varsigma)}\geq2c_0\,\omega_p(\tau)-\big(C_G+|a|\beta_{d,s}\big)\delta_0^{\frac1p}\tau.
\]
Since $\frac{p+1}{2sp}<1$ if and only if $p>p_s$, we have $\tau\ll\omega_p(\tau)$ as $\tau\to0$, and the result follows.
\end{proof}

The proof of Lemma \ref{lem_kink} identifies the profile of the error near a corner. On the side determined by $\varsigma r\leq0$, the function $\Phi$ decays algebraically, with order $|r|^{1-2s}$. In the spectrally one-sided case, this is the side opposite to the support of the reduced kernel $\tilde K$, since $\tilde q_1$ is the density of the reflection of the corresponding stable variable. Hence, the error in $L^p$ reflects the interplay between a layer of width $\tau^{1/(2s)}$ around the corner and the algebraic decay away from it. The exponent $p_s$ is the threshold above which the contribution of the inner layer determines the convergence rate, whereas the logarithmic correction at $p=p_s$ stems from the algebraic tail. Next, we establish the lower bounds in Proposition \ref{prop_optimal}.

\begin{proof}[Proof of Proposition \ref{prop_optimal}]
Because $H$ does not depend on the space variable, the solutions are defined for every $\varepsilon>0$; see Corollary \ref{cor_global}. We start by reducing the problem to the linear Hamiltonian. Suppose first $u_0\in C^2(\mathbb{T}^d)$. Because of Remark \ref{rem_Hp}, we have $\|Du^\varepsilon\|_{L^\infty}\leq\Lambda$. Hence, $H(Du^\varepsilon)=e\cdot Du^\varepsilon$, and $u^\varepsilon$ solves \eqref{eq_main} with the Hamiltonian $p\mapsto e\cdot p$. Let $(\mathcal{S}_\tau)_{\tau\geq0}$ be the semigroup in Section \ref{sec_semigroup}. Lemma \ref{lem_linear}, with $f=0$, the fact that $\mathcal{S}_\tau$ commutes with translations, and the uniqueness of the solutions imply that
\[
	u^\varepsilon(x,t)=\big(\mathcal{S}_{\varepsilon t}u_0\big)(x-te).
\]
Similarly, the function $(x,t)\mapsto u_0(x-te)$ is continuously differentiable, and its gradient is bounded by $\Lambda$. Hence, it is a classical solution to \eqref{eq_limit}, and $u^0(x,t)=u_0(x-te)$. Because $\mathcal{S}_\tau$ is a contraction in $C(\mathbb{T}^d)$, and the mollification does not increase the Lipschitz constant, the same representations hold for $u_0\in W^{1,\infty}(\mathbb{T}^d)$, in which case $u^\varepsilon$ and $u^0$ are the limits of the solutions with mollified initial data; see Remark \ref{rem_Hp}.

We start with (i). For $k\in\mathbb{Z}^d$, the Fourier coefficients of $\mathcal{S}_{\varepsilon t}u_0-u_0-\varepsilon t\,\mathcal{L} u_0$ are $(e^{w_k}-1-w_k)\hat u_0(k)$, where $w_k\coloneqq \varepsilon t\,\hat{\mathcal{L}}(2\pi k)$ and $\hat{\mathcal{L}}$ is the symbol in Lemma \ref{lem_symbol}. Because the real part of $w_k$ is nonpositive, we have $|e^{w_k}-1-w_k|\leq\frac12|w_k|^2$. Since $|\hat{\mathcal{L}}(\xi)|\leq C(|\xi|^{2s}+|\xi|)$ and the Fourier coefficients of $u_0$ decay faster than any power of $|k|$, we get
\[
	\left\|u^\varepsilon(\cdot,t)-u^0(\cdot,t)-\varepsilon t\,(\mathcal{L} u_0)(\cdot-te)\right\|_{L^\infty(\mathbb{T}^d)}\leq\frac{\varepsilon^2t^2}{2}\sum_{k\in\mathbb{Z}^d}\big|\hat{\mathcal{L}}(2\pi k)\big|^2|\hat u_0(k)|=:C\varepsilon^2t^2.
\]
The real part of $\hat{\mathcal{L}}(\xi)$ equals $-\lambda_{d,s}|\xi|^{2s}$, which vanishes only at the origin. Since $u_0$ is not constant, some Fourier coefficient of $\mathcal{L} u_0$ does not vanish, and $\|\mathcal{L} u_0\|_{L^1(\mathbb{T}^d)}>0$. Hence,
\[
	\left\|u^\varepsilon(\cdot,t)-u^0(\cdot,t)\right\|_{L^1(\mathbb{T}^d)}\geq\varepsilon t\left\|\mathcal{L} u_0\right\|_{L^1(\mathbb{T}^d)}-C\varepsilon^2t^2,
\]
and it suffices to take $\varepsilon_0\coloneqq \|\mathcal{L} u_0\|_{L^1(\mathbb{T}^d)}/(2CT)$.

Concerning (ii), let $\nu\coloneqq (1,0,\ldots,0)$ and $\mu\coloneqq \sigma\cdot\nu$. The initial datum is $u_0(x)=G(\nu\cdot x)$. Because of \eqref{eq_reduction}, we have
\[
	u^\varepsilon(x,t)-u^0(x,t)=(V_\tau-G)\big(x_1-(e\cdot\nu)t\big),\hspace{.3in}\mbox{with}\hspace{.3in}V_\tau\coloneqq \tilde p_\tau\ast G,\hspace{.2in}\tau\coloneqq \varepsilon t,
\]
where $\tilde p_\tau$ is the kernel in Subsection \ref{subsec_opt_red}, associated with $\nu$. The lower bound in the sup-norm follows from Lemma \ref{lem_corner}, with $c\coloneqq \frac12|a|m_\mu$. The function $V_\tau-G$ is $1$-periodic; hence, the norm of the error in $L^p(\mathbb{T}^d)$ coincides with the norm of $V_\tau-G$ in $L^p(0,1)$, which is bounded from below by its norm in $L^p(J_0)$, since the interval $J_0$ in Lemma \ref{lem_kink} has length at most one. The lower bounds in $L^p$ follow from that lemma.
\end{proof}

In Proposition \ref{prop_optimal}-(ii), the exponents do not depend on the anisotropy, which enters only through the constants; the latter depend on $\mu=\sigma\cdot\nu$. Indeed, $\mu$ determines the skewness of the one-dimensional stable law in Subsection \ref{subsec_opt_laws}, and therefore its first absolute moment $m_\mu$, as well as a translation of order $\varepsilon t$, induced by the local drift in the symbol of $\mathcal{L}$.

\appendix
\section{The regularised problem and its adjoint}\label{sec_appendix}

In this appendix we establish the well-posedness and the regularity of the solutions to \eqref{eq_main}, as well as the properties of the adjoint problem \eqref{eq_adjoint} used in the paper. In the case $\sigma=0$, results of this type are the subject of \cite{Imbert,DI}. Our arguments follow the same strategy, based on Duhamel's formula and on the smoothing properties of the semigroup generated by $\mathcal{L}$, detailed in Section \ref{sec_semigroup}; the only ingredient depending on the structure of the kernel is the estimate in Lemma \ref{lem_kernel}. We adopt the notation and the conventions of that section. In particular, Assumption [A\ref{A_sub}] is in force, and the constants depend on $d$, $s$ and $\sigma$.

\subsection{Linear problems}\label{subsec_applinear}

We start with two auxiliary results. The first one is a variant of Gronwall's inequality.

\begin{lemma}\label{lem_gronwall}
Let $\varkappa\in[0,1)$ and $A,B\geq0$. Suppose $\varphi:[0,T]\to[0,\infty)$ is bounded, measurable, and satisfies
\[
	\varphi(t)\leq A+B\int_0^t(t-r)^{-\varkappa}\varphi(r)\,\mathrm{d} r,
\]
for every $t\in[0,T]$. Then there exists $C>0$, depending only on $B$, $\varkappa$ and $T$, and nondecreasing with respect to $T$, such that $\varphi\leq CA$ in $[0,T]$.
\end{lemma}

\begin{proof}
For $\omega>0$, set $\|\varphi\|_\omega\coloneqq \sup_{t\in[0,T]}e^{-\omega t}\varphi(t)$. Multiplying the inequality by $e^{-\omega t}$, we get
\[
	\left\|\varphi\right\|_\omega\leq A+B\left\|\varphi\right\|_\omega\int_0^\infty e^{-\omega r}r^{-\varkappa}\,\mathrm{d} r=A+B\,\Gamma(1-\varkappa)\,\omega^{\varkappa-1}\left\|\varphi\right\|_\omega.
\]
It suffices to choose $\omega$, depending only on $B$ and $\varkappa$, such that $B\,\Gamma(1-\varkappa)\,\omega^{\varkappa-1}\leq\frac12$; then $\varphi(t)\leq2Ae^{\omega T}$.
\end{proof}

\begin{lemma}[The inhomogeneous problem]\label{lem_linear}
Let $\varepsilon>0$ and $g\in C(\mathbb{T}^d)$, and let $f\in C([0,T];C^1(\mathbb{T}^d))$. Define
\[
	u(\cdot,t)\coloneqq \mathcal{S}_{\varepsilon t}g+\int_0^t\mathcal{S}_{\varepsilon(t-r)}f(\cdot,r)\,\mathrm{d} r.
\]
Then $u\in C(\mathbb{T}^d\times[0,T])$ and $u\in C((0,T];C^2(\mathbb{T}^d))$. In addition, $\partial_tu$ exists and is continuous in $\mathbb{T}^d\times(0,T]$, and
\[
	\partial_tu=\varepsilon\mathcal{L} u+f\hspace{.3in}\mbox{in}\hspace{.1in}\mathbb{T}^d\times(0,T].
\]
The same statement holds with $\mathcal{S}$ and $\mathcal{L}$ replaced with $\mathcal{S}^*$ and $\mathcal{L}^*$.
\end{lemma}

\begin{proof}
The continuity of $u$ follows from the properties of the semigroup. Because of Lemma \ref{lem_smoothing}, with $k=1$ and $a=0$, we have
\[
	\left\|D^2\mathcal{S}_{\varepsilon(t-r)}f(\cdot,r)\right\|_{L^\infty(\mathbb{T}^d)}=\left\|D\mathcal{S}_{\varepsilon(t-r)}Df(\cdot,r)\right\|_{L^\infty(\mathbb{T}^d)}\leq C\big(\varepsilon(t-r)\big)^{-\frac{1}{2s}}\left\|Df(\cdot,r)\right\|_{L^\infty(\mathbb{T}^d)},
\]
which is integrable, since $2s>1$. This fact, together with the smoothness of $\mathcal{S}_{\varepsilon t}g$ for $t>0$, implies $u\in C((0,T];C^2(\mathbb{T}^d))$. Concerning the time derivative, fix $t\in(0,T)$ and $h>0$. The semigroup property gives
\[
	\frac{u(\cdot,t+h)-u(\cdot,t)}{h}=\frac{\mathcal{S}_{\varepsilon h}u(\cdot,t)-u(\cdot,t)}{h}+\frac1h\int_t^{t+h}\mathcal{S}_{\varepsilon(t+h-r)}f(\cdot,r)\,\mathrm{d} r.
\]
Because $u(\cdot,t)\in C^2(\mathbb{T}^d)$, it follows from \eqref{eq_generator} that the first term on the right-hand side converges uniformly to $\varepsilon\mathcal{L} u(\cdot,t)$, as $h\to0$. The second one converges uniformly to $f(\cdot,t)$. Hence, the right derivative of $u$ with respect to $t$ exists in $\mathbb{T}^d\times(0,T)$ and equals $\varepsilon\mathcal{L} u+f$, which is continuous in $\mathbb{T}^d\times(0,T]$. Now, fix $x\in\mathbb{T}^d$ and $t_0\in(0,T)$. The function
\[
	t\mapsto u(x,t)-\int_{t_0}^t\big(\varepsilon\mathcal{L} u+f\big)(x,r)\,\mathrm{d} r
\]
is continuous in $[t_0,T]$, and its right derivative vanishes in $[t_0,T)$; hence, it is constant. As a consequence, $u(x,\cdot)$ is continuously differentiable in $[t_0,T]$, with $\partial_tu=\varepsilon\mathcal{L} u+f$, where the derivative at $t=T$ is understood as a left derivative. Since $t_0$ is arbitrary, the proof is complete.
\end{proof}

\subsection{The regularised problem}\label{subsec_appreg}

Let $\varepsilon>0$, $H\in C^2(\mathbb{R}^d\times\mathbb{T}^d)$ and $u_0\in C^2(\mathbb{T}^d)$. We say that $u\in C([0,\tau];C^2(\mathbb{T}^d))$ is a mild solution to \eqref{eq_main} in $[0,\tau]$ if
\begin{equation}\label{eq_mild}
	u(\cdot,t)=\mathcal{S}_{\varepsilon t}u_0-\int_0^t\mathcal{S}_{\varepsilon(t-r)}F[u](\cdot,r)\,\mathrm{d} r,\hspace{.3in}\mbox{with}\hspace{.3in}F[u](x,r)\coloneqq H(Du(x,r),x),
\end{equation}
for every $t\in[0,\tau]$.

\begin{proposition}[Well-posedness and regularity]\label{prop_wp}
Let $\varepsilon>0$, $H\in C^2(\mathbb{R}^d\times\mathbb{T}^d)$ and $u_0\in C^2(\mathbb{T}^d)$.
\begin{enumerate}
	\item[(i)] There exists $\tau_0>0$, depending only on $\varepsilon$, $H$ and $\|u_0\|_{C^2(\mathbb{T}^d)}$, such that \eqref{eq_main} has a unique mild solution in $[0,\tau_0]$.
	\item[(ii)] Let $u$ be a mild solution in $[0,\tau]$. Then $u\in C((0,\tau];C^3(\mathbb{T}^d))$, the derivatives $\partial_tu$ and $\partial_tDu$ exist and are continuous in $\mathbb{T}^d\times(0,\tau]$, and $u$ satisfies \eqref{eq_main} pointwise. In particular, the equations obtained by differentiating \eqref{eq_main} with respect to the space variable hold pointwise in $\mathbb{T}^d\times(0,\tau]$.
	\item[(iii)] Let $[0,\tau^*)$ be the maximal interval of existence of the mild solution. If $\tau^*<\infty$, the function $t\mapsto\|Du(\cdot,t)\|_{L^\infty(\mathbb{T}^d)}$ is unbounded in $[0,\tau^*)$.
	\item[(iv)] Let $u,v\in C(\mathbb{T}^d\times[0,\tau])$ be such that their derivatives with respect to $t$, and up to the second order with respect to $x$, are continuous in $\mathbb{T}^d\times(0,\tau]$. If $u$ is a subsolution to \eqref{eq_main}, $v$ is a supersolution, and $u(\cdot,0)\leq v(\cdot,0)$, then $u\leq v$ in $\mathbb{T}^d\times[0,\tau]$.
\end{enumerate}
\end{proposition}

\begin{proof}
We split the proof into four steps.

\medskip

\noindent{\bf Step 1 - }We start with the existence of mild solutions. Fix $R>\|u_0\|_{C^2(\mathbb{T}^d)}$ and denote by $C_R$ a constant bounding $H$ and its derivatives up to the second order in $\{|p|\leq2R\}\times\mathbb{T}^d$. Let $X$ be the set of functions $u\in C([0,\tau_0];C^2(\mathbb{T}^d))$ with norm at most $2R$, and denote by $\Phi(u)$ the right-hand side of \eqref{eq_mild}. For $u\in X$, we have
\[
	DF[u]=D_pH(Du,x)D^2u+D_xH(Du,x);
\]
hence, $F[u]\in C([0,\tau_0];C^1(\mathbb{T}^d))$, with norm bounded by $C_R(1+2R)$. Moreover, for $u,v\in X$, the norm of $F[u]-F[v]$ in that space is bounded by $C_R(1+2R)\|u-v\|_{C([0,\tau_0];C^2)}$, since $H\in C^2$. Because of Lemma \ref{lem_smoothing}, with $k=1$ and $a=0$, applied to $DF$, we obtain
\[
	\left\|\Phi(u)(\cdot,t)\right\|_{C^2(\mathbb{T}^d)}\leq\left\|u_0\right\|_{C^2(\mathbb{T}^d)}+C\,C_R(1+2R)\left(t+\varepsilon^{-\frac{1}{2s}}t^{1-\frac{1}{2s}}\right),
\]
together with a similar inequality for $\Phi(u)-\Phi(v)$. Therefore, if $\tau_0$ is sufficiently small, $\Phi$ is a contraction in $X$. This fact yields the existence of a mild solution in $[0,\tau_0]$; its uniqueness follows from the same computation and Lemma \ref{lem_gronwall}.

\medskip

\noindent{\bf Step 2 - }Now we examine the regularity of mild solutions. Let $u$ be a mild solution in $[0,\tau]$. Since $F[u]\in C([0,\tau];C^1(\mathbb{T}^d))$, Lemma \ref{lem_linear} ensures that $\partial_tu$ exists and is continuous in $\mathbb{T}^d\times(0,\tau]$, and that \eqref{eq_main} holds pointwise. To improve the regularity in the space variable, fix $\delta\in(0,\tau)$; we prove that $D^3u$ is bounded in a H\"older space, uniformly in $[\delta,\tau]$. Set
\[
	a_j\coloneqq \frac{j(2s-1)}{2}\hspace{.3in}\mbox{and}\hspace{.3in}\delta_j\coloneqq \delta\left(1-2^{-j-1}\right),
\]
for $j\in\mathbb{N}\cup\{0\}$, and let $J$ be the largest integer such that $a_J<1$. The number $a_1=\frac{2s-1}{2}\in\left(0,\frac12\right)$ is the gain of regularity at each step of the argument; indeed, $a_{j+1}=a_j+a_1$. Notice that $(\delta_j)_j$ is increasing, with $\delta_0=\delta/2$ and $\delta_j<\delta$, and that
\begin{equation}\label{eq_expJ}
	1-a_1\leq a_J<1.
\end{equation}
We claim that, for every $j\in\{0,\ldots,J\}$,
\begin{equation}\label{eq_claimj}
	\sup_{t\in[\delta_j,\tau]}\left\|DF[u](\cdot,t)\right\|_{C^{a_j}(\mathbb{T}^d)}<\infty.
\end{equation}
For $j=0$, this is a consequence of $u\in C([0,\tau];C^2(\mathbb{T}^d))$. Suppose \eqref{eq_claimj} holds for some $j<J$. For $t\in[\delta_{j+1},\tau]$, the mild formulation, with initial time $\delta_j$, yields
\begin{equation}\label{eq_mild2}
	D^2u(\cdot,t)=D\mathcal{S}_{\varepsilon(t-\delta_j)}Du(\cdot,\delta_j)-\int_{\delta_j}^tD\mathcal{S}_{\varepsilon(t-r)}DF[u](\cdot,r)\,\mathrm{d} r.
\end{equation}
We estimate the two terms on the right-hand side of \eqref{eq_mild2} in $C^{a_{j+1}}(\mathbb{T}^d)$. Because $Du(\cdot,\delta_j)\in W^{1,\infty}(\mathbb{T}^d)$ and $t-\delta_j\geq\delta_{j+1}-\delta_j>0$, Lemma \ref{lem_smoothing}, with $k=1$ and $a=1$, implies that the first term is bounded in $C^{a_{j+1}}(\mathbb{T}^d)$, uniformly in $[\delta_{j+1},\tau]$. For the second one, Lemma \ref{lem_smoothing}, with $k=1$, $a=a_j$ and $\gamma=a_{j+1}$, gives
\[
	\left\|D\mathcal{S}_{\varepsilon(t-r)}DF[u](\cdot,r)\right\|_{C^{a_{j+1}}(\mathbb{T}^d)}\leq C\big(\varepsilon(t-r)\big)^{-\frac{1+a_1}{2s}}\left\|DF[u](\cdot,r)\right\|_{C^{a_j}(\mathbb{T}^d)},
\]
since $1-a_j+a_{j+1}=1+a_1$. The exponent $\frac{1+a_1}{2s}=\frac{2s+1}{4s}$ is smaller than one, because $s>\frac12$; hence, the singularity is integrable. We conclude that $D^2u$ is bounded in $C^{a_{j+1}}(\mathbb{T}^d)$, uniformly in $[\delta_{j+1},\tau]$. Now, recall that
\[
	DF[u]=D_pH(Du,x)D^2u+D_xH(Du,x).
\]
Because $H\in C^2$ and $D^2u$ is bounded, the functions $D_pH(Du,x)$ and $D_xH(Du,x)$ are Lipschitz-continuous with respect to $x$, uniformly in $[0,\tau]$. Since $a_{j+1}<1$, it follows that $DF[u]$ is bounded in $C^{a_{j+1}}(\mathbb{T}^d)$, uniformly in $[\delta_{j+1},\tau]$. This is \eqref{eq_claimj} with $j$ replaced with $j+1$, and the claim follows by induction.

Next, we differentiate \eqref{eq_mild2}, with $j=J$, to get
\[
	D^3u(\cdot,t)=D^2\mathcal{S}_{\varepsilon(t-\delta_J)}Du(\cdot,\delta_J)-\int_{\delta_J}^tD^2\mathcal{S}_{\varepsilon(t-r)}DF[u](\cdot,r)\,\mathrm{d} r,
\]
for $t\in[\delta_{J+1},\tau]$. As before, the first term on the right-hand side is bounded in $C^{a_1/2}(\mathbb{T}^d)$, uniformly in $[\delta_{J+1},\tau]$. Lemma \ref{lem_smoothing}, with $k=2$, $a=a_J$ and $\gamma=a_1/2$, bounds the norm in $C^{a_1/2}(\mathbb{T}^d)$ of the integrand by a multiple of $(\varepsilon(t-r))^{-\frac{2-a_J+a_1/2}{2s}}$. Because of \eqref{eq_expJ}, we have
\[
	2-a_J+\frac{a_1}2\leq1+\frac{3a_1}{2}<1+2a_1=2s,
\]
and the singularity is integrable. Hence, $D^3u$ is bounded in $C^{a_1/2}(\mathbb{T}^d)$, uniformly in $[\delta_{J+1},\tau]$ and, in particular, in $[\delta,\tau]$. Since $u$ is continuous in $[0,\tau]$ with values in $C^2(\mathbb{T}^d)$, and bounded in $[\delta,\tau]$ with values in $C^{3+a_1/2}(\mathbb{T}^d)$, an interpolation argument gives $u\in C([\delta,\tau];C^3(\mathbb{T}^d))$. Because $\delta\in(0,\tau)$ is arbitrary, we conclude that $u\in C((0,\tau];C^3(\mathbb{T}^d))$. In particular, $Du$, $D^2u$ and $D^3u$ are continuous in $\mathbb{T}^d\times(0,\tau]$.

It remains to consider $\partial_tDu$. For $k\in\{1,\ldots,d\}$ and $t_0\in(0,\tau)$, the function $u_{x_k}$ satisfies
\[
	u_{x_k}(\cdot,t)=\mathcal{S}_{\varepsilon(t-t_0)}u_{x_k}(\cdot,t_0)-\int_{t_0}^t\mathcal{S}_{\varepsilon(t-r)}\partial_{x_k}F[u](\cdot,r)\,\mathrm{d} r,
\]
for $t\in[t_0,\tau]$. Since $H\in C^2$ and $u\in C((0,\tau];C^3(\mathbb{T}^d))$, we have $\partial_{x_k}F[u]\in C([t_0,\tau];C^1(\mathbb{T}^d))$. A further application of Lemma \ref{lem_linear}, in the interval $[t_0,\tau]$, implies that $\partial_tu_{x_k}$ exists, is continuous in $\mathbb{T}^d\times(t_0,\tau]$, and
\[
	\partial_tu_{x_k}+D_pH(Du,x)\cdot Du_{x_k}+H_{x_k}(Du,x)=\varepsilon\mathcal{L} u_{x_k}\hspace{.3in}\mbox{in}\hspace{.1in}\mathbb{T}^d\times(t_0,\tau].
\]
Since $t_0$ is arbitrary, these facts hold in $\mathbb{T}^d\times(0,\tau]$. As a consequence, the function $\psi\coloneqq \frac12|Du|^2$ is such that $\partial_t\psi=Du\cdot\partial_tDu$, $D\psi$ and $D^2\psi$ are continuous in $\mathbb{T}^d\times(0,\tau]$; in particular, $\mathcal{L}\psi$ is well defined and continuous, and the computations leading to \eqref{eq_bern1} hold pointwise. This completes the proof of (ii).

\medskip

\noindent{\bf Step 3 - }To verify (iii), suppose $\tau^*<\infty$ and $\|Du(\cdot,t)\|_{L^\infty(\mathbb{T}^d)}\leq\Lambda$, for every $t\in[0,\tau^*)$. Let $C_\Lambda$ be a constant bounding $H$ and its first-order derivatives in $\{|p|\leq\Lambda\}\times\mathbb{T}^d$. Then $|F[u]|\leq C_\Lambda$ and $|DF[u]|\leq C_\Lambda(1+|D^2u|)$. Because the semigroup is contractive in $C(\mathbb{T}^d)$, it follows from \eqref{eq_mild} that
\[
	\left\|u(\cdot,t)\right\|_{L^\infty(\mathbb{T}^d)}\leq\left\|u_0\right\|_{L^\infty(\mathbb{T}^d)}+C_\Lambda\tau^*,
\]
for every $t\in[0,\tau^*)$. In addition, \eqref{eq_mild} and Lemma \ref{lem_smoothing} yield
\[
	\left\|D^2u(\cdot,t)\right\|_{L^\infty(\mathbb{T}^d)}\leq\left\|D^2u_0\right\|_{L^\infty(\mathbb{T}^d)}+C\,C_\Lambda\int_0^t\big(\varepsilon(t-r)\big)^{-\frac{1}{2s}}\left(1+\left\|D^2u(\cdot,r)\right\|_{L^\infty(\mathbb{T}^d)}\right)\,\mathrm{d} r,
\]
for every $t\in[0,\tau^*)$. Fix $\tau\in(0,\tau^*)$. The function $t\mapsto1+\|D^2u(\cdot,t)\|_{L^\infty(\mathbb{T}^d)}$ is bounded in $[0,\tau]$, since $u\in C([0,\tau];C^2(\mathbb{T}^d))$. Hence, Lemma \ref{lem_gronwall}, applied in $[0,\tau]$, bounds this function by a constant which depends on $\tau^*$, but not on $\tau$. Since $\tau\in(0,\tau^*)$ is arbitrary, we conclude that $u$ is bounded in $C^2(\mathbb{T}^d)$, uniformly in $[0,\tau^*)$. Because the existence time in (i) depends only on a bound for the norm of the initial datum in $C^2(\mathbb{T}^d)$, the solution can be extended beyond $\tau^*$, which is a contradiction.

\medskip

\noindent{\bf Step 4 - }Finally, we prove (iv). For $\delta>0$, suppose the function $w\coloneqq u-v-\delta t$ attains a positive maximum over $\mathbb{T}^d\times[0,\tau]$ at a point $(x_0,t_0)$. Then $t_0>0$, $Du(x_0,t_0)=Dv(x_0,t_0)$ and $\partial_t(u-v)(x_0,t_0)\geq\delta$. In addition, the inequality in \eqref{eq_maxprinciple} ensures that $\mathcal{L}(u-v)(x_0,t_0)\leq0$. Since $u$ is a subsolution and $v$ is a supersolution, we get
\[
	\delta\leq\partial_t(u-v)(x_0,t_0)\leq\varepsilon\mathcal{L}(u-v)(x_0,t_0)\leq0,
\]
which is a contradiction. Hence, $u-v\leq\delta\tau$, and we conclude by letting $\delta\to0$.
\end{proof}

Because a mild solution satisfies \eqref{eq_main} pointwise, and is continuous up to $t=0$, Proposition \ref{prop_wp}-(iv) implies that it is the unique classical solution to the problem. In what follows, we refer to it as the solution to \eqref{eq_main}. We emphasise that Proposition \ref{prop_wp}-(ii) requires only $H\in C^2$. This regularity threshold is consistent with the proof of Proposition \ref{prop_semiconc}, which relies on second differences and avoids differentiating \eqref{eq_main} twice.

\begin{corollary}[Global existence]\label{cor_global}
Suppose Assumptions [A\ref{A_sub}] and [A\ref{A_H}] are in force, and let $\varepsilon^*$ be the constant in Proposition \ref{prop_bounds}. For every $\varepsilon\in(0,\varepsilon^*]$, the solution to \eqref{eq_main} is defined in $\mathbb{T}^d\times[0,T]$. If $H$ does not depend on the space variable, the same conclusion holds for every $\varepsilon>0$, without the coercivity condition in [A\ref{A_H}].
\end{corollary}

\begin{proof}
The proof of Proposition \ref{prop_bounds} relies only on the comparison principle and on the regularity in Proposition \ref{prop_wp}-(ii). Hence, it applies in every interval $[0,\tau]$ in which the solution is defined, with $\tau\leq T$, and yields a bound for $Du^\varepsilon$ which does not depend on $\tau$. The first claim follows from Proposition \ref{prop_wp}-(iii). If $H=H(p)$, the bound for the gradient stems from the invariance of the equation under translations and the comparison principle, as in Remark \ref{rem_Hp}.
\end{proof}

We close this section with the continuity of the solutions with respect to $\varepsilon$.

\begin{lemma}[Continuous dependence]\label{lem_contdep}
Suppose Assumptions [A\ref{A_sub}] and [A\ref{A_H}] are in force. Then the map $\varepsilon\mapsto u^\varepsilon$ is continuous from $(0,\varepsilon^*]$ to $C([0,T];C^2(\mathbb{T}^d))$. If $H$ does not depend on the space variable, the same conclusion holds in $(0,\infty)$, without the coercivity condition in [A\ref{A_H}].
\end{lemma}

\begin{proof}
Fix $1/\varepsilon^*\leq\mu_1<\mu_2<\infty$, and set $I\coloneqq [\mu_1,\mu_2]$ and $T_I\coloneqq \mu_2T/\mu_1$. The constant $\varepsilon^*$ in Proposition \ref{prop_bounds} depends only on $d$ and $s$, and the time horizon in that proposition and in Corollary \ref{cor_global} is arbitrary. Hence, for every $\mu\geq1/\varepsilon^*$, the solution $u^{1/\mu}$ is defined in $\mathbb{T}^d\times[0,T_I]$, and satisfies the bounds in Proposition \ref{prop_bounds}, with $T$ replaced with $T_I$. For $\mu\in I$, set
\[
	v^\mu(x,\tau)\coloneqq u^{1/\mu}(x,\mu\tau),
\]
for $(x,\tau)\in\mathbb{T}^d\times[0,T/\mu_1]$. These functions are defined in a common interval, since $\mu\tau\leq\mu_2T/\mu_1=T_I$. A change of variables in \eqref{eq_mild} yields
\[
	v^\mu(\cdot,\tau)=\mathcal{S}_\tau u_0-\mu\int_0^\tau\mathcal{S}_{\tau-r}F[v^\mu](\cdot,r)\,\mathrm{d} r,
\]
for every $\tau\in[0,T/\mu_1]$. That is, in the rescaled time, the parameter enters the problem only as a multiplicative factor in the nonlinearity.

Let $\mu,\mu'\in I$. Because of Proposition \ref{prop_bounds} and Step 3 in the proof of Proposition \ref{prop_wp}, both applied in $[0,T_I]$, the functions $v^\mu$ and $v^{\mu'}$ are bounded in $C^2(\mathbb{T}^d)$, uniformly with respect to $\tau\in[0,T/\mu_1]$ and to the parameters in $I$. Arguing as in Step 1 of that proof, we obtain
\[
	\left\|(v^\mu-v^{\mu'})(\cdot,\tau)\right\|_{C^2(\mathbb{T}^d)}\leq C|\mu-\mu'|+C\int_0^\tau\left(1+(\tau-r)^{-\frac{1}{2s}}\right)\left\|(v^\mu-v^{\mu'})(\cdot,r)\right\|_{C^2(\mathbb{T}^d)}\,\mathrm{d} r,
\]
for every $\tau\in[0,T/\mu_1]$, where $C>0$ depends on $I$, but not on $\mu$ and $\mu'$. Hence, Lemma \ref{lem_gronwall}, applied in $[0,T/\mu_1]$, yields
\[
	\left\|v^\mu-v^{\mu'}\right\|_{C([0,T/\mu_1];C^2(\mathbb{T}^d))}\leq C|\mu-\mu'|.
\]
Finally, let $\varepsilon,\varepsilon'\in[1/\mu_2,1/\mu_1]$. We have $u^\varepsilon(x,t)=v^{1/\varepsilon}(x,\varepsilon t)$, with $\varepsilon t\leq T/\mu_1$ for every $t\in[0,T]$. Therefore,
\[
	\left\|u^\varepsilon(\cdot,t)-u^{\varepsilon'}(\cdot,t)\right\|_{C^2(\mathbb{T}^d)}\leq C\left|\frac1\varepsilon-\frac1{\varepsilon'}\right|+\left\|v^{1/\varepsilon'}(\cdot,\varepsilon t)-v^{1/\varepsilon'}(\cdot,\varepsilon't)\right\|_{C^2(\mathbb{T}^d)},
\]
for every $t\in[0,T]$. Because $v^{1/\varepsilon'}$ is uniformly continuous in $[0,T/\mu_1]$, with values in $C^2(\mathbb{T}^d)$, and $|\varepsilon t-\varepsilon't|\leq T|\varepsilon-\varepsilon'|$, the right-hand side of the preceding inequality vanishes as $\varepsilon\to\varepsilon'$, uniformly in $t\in[0,T]$. Hence, the map $\varepsilon\mapsto u^\varepsilon$ is continuous from $[1/\mu_2,1/\mu_1]$ to $C([0,T];C^2(\mathbb{T}^d))$. Since every point of $(0,\varepsilon^*]$ has a neighbourhood in $(0,\varepsilon^*]$ of this form, the first claim follows.

Suppose now $H=H(p)$. The preceding argument used the coercivity condition in [A\ref{A_H}] only through Proposition \ref{prop_bounds} and Corollary \ref{cor_global}, to produce global solutions and a bound for their gradients which is uniform with respect to the parameters in $I$. In the present setting, Corollary \ref{cor_global} ensures that $u^{1/\mu}$ is defined in $\mathbb{T}^d\times[0,T_I]$, for every $\mu>0$, whereas the invariance of \eqref{eq_main} under translations yields $\|Du^{1/\mu}\|_{L^\infty}\leq\|Du_0\|_{L^\infty}$; see Remark \ref{rem_Hp}. Hence, the argument applies to every compact subinterval $I$ of $(0,\infty)$, and the second claim follows.
\end{proof}

\subsection{The adjoint problem}\label{subsec_appadj}

Let $\eta>0$, $t_1\in(0,T]$, $\phi\in C(\mathbb{T}^d)$ and $b\in C(\mathbb{T}^d\times[0,t_1];\mathbb{R}^d)$. We say that $\rho\in C(\mathbb{T}^d\times[0,t_1])$ is a solution to
\begin{equation}\label{eq_adjoint_app}
	\begin{cases}
		-\partial_t\rho-\operatorname{div}(b\,\rho)=\eta\mathcal{L}^*\rho&\hspace{.2in}\mbox{in}\hspace{.1in}\mathbb{T}^d\times(0,t_1)\\
		\rho(\cdot,t_1)=\phi&\hspace{.2in}\mbox{in}\hspace{.1in}\mathbb{T}^d
	\end{cases}
\end{equation}
if the function $\hat\rho(x,t)\coloneqq \rho(x,t_1-t)$ satisfies
\begin{equation}\label{eq_mild_adj}
	\hat\rho(\cdot,t)=\mathcal{S}^*_{\eta t}\phi+\int_0^t\operatorname{div}\left(\mathcal{S}^*_{\eta(t-r)}\big[\hat b\,\hat\rho\big](\cdot,r)\right)\,\mathrm{d} r,
\end{equation}
for every $t\in[0,t_1]$, where $\hat b(x,t)\coloneqq b(x,t_1-t)$. Because of Lemma \ref{lem_smoothing}, the norm in $L^\infty(\mathbb{T}^d)$ of the integrand in \eqref{eq_mild_adj} is bounded by $C(\eta(t-r))^{-\frac{1}{2s}}\|b\|_{L^\infty}\|\hat\rho(\cdot,r)\|_{L^\infty}$. Hence, this formulation requires only the continuity of the vector field.

\begin{proposition}[The adjoint problem]\label{prop_adjoint}
Let $\eta>0$, $t_1\in(0,T]$, $\phi\in C^\infty(\mathbb{T}^d)$ and $b\in C(\mathbb{T}^d\times[0,t_1];\mathbb{R}^d)$. Suppose $b$ is continuously differentiable with respect to $x$, with $D_xb\in C(\mathbb{T}^d\times[0,t_1])$.
\begin{enumerate}
	\item[(i)] There exists a unique solution $\rho$ to \eqref{eq_adjoint_app}. Moreover, if $(b_n)_{n\in\mathbb{N}}\subset C(\mathbb{T}^d\times[0,t_1];\mathbb{R}^d)$ converges uniformly to $b$, the solutions $\rho_n$ to \eqref{eq_adjoint_app}, with $b$ replaced with $b_n$, converge uniformly to $\rho$.
	\item[(ii)] If $\phi\geq0$, then $\rho\geq0$. In addition, the integral of $\rho(\cdot,t)$ over $\mathbb{T}^d$ does not depend on $t\in[0,t_1]$, and $\|\rho(\cdot,t)\|_{L^1(\mathbb{T}^d)}\leq\|\phi\|_{L^1(\mathbb{T}^d)}$.
	\item[(iii)] Let $w\in C(\mathbb{T}^d\times[0,t_1])$ be such that $\partial_tw$, $Dw$ and $D^2w$ are continuous in $\mathbb{T}^d\times(0,t_1]$. Suppose that $Dw$ and $f\coloneqq \partial_tw+b\cdot Dw-\eta\mathcal{L} w$ are bounded in $\mathbb{T}^d\times(0,t_1]$. Then
	\begin{equation}\label{eq_duality_app}
		\int_{\mathbb{T}^d}w(x,t_1)\phi(x)\,\mathrm{d} x=\int_{\mathbb{T}^d}w(x,0)\rho(x,0)\,\mathrm{d} x+\int_0^{t_1}\int_{\mathbb{T}^d}f\rho\,\mathrm{d} x\,\mathrm{d} t.
	\end{equation}
	\item[(iv)] There exists a sequence $(b_n)_{n\in\mathbb{N}}$, with $b_n\in C([0,t_1];C^k(\mathbb{T}^d))$ for every $k\in\mathbb{N}$, converging uniformly to $b$, such that $\sup_{x}\operatorname{div} b_n(x,t)\leq\sup_{x}\operatorname{div} b(x,t)$, for every $t\in[0,t_1]$, and the corresponding solutions $\rho_n$ are smooth in the space variable, continuously differentiable with respect to $t$, and satisfy the equation in \eqref{eq_adjoint_app} pointwise.
\end{enumerate}
\end{proposition}

\begin{proof}
We split the proof into four steps.

\medskip

\noindent{\bf Step 1 - }The right-hand side of \eqref{eq_mild_adj} defines an affine map in $C([0,t_1];C(\mathbb{T}^d))$. Arguing as in the proof of Lemma \ref{lem_gronwall}, we infer that it is a contraction with respect to the norm $\sup_te^{-\omega t}\|\cdot\|_{L^\infty(\mathbb{T}^d)}$, for $\omega$ sufficiently large. This proves (i). The same reasoning yields the stability of the solutions with respect to the vector field. That is, if $(b_n)_{n\in\mathbb{N}}$ converges uniformly to $b$, the corresponding solutions $\rho_n$ converge uniformly to $\rho$. Indeed, the difference $\hat\rho_n-\hat\rho$ satisfies
\[
	\begin{split}
		\left\|(\hat\rho_n-\hat\rho)(\cdot,t)\right\|_{L^\infty}\leq&\, C\left\|b_n-b\right\|_{L^\infty}\int_0^t\big(\eta(t-r)\big)^{-\frac{1}{2s}}\left\|\hat\rho_n(\cdot,r)\right\|_{L^\infty}\,\mathrm{d} r\\
			&+C\left\|b\right\|_{L^\infty}\int_0^t\big(\eta(t-r)\big)^{-\frac{1}{2s}}\left\|(\hat\rho_n-\hat\rho)(\cdot,r)\right\|_{L^\infty}\,\mathrm{d} r,
	\end{split}
\]
and it suffices to apply Lemma \ref{lem_gronwall}, noticing that $(\rho_n)_{n\in\mathbb{N}}$ is uniformly bounded.

\medskip

\noindent{\bf Step 2 - }Suppose, in addition, that $b\in C([0,t_1];C^k(\mathbb{T}^d))$, for every $k\in\mathbb{N}$. Then the fixed-point argument in Step 1 can be performed in $C([0,t_1];C^k(\mathbb{T}^d))$; hence, $\rho\in C([0,t_1];C^k(\mathbb{T}^d))$, for every $k\in\mathbb{N}$. Because $\operatorname{div}(\hat b\hat\rho)\in C([0,t_1];C^1(\mathbb{T}^d))$, Lemma \ref{lem_linear} implies that $\partial_t\hat\rho$ exists, is continuous in $\mathbb{T}^d\times(0,t_1]$, and
\begin{equation}\label{eq_adj_classical}
	\partial_t\hat\rho=\eta\mathcal{L}^*\hat\rho+\hat b\cdot D\hat\rho+\big(\operatorname{div}\hat b\big)\hat\rho\hspace{.3in}\mbox{in}\hspace{.1in}\mathbb{T}^d\times(0,t_1].
\end{equation}
In this case, the properties (ii) and (iii) follow from direct computations. Indeed, suppose $\phi\geq0$ and let $\omega>\|\operatorname{div} b\|_{L^\infty}$. If the function $e^{-\omega t}\hat\rho$ attained a negative minimum at a point $(x_0,t_0)$, with $t_0>0$, then \eqref{eq_adj_classical} and \eqref{eq_maxprinciple} would imply $\partial_t(e^{-\omega t}\hat\rho)(x_0,t_0)\geq(\operatorname{div}\hat b-\omega)e^{-\omega t_0}\hat\rho(x_0,t_0)>0$, which is a contradiction; hence, $\rho\geq0$. The conservation of the integral follows from an integration of \eqref{eq_adj_classical} over $\mathbb{T}^d$ and \eqref{eq_zeroav}. Since the equation is linear, by splitting $\phi$ into its positive and negative parts, and approximating them by smooth functions, we obtain the contraction in $L^1(\mathbb{T}^d)$. Finally, for $w$ as in (iii) and $t\in(0,t_1)$, an integration by parts and \eqref{eq_duality} yield
\[
	\frac{\,\mathrm{d}}{\,\mathrm{d} t}\int_{\mathbb{T}^d}w\rho\,\mathrm{d} x=\int_{\mathbb{T}^d}\big(\partial_tw+b\cdot Dw-\eta\mathcal{L} w\big)\rho\,\mathrm{d} x.
\]
We integrate this identity over $(\delta,t_1)$ and let $\delta\to0$ to obtain \eqref{eq_duality_app}; here, we use the continuity of $w$ and $\rho$ up to $t=0$, and the boundedness of $f$.

\medskip

\noindent{\bf Step 3 - }In the general case, let $(\zeta_n)_{n\in\mathbb{N}}$ be a standard mollifying sequence in $\mathbb{R}^d$ and set $b_n(\cdot,t)\coloneqq b(\cdot,t)\ast\zeta_n$. Then $b_n\in C([0,t_1];C^k(\mathbb{T}^d))$, for every $k\in\mathbb{N}$, and $b_n\to b$ uniformly in $\mathbb{T}^d\times[0,t_1]$. Moreover, $\operatorname{div} b_n=(\operatorname{div} b)\ast\zeta_n$; hence, $\sup_x\operatorname{div} b_n(x,t)\leq\sup_x\operatorname{div} b(x,t)$, for every $t\in[0,t_1]$. Let $\rho_n$ be the solution to \eqref{eq_adjoint_app} associated with $b_n$. Because of Step 2, we obtain (iv), and the properties in (ii) hold for $\rho_n$. Since $\rho_n\to\rho$ uniformly, by Step 1, these properties are inherited by $\rho$.

\medskip

\noindent{\bf Step 4 - }It remains to prove (iii) in the general case. Let $w$ and $f$ be as in the statement. Because $f_n\coloneqq \partial_tw+b_n\cdot Dw-\eta\mathcal{L} w=f+(b_n-b)\cdot Dw$ is bounded, Step 2 gives
\[
	\int_{\mathbb{T}^d}w(x,t_1)\phi(x)\,\mathrm{d} x=\int_{\mathbb{T}^d}w(x,0)\rho_n(x,0)\,\mathrm{d} x+\int_0^{t_1}\int_{\mathbb{T}^d}\big(f+(b_n-b)\cdot Dw\big)\rho_n\,\mathrm{d} x\,\mathrm{d} t.
\]
Since $Dw$ is bounded, $b_n\to b$ and $\rho_n\to\rho$ uniformly, we let $n\to\infty$ in the preceding identity to obtain \eqref{eq_duality_app}.
\end{proof}

Under Assumptions [A\ref{A_sub}] and [A\ref{A_H}], and for $\varepsilon\in(0,\varepsilon^*]$, the solution $u^\varepsilon$ belongs to $C([0,T];C^2(\mathbb{T}^d))\cap C((0,T];C^3(\mathbb{T}^d))$. In particular, $\mathcal{L} u^\varepsilon$ and $\mathscr{D}[u^\varepsilon]$ are bounded in $\mathbb{T}^d\times[0,T]$, since $D^2u^\varepsilon$ is bounded. Hence, the functions $\frac12|Du^\varepsilon|^2$ and $u^\varepsilon-u^\eta$, as well as the difference quotients of $u^\varepsilon$ with respect to $\varepsilon$, satisfy the requirements in Proposition \ref{prop_adjoint}-(iii). Also, the vector fields $D_pH(Du^\varepsilon,x)$ and $\bar b$, defined in \eqref{eq_barb}, are continuous in $\mathbb{T}^d\times[0,T]$ and continuously differentiable with respect to $x$. Finally, we stress that the constants in the estimates in Sections \ref{sec_adjoint}--\ref{sec_Lp} depend only on the quantities listed in the statements of our results. In particular, they do not depend on the norm of $u^\varepsilon$ in $C^2(\mathbb{T}^d)$, which deteriorates as $\varepsilon\to0$.

\smallskip

\section*{Acknowledgments}
\noindent The authors acknowledge support from the Centre for Mathematics of the University of Coimbra, funded by the Portuguese Government through FCT/MCTES (\href{https://doi.org/10.54499/UIDB/00324/2024}{DOI 10.54499/UIDB/00324/2024}), and from King Abdullah University of Science and Technology Research Funding (KRF), Award
No.~ORFS-2024-CRG12-6430.3. OF also thanks FCT/MCTES Grant UI/BD/154764/2023.

\smallskip

\noindent {\bf Data availability statement:} No data was used in the production of the manuscript.

\smallskip

\noindent {\bf Funding and/or Conflicts of interest/Competing interest:} The authors declare that there are no financial, competing or conflicts of interest.

\smallskip

{ \noindent{\bf AI disclosure.} The manuscript was written by the authors, who independently conceived and developed its original mathematical ideas, statements, and proofs. AI tools were used exclusively to correct typographical errors, assist with routine \LaTeX{} editing and bibliographical searches. All resulting revisions were reviewed and approved by the authors, who retain full intellectual ownership of the original contributions and take full responsibility for the manuscript’s contents.}

\bibliographystyle{plain}
\bibliography{references_2}

\end{document}